\documentclass[a4paper,9pt]{article}

\usepackage[left=1cm, right=1cm, top=1.5cm, bottom=1.5cm]{geometry}
\usepackage{graphicx}
\usepackage{mhchem}
\usepackage{booktabs}
\usepackage{titlesec}
\usepackage{setspace}
\usepackage[numbers,sort&compress]{natbib}
\usepackage[colorlinks=true, linkcolor=blue, citecolor=blue, urlcolor=blue]{hyperref}
\usepackage{pdfpages}
\usepackage{doi}
\usepackage{multirow}
\usepackage{amsmath,amssymb,amsfonts}
\usepackage{amsthm}
\usepackage{mathrsfs}
\usepackage{xcolor}
\usepackage{caption}
\usepackage{subcaption}
\usepackage{comment}
\usepackage{float}
\usepackage[all]{xy}

\usepackage[T1]{fontenc}
\usepackage{microtype}

\titleformat{\section}{\bfseries\large}{\thesection.}{1em}{}
\titleformat{\subsection}{\bfseries}{\thesubsection}{1em}{}
\renewcommand{\thefigure}{\arabic{figure}}
\renewcommand{\thetable}{\arabic{table}}
\renewcommand{\thesection}{\arabic{section}}

\normalfont\upshape
\rmfamily

\theoremstyle{definition}

\theoremstyle{remark}

\title{The geometry and topology of 3-periodic tangles: construction, enumeration and analysis}
\author{Toky Andriamanalina and Myfanwy E. Evans \vspace{0.5cm} \\
Institute for Mathematics, University of Potsdam.\\
Karl-Liebknecht-Str. 24-25, Potsdam-Golm, 14476, Germany \\
evans@uni-potsdam.de}
\date{1 December 2026}

\begin{document}

\newgeometry{left=2.5cm, right=1cm, top=1cm, bottom=1.5cm}

\maketitle

\section*{Abstract}
Filaments form complex, triply periodic entanglements in biological, chemical, and physical systems. We call these structures 3-periodic tangles. To support the identification, classification, and analysis of such structures, we have developed an enumeration of many design patterns of 3-periodic tangles. The structures are generated using a 3-periodic network as a scaffold for aligning and connecting locally helical structures in a 3-periodic fashion. This construction contains an algebraic representation of the resulting 3-periodic tangles, from which geometric and topological properties, including their symmetry groups, filament axes, and degrees of entanglement complexity, can be readily determined. These properties are relevant to understanding the behaviour of filamentous materials. In this paper, we describe the construction technique and enumerate 3-periodic tangles using the highly symmetric 3-periodic network called \textbf{srs}, a close relative of the Gyroid minimal surface, as the scaffold. We show this network to be an excellent starting point for the exploration of a broad family of 3-periodic tangles. The simplest structures generated using \textbf{srs} are documented in a searchable database called TangleBase\textsuperscript{3P}, which accompanies this paper.

\section*{Significance statement}
Any 3-periodic tangle can be constructed by aligning helices along the edges of a suitable 3-periodic network, and connecting them around its vertices. The highly regular network called \textbf{srs} is one canonical scaffold for this construction. In this work, we provide details on the systematic enumeration of 3-periodic tangles using this scaffold, together with methods for determining the geometric and topological properties of the resulting structures. The enumeration constitutes a valuable reference for identifying entanglement types in crystalline filamentous materials and facilitates the exploration of relationships between geometry, topology, and material behaviour in such systems.

\section*{Introduction}
\begin{figure}[htbp]
\centering
\includegraphics[width=0.375\textwidth]{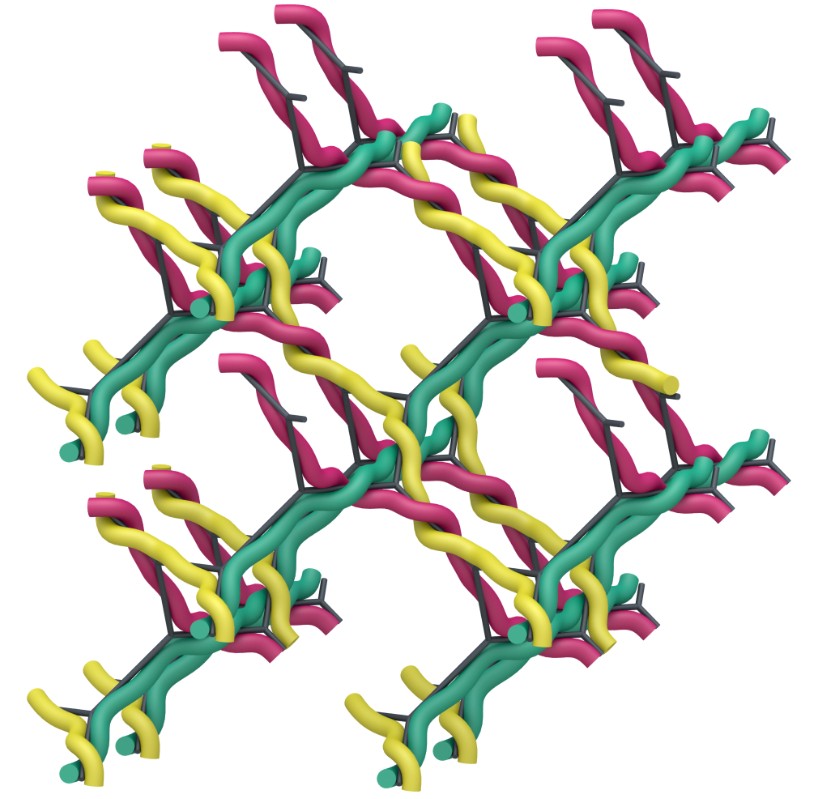}
\caption{A 3-periodic tangle obtained by aligning a mixture of single and double helices along the edges of the \textbf{srs} network, and connecting them around its vertices. The characteristics of these helices, namely their numbers of components and degrees of twisting, allow the 3-periodic tangle to be encoded using an algebraic representation of the form $\left[\frac{0.3}{1}\frac{\overline{1.4}}{2}\frac{\overline{1.4}}{2}\frac{0.3}{1}\frac{0.3}{1}\frac{\overline{1.4}}{2}\right]$, that we develop in this paper. The filaments are coloured by those that are parallel; the colours do not mean anything beyond visual clarification.}
\label{fig:completeness_design_technique}
\end{figure}

Complex entanglements of filamentous structures describe the basic geometry of a wide range of systems, including biological materials such as mammalian skin corneocytes \cite{evans2011,PhysRevLett.112.038102} and woven fibrillar structures in developing butterfly wing scales \cite{butterfly}; molecular assemblies such as polymer melts \cite{tzoumanekas_theodorou}, liquid crystals \cite{BP_liquid_crystals}, and DNA origami crystals \cite{topology_based_lattice_engineering}; and engineered materials such as volumetric textiles and mechanical metamaterials \cite{bridges2024:267, volumetric_bravais_weaves, knots_are_not_for_naught, portela_volumetric_textile, PESCIALLI2025114974}. Modelling such systems as 3-periodic entanglements of filaments, that we call \emph{3-periodic tangles}, is a useful way to reduce complexity. Indeed, not only is this approach a natural restriction for crystalline structures, but it also remains useful for understanding less symmetric systems \cite{tzoumanekas_theodorou}. As entanglement influences material properties \cite{Zhang2022, entanglement_volumetric_knits}, various studies analyse the geometric and topological features of 3-periodic tangles \cite{Evans:eo5020, ideal_periodic, Barkataki_2024, PANAGIOTOU2015533, purcell_2024, DoHuiPurcell2025, ANDRIAMANALINA2025109346, andriamanalina2025untanglingnumber3periodictangles}, as well as their systematic construction \cite{Evans:eo5020, volumetric_bravais_weaves, portela_volumetric_textile, PESCIALLI2025114974, evans2026entanglementdesignsymmetryguidedperiodic, yıldız2026twistededgesunifiedframework}. A technique for building 3-periodic tangles described in \cite{evans2026entanglementdesignsymmetryguidedperiodic} uses 3-periodic networks as scaffolds for aligning helices along their edges, and connecting around their vertices.
The complexity of a 3-periodic tangle designed using this technique is characterised by the network scaffold (such as \textbf{srs}, \textbf{dia}, and \textbf{pcu}, see RCSR for details \cite{rcsr}), by the genus of this scaffold \cite{Klee_cyclomatic_number}, as well as by the properties of the helices used in its construction, namely their numbers of strands and degrees of twisting. This description enables the constructed 3-periodic tangle to be encoded using an algebraic representation that we describe in this paper. An example of an entanglement constructed in this manner, albeit less symmetric than in \cite{evans2026entanglementdesignsymmetryguidedperiodic}, is shown in Fig.~\ref{fig:completeness_design_technique}, formed by a mixture of single and double helices.
This approach can be regarded as a generalisation to 3-periodic structures, of the methodology for constructing \emph{polyhedral links} that is described in \cite{Hu2009}, as was also the case for the design techniques for tangled Platonic polyhedra given in \cite{tangled_platonic_polyhedra}, and 2-periodic tangles and networks given in \cite{sym14091805}. Similar design methodologies based on the principle of aligning helices along the edges of a 3-periodic network and connecting them around its vertices, have been recently studied in the context of volumetric textiles and computer science \cite{portela_volumetric_textile, PESCIALLI2025114974, yıldız2026twistededgesunifiedframework}.

\restoregeometry

\twocolumn

Any 3-periodic tangle can be constructed using this technique, that is, any 3-periodic tangle can be constructed by aligning helices along the edges of a suitable network scaffold, and connecting them around its vertices. Such a network can be obtained using the following steps. First, a 3-periodic surface on which a given 3-periodic tangle lies is constructed. One way of achieving this is by using the diagrams of 3-periodic tangles defined in \cite{ANDRIAMANALINA2025109346} and assigning objects that represent surfaces in space to the elements of a diagram of the 3-periodic tangle. This method is inspired by the construction of a surface on which a given knot lies without intersections, which is achieved by assigning objects representing spheres in space to the elements of a diagram of the knot \cite{Adams.book}. Second, this 3-periodic surface can be chosen so that its domain delimited by the unit cell represented by the diagram of the 3-periodic tangle corresponds to a compact surface on which closed curves lie. Any finite collection of closed curves that lie on a compact surface can be represented by the continuous closures of helices \cite{NORWOOD1989241}. The channel of this compact surface can then be filled with a graph, which acts as the scaffold for the construction of the closed curves with helices \cite{knotted_folds_all_parallel}. Due to the periodicity inherent in the diagram and the unit cell it represents, this graph corresponds to a 3-periodic network, which is immediately the required 3-periodic network scaffold. This construction of a network scaffold is discussed in greater detail in the Supplementary Information.

Building on this design technique, we have developed a systematic enumeration of 3-periodic tangles. This enumeration bears similarities with \emph{knot and link tables} \cite{Murasugi1996_chap2}, which constitute valuable references for identifying knot and link types in biological or chemical systems modelled by closed loops \cite{TUBIANA20241}.
Various geometric properties of the enumerated 3-periodic tangles, including space groups, filament axes, and degrees of entanglement complexity, are readily computable from their algebraic representations. 
In this paper, we describe the details of the construction on the \textbf{srs} network, enumerate 3-periodic tangles, and describe the computation of the geometric properties of the constructed 3-periodic tangles from their algebraic representations. We show that \textbf{srs} is an excellent starting point for the enumeration of a broad family of 3-periodic tangles. The simplest 3-periodic tangles on \textbf{srs} are catalogued in the TangleBase\textsuperscript{3P} database \cite{tanglebase3p}, an accompanying database that is searchable by some of the geometric properties of the structures, such as the space group and filament axes, as well as by the minimum crossing number triplet, an isotopy invariant \cite{ANDRIAMANALINA2025109346}.

\section*{Designing tangles using the \textbf{srs} network as the scaffold}
In his technical report in 1970 describing the gyroid minimal surface, Alan Schoen explains how skeletal graphs can be used to represent minimal surfaces,
and notes that those of the gyroid surface are an enantiomorphic pair of \textbf{srs} networks \cite{Schoen1970}. It was this pair of \textbf{srs} networks that he used as a guide for the discovery of the gyroid \cite{Schoen2012Reflections}.
Both the \textbf{srs} network and the gyroid surface are geometrically elegant structures with deep connections to chemistry, materials science, and mathematics \cite{Hyde2008ASH}. The \textbf{srs} network appeared in a paper by Heesch and Laves in 1933 \cite{HeeschLaves_graph}, and is also known as the \emph{Laves graph}. Wells noted occurrences of this graph in crystal chemistry in 1954 \cite{Wells:a01232}, and named it \emph{Net 1} and later $(10,3)-a$. One of its most notable occurrences is in the family of compounds with structures related to $SrSi_2$, hence the name \textbf{srs} in RCSR \cite{rcsr}.

The idea of designing 3-periodic tangles using surfaces, such as the gyroid, explored in \cite{Evans:eo5020}, follows the principle of using an existing geometric structure to construct new ones in a hierarchical fashion. This approach is related to the construction described in \cite{evans2026entanglementdesignsymmetryguidedperiodic}, where tangles are designed using the networks associated with the surfaces as the scaffolds.

\begin{figure*}[hbtp]
    \centering
    \begin{subfigure}[b]{0.45\textwidth}
        \centering
        \includegraphics[width=0.8325\textwidth]{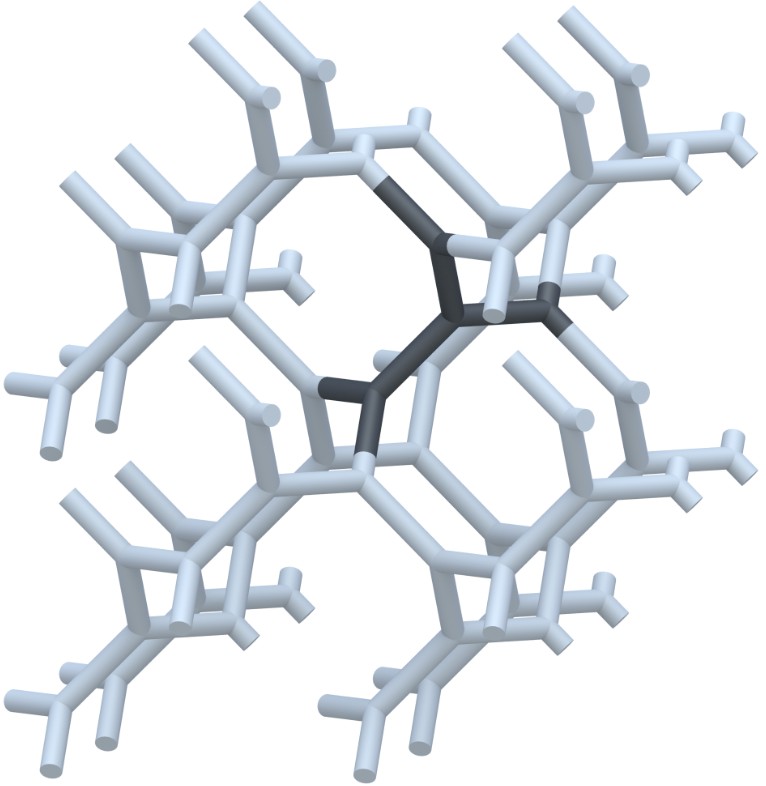}
        \caption{}
        \label{fig:srs_extended_3b2b2_with_tu_and_icuc}
    \end{subfigure}
    \begin{subfigure}[b]{0.4\textwidth}
        \centering
        \includegraphics[width=0.8\textwidth]{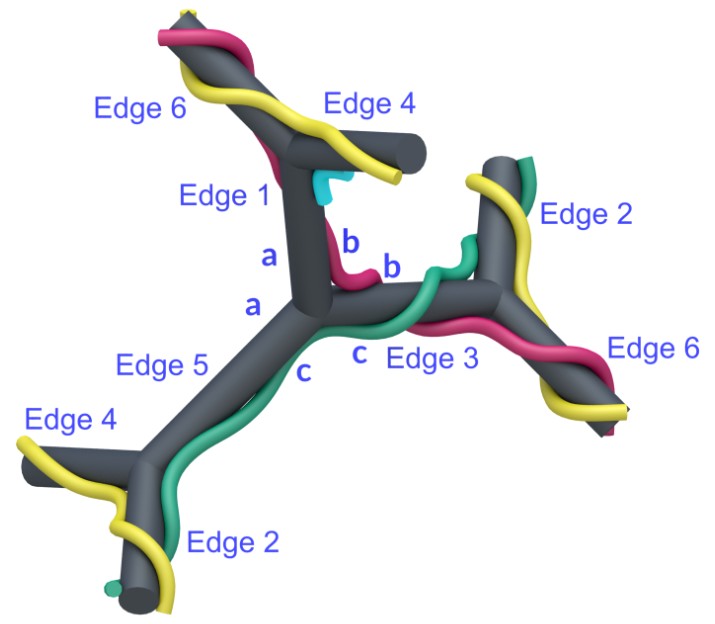}
        \caption{}
        \label{fig:decoration_tu_plus_edge_labels}
    \end{subfigure}
\caption{(a) The left-handed highest-symmetry embedding of the \textbf{srs} network, that we call \textbf{srs\textsuperscript{-}}. In dark grey, we highlight the smallest domain that generates the network under translations, which we call the genus-3 \emph{translational unit} of \textbf{srs\textsuperscript{-}}. (b) A decoration of the translational unit of \textbf{srs\textsuperscript{-}} with helices. The edges are labelled from 1 to 6, and some are duplicated in a manner that reflects the translations that generate \textbf{srs\textsuperscript{-}}. This decoration corresponds to the tangle index $\left[\frac{0.3}{1}\frac{\overline{1.4}}{2}\frac{\overline{1.4}}{2}\frac{0.3}{1}\frac{0.3}{1}\frac{\overline{1.4}}{2}\right]$, where the fraction $\frac{t_i}{n_i}$ indicates the number of components $n_i$ of the helix that lies along Edge~$i$ and its degree of twisting $\frac{t_i}{n_i} \times 2 \pi$. The resulting 3-periodic tangle is that displayed in Fig.~\ref{fig:completeness_design_technique}.}
\label{fig:srs_and_decoration_of_its_tu}
\end{figure*}

The minimum genus of a network required to span three periodic directions is genus 3 \cite{BeukemannKlee_nets_genus_3_at_least, Klee_cyclomatic_number}, and \textbf{srs} is an example of such a network \cite{EON199855, Klee_cyclomatic_number}. The genus of a network is defined to be the \emph{cyclomatic number} of its \emph{quotient graph} \cite{Chung:a23014}, a finite graph obtained by identifying points of the network related by translations. A \emph{cycle} is a closed loop formed by the edges of a graph. One can assign an orientation to these cycles, and regard them as vectors. The \emph{cycle space} of a finite graph is the space formed by all linear integer combinations of the cycles of the graph. The \emph{cyclomatic number} is defined as the dimension of this space, that is, the number of vectors in a basis of this space \cite{Klee_cyclomatic_number}, which immediately coincides with the genus of the compact surface obtained by inflating the edges of the quotient graph.
The \textbf{srs} network is also a network of degree 3, that is, all its vertices connect three edges. This is the minimum degree: vertices of degree 1 form dangling edges, while vertices of degree 2 connect two edges that are indistinguishable from a single continuous, possibly curvilinear, edge. The network is regular \cite{Hyde2008ASH}, highly symmetric, and chiral, with a cubic space group $I4_132$. To distinguish the two enantiomers of \textbf{srs}, in this paper we adopt the following convention. Consider any two vertices $v_1$ and $v_2$ of \textbf{srs} connected by an edge. Consider the triangles centred at $v_1$ and $v_2$, and formed by their respective neighbouring vertices. These two triangles are rotated relative to one another along the edge that connects $v_1$ and $v_2$ by an angle of $70.5^\circ$. Following the orientation from $v_1$ to $v_2$, if the $70.5^\circ$ twist from the triangle centred at $v_1$ to that centred at $v_2$ is left-handed, we consider the embedding to be left-handed and denote it by \textbf{srs\textsuperscript{-}}. Otherwise, we consider the embedding to be right-handed and denote it by \textbf{srs\textsuperscript{+}}.
In Fig.~\ref{fig:srs_extended_3b2b2_with_tu_and_icuc}, we display \textbf{srs\textsuperscript{-}} together with the smallest domain that generates the network under translations, that we highlight in dark grey. We call this domain the genus-3 \emph{translational unit} of \textbf{srs\textsuperscript{-}}, or simply \emph{translational unit} when there is no ambiguity. A higher genus translational unit of \textbf{srs} can be obtained by gluing finitely many copies of the genus-3 unit; we provide further details on such a higher genus translational unit in the Supplementary Information. Identifying the edges of the genus-3 translational unit with its vertices according to the translations that generate the network yields its quotient graph \cite{Chung:a23014}, which is the complete graph $K_4$ \cite{EON199855, Klee_cyclomatic_number, Sunada_K4}, a graph that consists of four vertices each joined to every other vertex by an edge.

To design a 3-periodic tangle on \textbf{srs} using the technique described in \cite{evans2026entanglementdesignsymmetryguidedperiodic}, the edges of its translational unit are decorated with carefully chosen helices, whose open ends are joined at its vertices to obtain continuous filaments. A 3-periodic tangle is then obtained by gluing infinitely many copies of the decorated unit according to the translations that generate \textbf{srs}. We illustrate this construction with the example shown in Fig.~\ref{fig:decoration_tu_plus_edge_labels}. The edges of the genus-3 translational unit of \textbf{srs\textsuperscript{-}} are labelled from $1$ to $6$, and some are duplicated in the figure to illustrate the construction of the network in space.

The numbers of components of the helices placed along the edges of the translational unit of \textbf{srs} must be chosen so that their ends can be seamlessly joined to form continuous filaments. These numbers can be determined using the following method. In Fig.~\ref{fig:decoration_tu_plus_edge_labels}, consider the vertex at which Edges~$1$, $3$, and $5$ meet. Suppose that the numbers of components of the helices along these edges are $a+b$, $b+c$, and $c+a$, respectively, as illustrated in the figure, where $a$ strands of the helix at Edge~$1$ are joined to $a$ strands of the helix at Edge~$5$, $b$ strands are joined to $b$ strands of the helix at Edge~$3$, and $c$ strands of the helix at Edge~$3$ are joined to $c$ strands of that at Edge~$5$. This constrains the possible numbers of components of the helices. For example, if, as in the figure, a double helix is placed along Edge~$3$, then $b+c=2$. This gives three possibilities: $b=1$ and $c=1$, as in the example; $b=2$ and $c=0$; or $b=0$ and $c=2$. The value of $a$ can then be determined in the same way, and the numbers of components of the six helices can be obtained by applying the same procedure to the other vertices. For the example shown in the figure, the numbers of components of the helices placed along Edges~$1$ to $6$ are, $1$, $2$, $2$, $1$, $1$, and $2$, respectively.

Similarly, only certain degrees of twisting are permitted for the helices to ensure that they are joined seamlessly. For instance, in the example shown in Fig.~\ref{fig:decoration_tu_plus_edge_labels}, the double helix that lies along Edge~$3$ of the translational unit of \textbf{srs\textsuperscript{-}} can twist only by $\frac{0.6 + k}{2} \times 2\pi$, where $k$ is an integer. More precisely, it is left-handed twist of $-\frac{1.4}{2} \times 2\pi$ in the figure. This $0.6\pi$ twist adds to the $0.4\pi$ twist that is already present in the edge of the network. The latter arises from the total twist of $720^\circ$ around the 10-edge cycles of \textbf{srs}, distributed equally among the 10 edges, giving $72^\circ = 0.4\pi$ per edge.
The single helix along Edge~$1$ can twist by $\frac{0.3 + k}{1} \times 2\pi$, and more precisely, it is a right-handed twist of $\frac{0.3}{1} \times 2\pi$ in the figure. Different numbers of strands of the six helices than those in the example, may require them to admit different degrees of twisting. For example, in the figure, a dangling joint is placed at the vertex where Edges~$1$, $4$ and $6$ meet. Had there been a double helix along Edge~$4$ and a single helix along Edge~$6$, the degree of twisting of the single helix at Edge~$1$ would have been $\frac{-0.2 + k}{1} \times 2\pi$ rather than $\frac{0.3 + k}{1} \times 2\pi$, in order to connect to this dangling joint and to one component of the double helix at Edge~$4$. Similarly, certain sets of six helices would allow double helices to twist by $\frac{0.1 + k}{2} \times 2\pi$ rather than $\frac{0.6 + k}{2} \times 2\pi$. This does not occur for highly symmetric 3-periodic tangles \cite{evans2026entanglementdesignsymmetryguidedperiodic}, and we discuss it in greater detail in the Supplementary Information. More generally, an $n$-stranded helix placed along an edge of \textbf{srs\textsuperscript{-}} can only twist by either $\frac{0.3n + k}{n}\times 2\pi$ or $\frac{0.3n -0.5 +k}{n} \times 2\pi$, where $k$ is an integer, and the two possibilities cannot occur simultaneously for the same helix. A reflection in space immediately implies that an $n$-stranded helix placed along an edge of \textbf{srs\textsuperscript{+}} can only twist by either $\frac{-0.3n + k}{n}\times 2\pi$ or $\frac{-0.3n +0.5 +k}{n} \times 2\pi$.

The above description of the design technique immediately implies that any 3-periodic tangle constructed in this fashion can be encoded with a representation of the form $\frac{t_1}{n_1}\frac{t_2}{n_2}\frac{t_3}{n_3}\frac{t_4}{n_4}\frac{t_5}{n_5}\frac{t_6}{n_6}$, where $n_i$ indicates the number of components of the helix on Edge~$i$, and $t_i$ indicates its degree of twisting, given by $\frac{t_i}{n_i} \times 2\pi$. This representation provides information on the geometric properties of the corresponding 3-periodic tangle, including its space group, filament axes, and entanglement complexity, as we shall develop later.

Due to the high symmetry of \textbf{srs}, several such representations correspond to the same 3-periodic tangle, up to rotational symmetries of \textbf{srs}. We denote these equivalent representations by $\left[\frac{t_1}{n_1}\frac{t_2}{n_2}\frac{t_3}{n_3}\frac{t_4}{n_4}\frac{t_5}{n_5}\frac{t_6}{n_6}\right]$, which we refer to as a \emph{tangle index}. The full list of equivalent representations associated with a single tangle index is given in the Supplementary Information. The full list of tangle indices with $n_i$'s less than or equal to $2$ is also given in the Supplementary Information. The tangle index corresponding to the decoration of the translational unit shown in Fig.~\ref{fig:decoration_tu_plus_edge_labels} is $\left[\frac{0.3}{1}\frac{\overline{1.4}}{2}\frac{\overline{1.4}}{2}\frac{0.3}{1}\frac{0.3}{1}\frac{\overline{1.4}}{2}\right]$, where $\overline{1.4}$ indicates $-1.4$.

The two enantiomers of \textbf{srs} interpenetrate within the channels of the gyroid surface. Each enantiomer can be inflated to form the gyroid surface, and upon further inflation, to form the other enantiomer. Consequently, a given 3-periodic tangle constructed on one enantiomer corresponds to a decoration of the gyroid surface upon inflation of the network, and to a decoration of the other enantiomer upon further inflation. This implies the equivalence of two tangle indices, one for each enantiomer of \textbf{srs}. This correspondence has already been explained in \cite{evans2026entanglementdesignsymmetryguidedperiodic} for highly symmetric structures: tangle indices of the type $\left[\left(\frac{t}{n}\right)^6\right]$ for one enantiomer, correspond to tangle indices of the type $\left[\left(\frac{n/10}{t \times 10}\right)^6\right]$ for the other enantiomer of \textbf{srs}. We extend this conversion formula to less symmetric structures in the Supplementary Information, however, the extended formula is not as precise as the one for highly symmetric structures.

The exploration of the hierarchy of geometric and topological properties of a given 3-periodic tangle, constructed by aligning and connecting helices on \textbf{srs}, can be carried out on three main levels. The first level consists of analysing the geometric data of the structure as it lies along the edges of \textbf{srs}. The second level consists of analysing the topological characteristics of the 3-periodic tangle in the setting of ambient isotopy. In this setting, the tangle is considered relaxed, allowing the curves to deform continuously without cutting or gluing. The final level consists of analysing the filament axes of a given 3-periodic tangle and studying the simplest `untangled' structures associated with these axes.

\section*{Tangle geometry on \textbf{srs}: Examples and characterisation}
We can construct infinitely many 3-periodic tangles with various geometries and degrees of entanglement complexity. The numbers of components of the helices and their degrees of twisting, encoded in the tangle index $\left[\frac{t_1}{n_1}\frac{t_2}{n_2}\frac{t_3}{n_3}\frac{t_4}{n_4}\frac{t_5}{n_5}\frac{t_6}{n_6}\right]$, provide control over the design of these structures, and increasing their values in discrete increments enables the systematic enumeration of the designed structures.

\begin{figure*}[p]
    \centering
    \begin{subfigure}[b]{0.3295\textwidth}
        \centering
        \includegraphics[width=\textwidth]{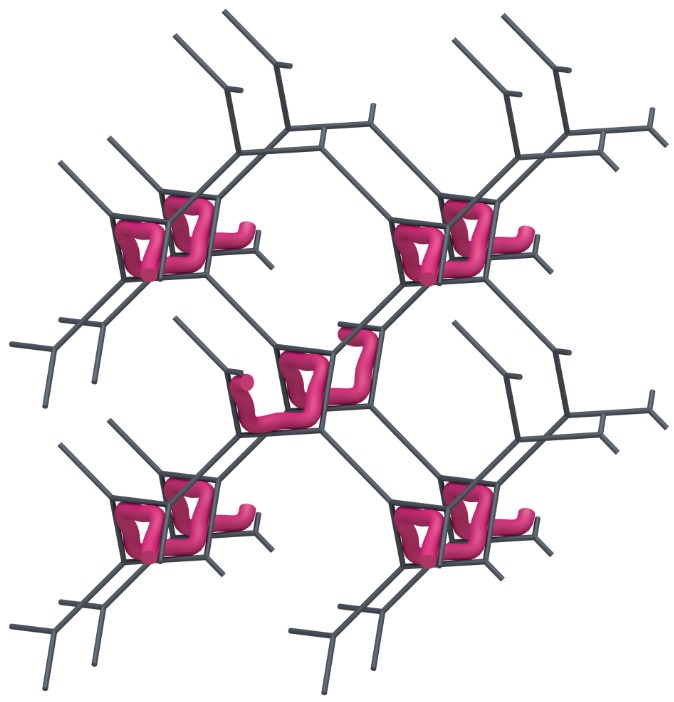}
        \caption{$\left[\frac{\overline{0.2}}{1}\frac{\overline{0.2}}{1}\frac{\overline{0.2}}{1}\frac{\overline{0.2}}{1}\frac{0}{0}\frac{0}{0}\right]$}
        \label{fig:n0p2on1_n0p2on1_n0p2on1_n0p2on1_0on0_0on0_extended}
    \end{subfigure}
    \begin{subfigure}[b]{0.3295\textwidth}
        \centering
        \includegraphics[width=\textwidth]{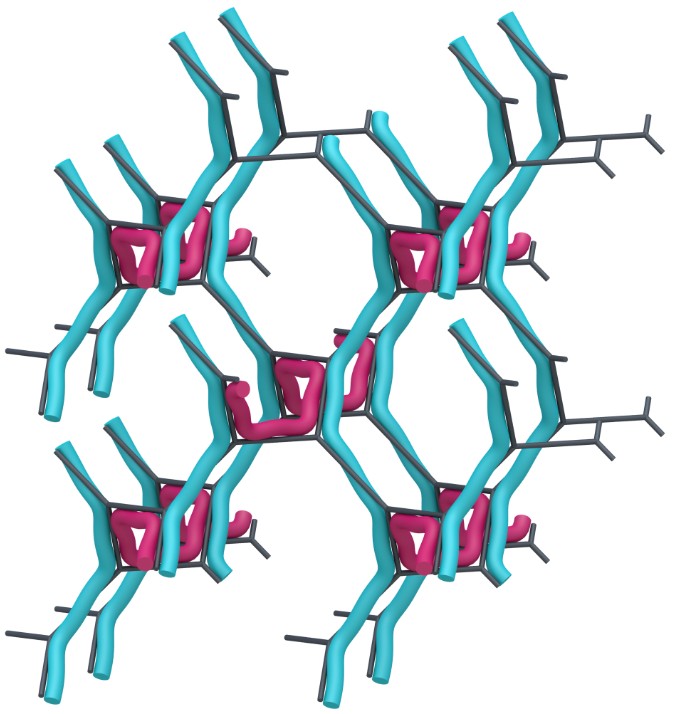}
        \caption{$\left[\frac{\overline{0.4}}{2}\frac{\overline{0.4}}{2}\frac{\overline{0.2}}{1}\frac{\overline{0.2}}{1}\frac{\overline{0.2}}{1}\frac{\overline{0.2}}{1}\right]$}
        \label{fig:n0p4on2_n0p4on2_n0p2on1_n0p2on1_n0p2on1_n0p2on1_extended}
    \end{subfigure}
    \begin{subfigure}[b]{0.3295\textwidth}
        \centering
        \includegraphics[width=\textwidth]{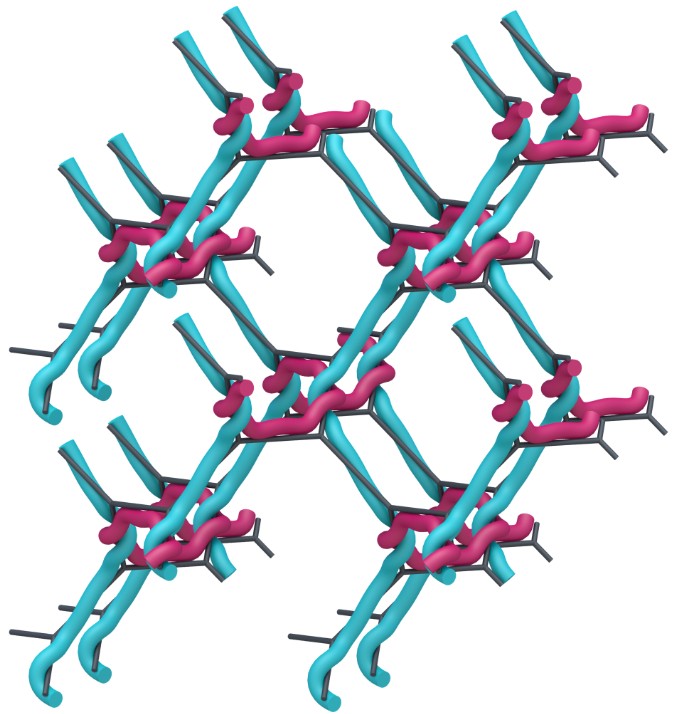}
        \caption{$\left[\frac{1.6}{2}\frac{1.6}{2}\frac{\overline{0.2}}{1}\frac{\overline{0.2}}{1}\frac{\overline{0.2}}{1}\frac{\overline{0.2}}{1}\right]$}
        \label{fig:1p6on2_1p6on2_n0p2on1_n0p2on1_n0p2on1_n0p2on1_extended}
    \end{subfigure}

    \vskip\baselineskip
    
    \begin{subfigure}[b]{0.3295\textwidth}
        \centering
        \includegraphics[width=\textwidth]{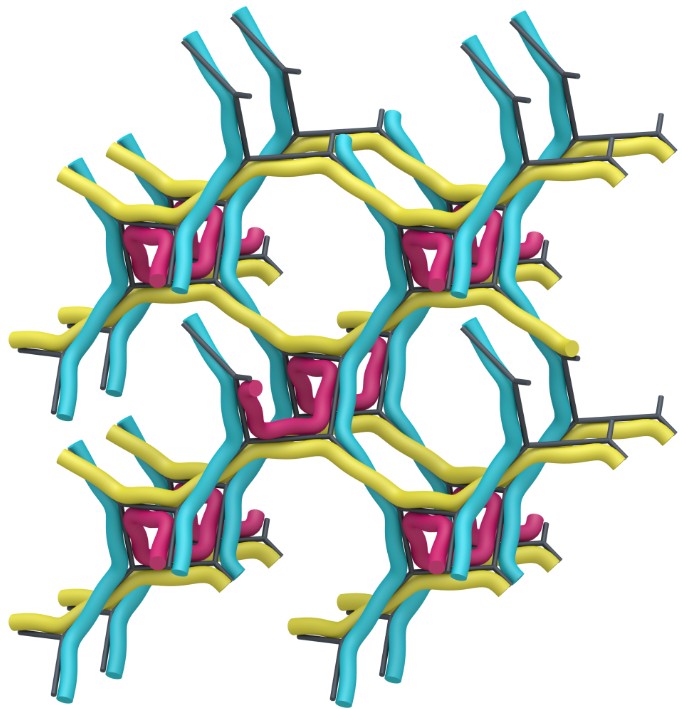}
        \caption{$\left[\frac{\overline{0.4}}{2}\frac{\overline{0.4}}{2}\frac{\overline{0.4}}{2}\frac{\overline{0.4}}{2}\frac{\overline{0.4}}{2}\frac{\overline{0.4}}{2}\right]$}
        \label{fig:n0p4on2_n0p4on2_n0p4on2_n0p4on2_n0p4on2_n0p4on2_extended}
    \end{subfigure}
    \begin{subfigure}[b]{0.3295\textwidth}
        \centering
        \includegraphics[width=\textwidth]{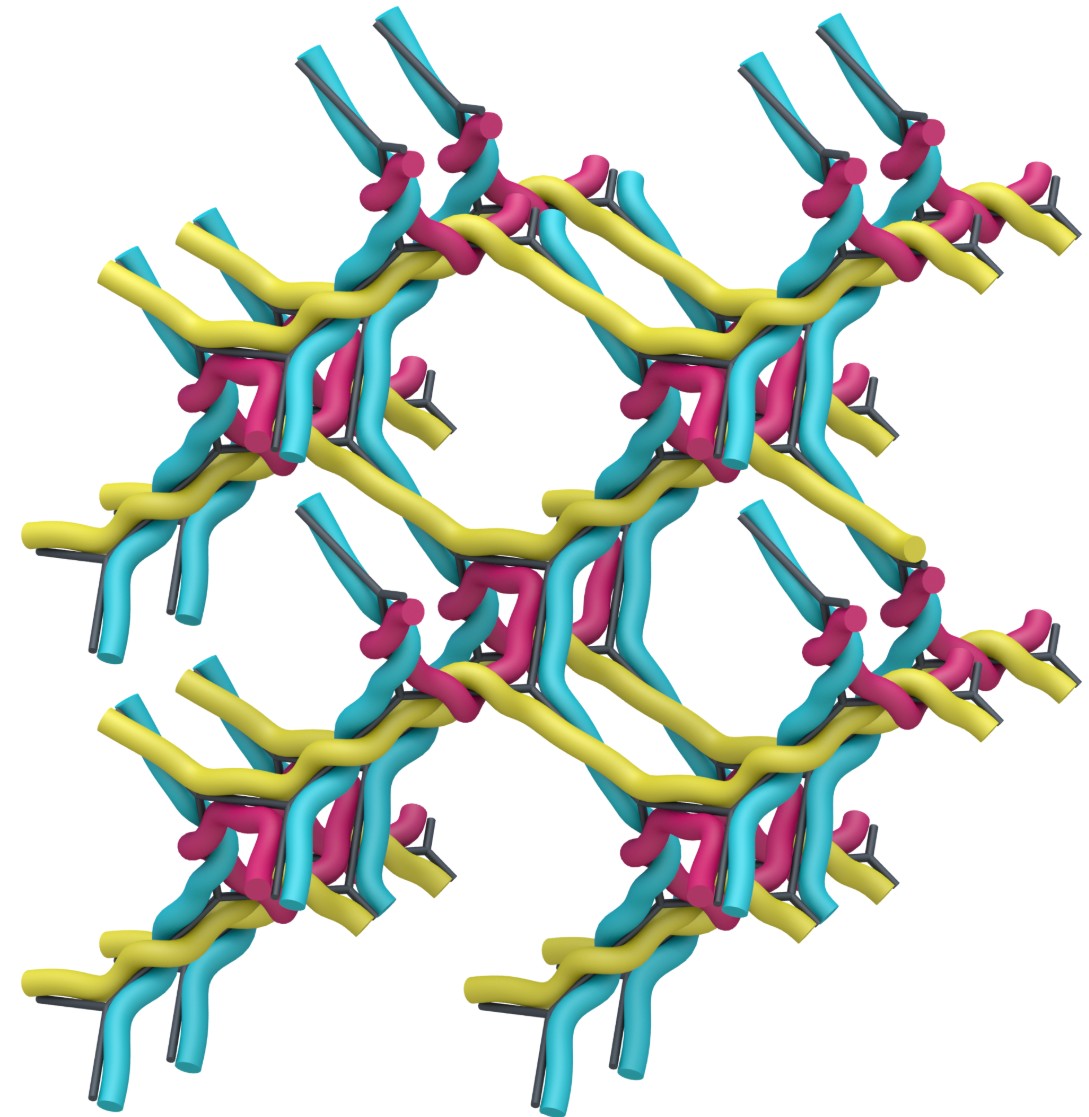}
        \caption{$\left[\frac{1.6}{2}\frac{\overline{0.4}}{2}\frac{1.6}{2}\frac{\overline{0.4}}{2}\frac{1.6}{2}\frac{\overline{0.4}}{2}\right]$}
        \label{fig:1p6on2_n0p4on2_1p6on2_n0p4on2_1p6on2_n0p4on2_extended}
    \end{subfigure}
    \begin{subfigure}[b]{0.3295\textwidth}
        \centering
        \includegraphics[width=\textwidth]{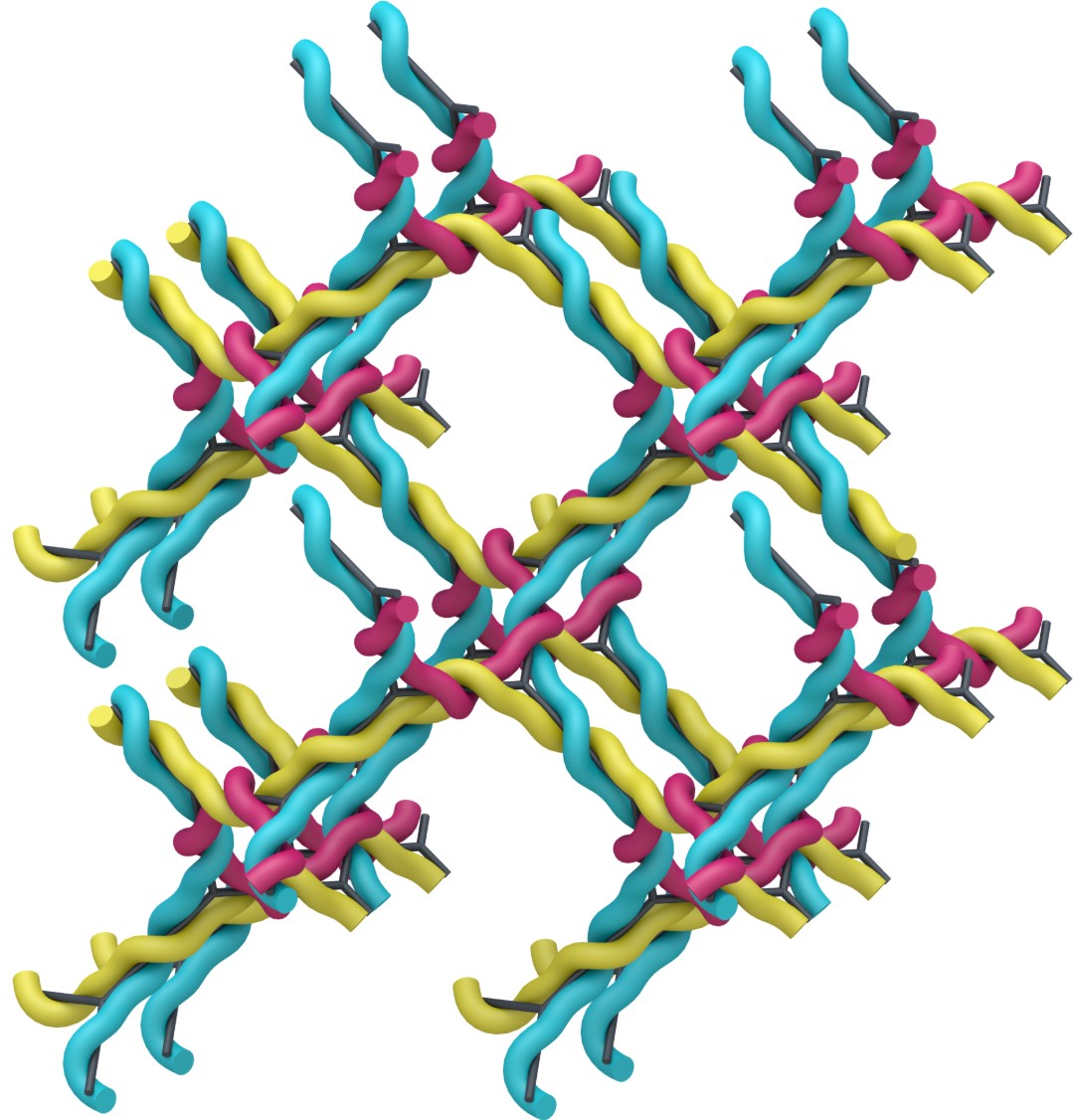}
        \caption{$\left[\frac{1.6}{2}\frac{1.6}{2}\frac{1.6}{2}\frac{1.6}{2}\frac{1.6}{2}\frac{1.6}{2}\right]$}
        \label{fig:1p6on2_1p6on2_1p6on2_1p6on2_1p6on2_1p6on2_extended}
    \end{subfigure}

    \vskip\baselineskip
    
    \begin{subfigure}[b]{0.3295\textwidth}
        \centering
        \includegraphics[width=\textwidth]{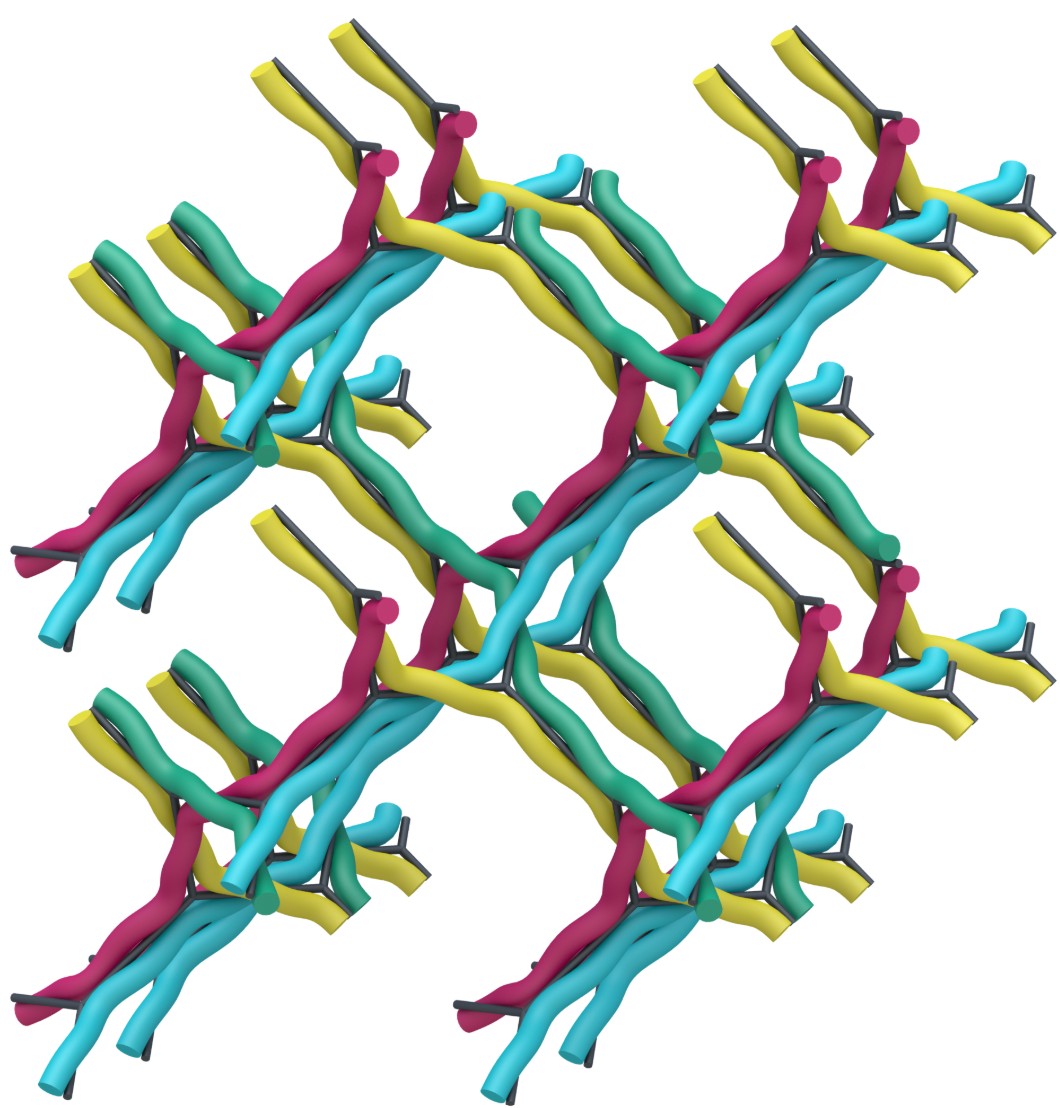}
        \caption{$\left[\frac{0.6}{2}\frac{0.6}{2}\frac{0.6}{2}\frac{0.6}{2}\frac{0.6}{2}\frac{0.6}{2}\right]$}
        \label{fig:0p6on2_0p6on2_0p6on2_0p6on2_0p6on2_0p6on2_extended}
    \end{subfigure}
    \begin{subfigure}[b]{0.3295\textwidth}
        \centering
        \includegraphics[width=\textwidth]{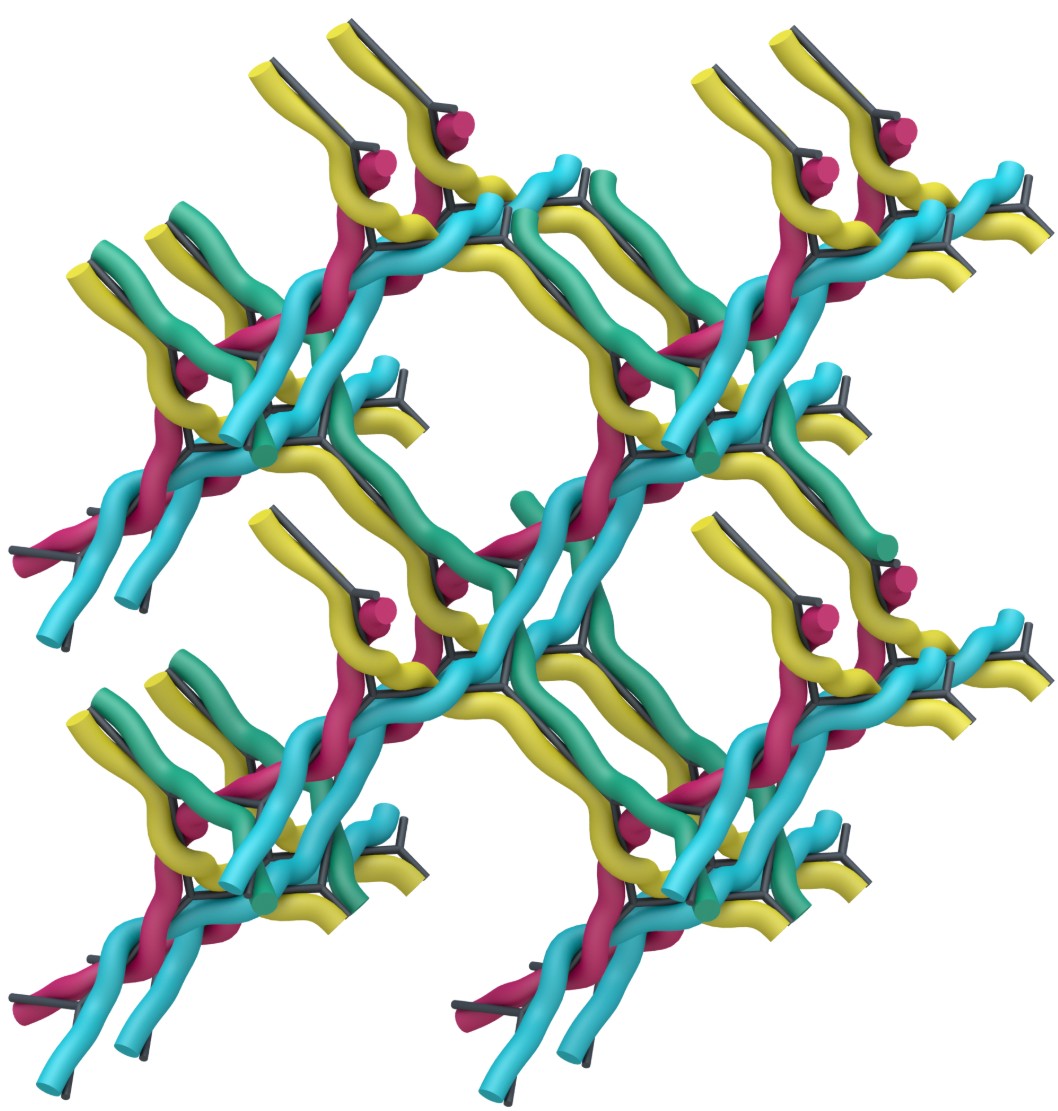}
        \caption{$\left[\frac{\overline{1.4}}{2}\frac{0.6}{2}\frac{\overline{1.4}}{2}\frac{0.6}{2}\frac{\overline{1.4}}{2}\frac{0.6}{2}\right]$}
        \label{fig:n1p4on2_0p6on2_n1p4on2_0p6on2_n1p4on2_0p6on2_extended}
    \end{subfigure}
    \begin{subfigure}[b]{0.3295\textwidth}
        \centering
        \includegraphics[width=\textwidth]{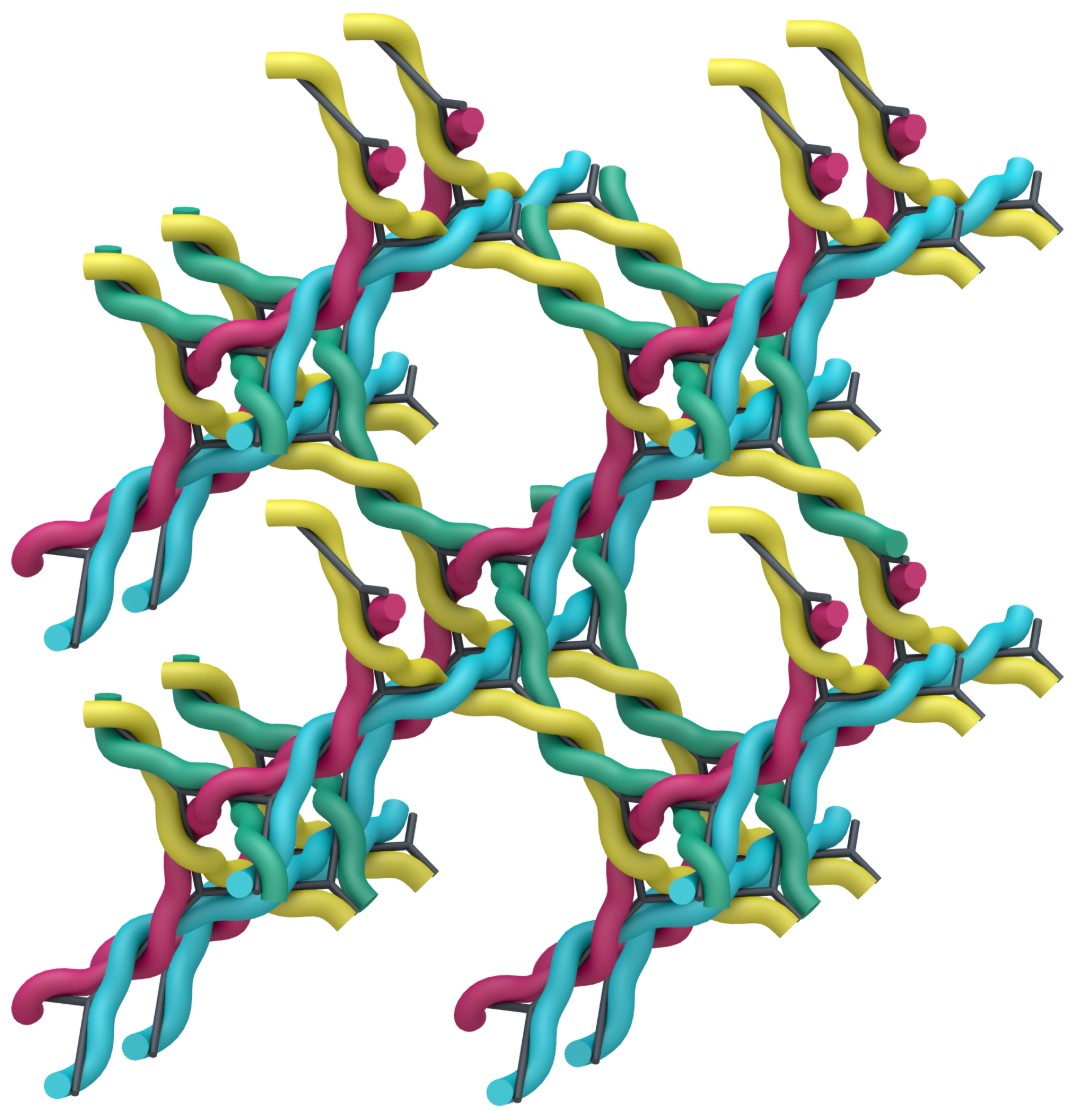}
        \caption{$\left[\frac{\overline{1.4}}{2}\frac{\overline{1.4}}{2}\frac{\overline{1.4}}{2}\frac{\overline{1.4}}{2}\frac{\overline{1.4}}{2}\frac{\overline{1.4}}{2}\right]$}
        \label{fig:n1p4on2_n1p4on2_n1p4on2_n1p4on2_n1p4on2_n1p4on2_extended}
    \end{subfigure}

    \caption{Examples of 3-periodic tangles obtained by aligning single or double helices along the edges of \textbf{srs\textsuperscript{-}}, and connecting them around its vertices. (a) A 3-periodic packing of uniaxial curves. The numbers of strands of helices can be increased in discrete increments to obtain structures with more filament components (b). The degree of twisting can also be increased in discrete increments to obtain tangled structures (c). The filaments axes of the three structures in (d), (e) and (f) are $(1,0,0)$, $(0,1,0)$, and $(0,0,1)$. In particular, structure (d) corresponds to $\Pi^{-}$ \cite{cubic_rod_packings}, with helical filaments rather than straight rods. The filament axes of the three structures in (g), (h) and (i) are $(1,1,1)$, $(-1,1,1)$, $(1,-1,1)$, and $(1,1,-1)$. In particular, structure (g) corresponds to $\Sigma^{+}$ \cite{cubic_rod_packings}, with helical filaments rather than straight rods. The filaments are coloured by those that are parallel; the colours do not mean anything beyond visual clarification.}
    \label{fig:examples_tangle_indices}
\end{figure*}

We present, in Fig.~\ref{fig:examples_tangle_indices}, some examples of 3-periodic tangles constructed on \textbf{srs\textsuperscript{-}}. Fig.~\ref{fig:n0p2on1_n0p2on1_n0p2on1_n0p2on1_0on0_0on0_extended} shows a 3-periodic packing of uniaxial helices, with tangle index $\left[\frac{\overline{0.2}}{1}\frac{\overline{0.2}}{1}\frac{\overline{0.2}}{1}\frac{\overline{0.2}}{1}\frac{0}{0}\frac{0}{0}\right]$. The components of this structure can be separated by parallel planes into a stack of 2-periodic curves, and further separated by other planes into a packing of 1-periodic curves. This demonstrates that certain indices can yield 3-periodic packings of curves of lower periodicity while still using \textbf{srs} as the scaffold. The numbers of components of the helices can be increased in discrete increments to obtain structures with more filament types. This is the case for the 3-periodic tangle displayed in Fig.~\ref{fig:n0p4on2_n0p4on2_n0p2on1_n0p2on1_n0p2on1_n0p2on1_extended}, with tangle index $\left[\frac{\overline{0.4}}{2}\frac{\overline{0.4}}{2}\frac{\overline{0.2}}{1}\frac{\overline{0.2}}{1}\frac{\overline{0.2}}{1}\frac{\overline{0.2}}{1}\right]$, which possesses one additional filament type, forming a 3-periodic packing of biaxial curve trajectories. The components of this structure can also be separated by parallel planes into a stack of 2-periodic curves. The degrees of twisting can also be increased in discrete increments to obtain more tangled structures. The 3-periodic tangle in Fig.~\ref{fig:1p6on2_1p6on2_n0p2on1_n0p2on1_n0p2on1_n0p2on1_extended}, with tangle index $\left[\frac{1.6}{2}\frac{1.6}{2}\frac{\overline{0.2}}{1}\frac{\overline{0.2}}{1}\frac{\overline{0.2}}{1}\frac{\overline{0.2}}{1}\right]$, is indeed more tangled than the previous one. Moreover, although its filaments have the same directions as those of the previous structure, it cannot be separated into a stack of 2-periodic curves, further demonstrating its increased complexity. The middle row of Fig.~\ref{fig:examples_tangle_indices} shows structures with three directions of filaments lying along the $(1,0,0)$, $(0,1,0)$, and $(0,0,1)$ axes. The structure in Fig.~\ref{fig:n0p4on2_n0p4on2_n0p4on2_n0p4on2_n0p4on2_n0p4on2_extended} corresponds to the $\Pi^{-}$ rod packing, a well-known rod packing in structural chemistry \cite{cubic_rod_packings}, with helical filaments rather than straight rods. The bottom row shows structures with four directions of filaments lying along the $(1,1,1)$, $(-1,1,1)$, $(1,-1,1)$, and $(1,1,-1)$ axes. The structure in Fig.~\ref{fig:0p6on2_0p6on2_0p6on2_0p6on2_0p6on2_0p6on2_extended} corresponds to the $\Sigma^{+}$ rod packing \cite{cubic_rod_packings}, with helical filaments rather than straight rods.

The tangle index also provides valuable geometric information about the structure. For example, the space group of a given 3-periodic tangle, in its configuration along the edges of \textbf{srs}, is entirely determined by the pattern of the tangle index. An index of the type $\left[\left(\frac{t}{n}\right)^6\right]$ corresponds to a structure of the highest symmetry, $I4_132$, the same space group as \textbf{srs}. This is the case for the structures in Figs.~\ref{fig:n0p4on2_n0p4on2_n0p4on2_n0p4on2_n0p4on2_n0p4on2_extended}, \ref{fig:1p6on2_1p6on2_1p6on2_1p6on2_1p6on2_1p6on2_extended}, \ref{fig:0p6on2_0p6on2_0p6on2_0p6on2_0p6on2_0p6on2_extended}, and \ref{fig:n1p4on2_n1p4on2_n1p4on2_n1p4on2_n1p4on2_n1p4on2_extended}. Indices of the type $\left[\frac{t_1}{n_1}\frac{t_2}{n_2}\frac{t_1}{n_1}\frac{t_2}{n_2}\frac{t_1}{n_1}\frac{t_2}{n_2}\right]$, such as those of the structures displayed in Figs.~\ref{fig:1p6on2_n0p4on2_1p6on2_n0p4on2_1p6on2_n0p4on2_extended} and \ref{fig:n1p4on2_0p6on2_n1p4on2_0p6on2_n1p4on2_0p6on2_extended}, are less symmetric with space group $R32$. The full list of space groups for each index type is given in the Supplementary Information.

The geometric complexity of the entanglement can be measured through the \emph{total twist}. We define the \emph{total twist} to be the sum of the absolute values of the $t_i$'s in the tangle index, where the sum is taken over the tangle index with smaller $n_i$'s among the two equivalent indices associated with the enantiomers of \textbf{srs}. This constitutes a measure of entanglement complexity, because the greater the absolute values of the degrees of twisting, the more tangled the structure. The two structures shown in Figs.~\ref{fig:n0p4on2_n0p4on2_n0p4on2_n0p4on2_n0p4on2_n0p4on2_extended} and \ref{fig:1p6on2_1p6on2_1p6on2_1p6on2_1p6on2_1p6on2_extended}, have total twist $2.4$ and $9.6$, respectively, which reflects that the latter is more tangled than the former. The total twist is a measure of complexity for a 3-periodic tangle in a specific geometric realisation inherited from the underlying scaffold; it is not invariant under isotopy deformations. Further details on this measure are provided in the Supplementary Information.

Two structures with indices $\left[\frac{t_1}{n_1}\frac{t_2}{n_2}\frac{t_3}{n_3}\frac{t_4}{n_4}\frac{t_5}{n_5}\frac{t_6}{n_6}\right]$ and $\left[\frac{t_1 + n_1k_1}{n_1}\frac{t_2 + n_2k_2}{n_2}\frac{t_3 + n_3k_3}{n_3}\frac{t_4 + n_4k_4}{n_4}\frac{t_5 + n_5k_5}{n_5}\frac{t_6 + n_6k_6}{n_6}\right]$, where the $k_i$'s are integers, share the same filament axes. This is the case, for example, for the structures shown in Figs.~\ref{fig:n0p4on2_n0p4on2_n0p2on1_n0p2on1_n0p2on1_n0p2on1_extended} and \ref{fig:1p6on2_1p6on2_n0p2on1_n0p2on1_n0p2on1_n0p2on1_extended}, with tangle indices $\left[\frac{\overline{0.4}}{2}\frac{\overline{0.4}}{2}\frac{\overline{0.2}}{1}\frac{\overline{0.2}}{1}\frac{\overline{0.2}}{1}\frac{\overline{0.2}}{1}\right]$ and $\left[\frac{1.6}{2}\frac{1.6}{2}\frac{\overline{0.2}}{1}\frac{\overline{0.2}}{1}\frac{\overline{0.2}}{1}\frac{\overline{0.2}}{1}\right]$, respectively.
We define as \emph{twist class} the set of all $t_i +n_ik$'s, where $k$ is an integer, which correspond to degrees of twisting that differ by full $2\pi$ twists. It suffices to determine the filament axes of the 3-periodic tangle with tangle index $\left[\frac{t_1}{n_1}\frac{t_2}{n_2}\frac{t_3}{n_3}\frac{t_4}{n_4}\frac{t_5}{n_5}\frac{t_6}{n_6}\right]$ to obtain those of any 3-periodic tangle with tangle index $\left[\frac{t_1 + n_1k_1}{n_1}\frac{t_2 + n_2k_2}{n_2}\frac{t_3 + n_3k_3}{n_3}\frac{t_4 + n_4k_4}{n_4}\frac{t_5 + n_5k_5}{n_5}\frac{t_6 + n_6k_6}{n_6}\right]$.
Further discussions regarding filament axes are provided in a later section.

The TangleBase\textsuperscript{3P} database catalogues the simplest 3-periodic tangles on \textbf{srs} formed by single and double helices, including the examples presented in Fig.~\ref{fig:examples_tangle_indices}, as well as other structures, with over seventy recorded at the time of writing. These structures are organised by and can be retrieved using the notions described previously, including the number of strands in the helices forming the 3-periodic tangles, the number of distinct filament axes, the space groups, and the twist classes. This facilitates the retrieval of structures with similar geometric properties. Each page dedicated to a given tangle index displays the total twist and the space group of the corresponding 3-periodic tangle.

\section*{Relaxation and isotopy deformations}
When a 3-periodic tangle is relaxed, deforming its curve components in space does not alter its overall entanglement complexity, provided that the curves are neither cut nor glued. Mathematically, this corresponds to the topological notion of \emph{ambient isotopy}, and two structures that can be deformed into one another in this manner are said to be \emph{isotopic}, or to belong to the same \emph{isotopy class}. For instance, the helical components of the 3-periodic tangles shown in Figs.~\ref{fig:n0p2on1_n0p2on1_n0p2on1_n0p2on1_0on0_0on0_extended}, \ref{fig:n0p4on2_n0p4on2_n0p2on1_n0p2on1_n0p2on1_n0p2on1_extended}, and \ref{fig:n0p4on2_n0p4on2_n0p4on2_n0p4on2_n0p4on2_n0p4on2_extended} can be deformed into straight lines using, for example, a tightening algorithm such as PB-SONO \cite{ideal_periodic}, which implies that they are isotopic to rod packings.

In this relaxed state, it is natural to consider a unit cell of a given 3-periodic tangle to obtain topological quantities that characterise the structure. These topological quantities are called \emph{isotopy invariants}, as they are stable under isotopy deformations. Most of these invariants are computed using crossing diagrams or, in the case of 3-periodic tangles, \emph{tridiagrams}, which are sets of three projections of the unit cell along three non-coplanar axes, to which one adds symbols such as crossings to indicate the over-under information \cite{ANDRIAMANALINA2025109346}. 
Given a 3-periodic tangle $K$, one example of an invariant is the \emph{crossing number with respect to a given unit cell $U$}, denoted by $c(K,U)$. It is defined as the minimum $a^2+b^2+c^2$ over all tridiagrams obtained from $U$, where $a$, $b$, and $c$ are the crossings associated with each diagram that constitutes a tridiagram. A triplet $a,b,c$ that realises the crossing number with respect to $U$ is called the \emph{minimum crossing number triplet with respect to $U$}.
The crossing number $c(K,U)$ can be minimised over all unit cells to obtain the \emph{crossing number of $K$} \cite{ANDRIAMANALINA2025109346}. A triplet $a,b,c$ that realises the crossing number is called the \emph{minimum crossing number triplet of $K$}.
Although well defined, the crossing number is difficult to compute in practice and is determined manually, yielding an upper bound rather than necessarily the exact value. Indeed, there are two main difficulties. Firstly, the same unit cell can be represented by infinitely many different tridiagrams, each with its own triplet of crossings $a,b,c$. Finding the minimum is challenging, except in the case of rod packings and some specific examples \cite{andriamanalina2025untanglingnumber3periodictangles}. Secondly, a given 3-periodic tangle possesses infinitely many possible unit cells, making it also challenging to find the minimum crossing number over all of them.
In practice, the search for a good upper bound is guided by a few principles. First, unit cells with fewer curve components are likely to give rise to fewer crossings. Second, straight curves that are parallel to the edges of the cube delimiting a unit cell have no crossings with other curves in one of the three diagrams of the tridiagram. Third, curves that cannot be straightened should be placed along a diagonal axis, such as the direction $(1,1,1)$, as this tends to distribute the crossings more evenly among the three diagrams of the tridiagram.
Another example of an invariant is the \emph{untangling number with respect to $U$}, which is the minimum number of crossing changes, similar to allowing curves to pass through each other, needed to transform $U$ into a unit cell of a \emph{ground state}.
A 3-periodic tangle is considered a \emph{ground state} with respect to a given unit cell if its crossing number with respect to that unit cell is the least among all 3-periodic tangles that can be connected by finitely many crossing changes. In general, this least value coincides with the minimum number of intersections between the curves in the diagrams constituting a tridiagram. For example, the crossings in diagrams of rod packings arise only because non-parallel straight lines must intersect when projected onto a planar surface such as a diagram.
Therefore, these ground states are, where crossing diagrams are concerned, the least tangled 3-periodic tangles, with rod packings being typical examples. Several 3-periodic tangles may realise this least crossing number. For example, the $\Pi^{+}$ rod packing and its mirror image $\Pi^{-}$ have the same minimum crossing number triplet with respect to their unit cells associated with their symmetry groups \cite{cubic_rod_packings}, and they can be transformed into one another by changing two crossings. Because of this, not all ground states realise the untangling number of a given 3-periodic tangle, since it may be easier to transform its unit cell into that of one ground state, such as $\Pi^{+}$, than into that of another, such as $\Pi^{-}$. The ground states that realise the untangling number of a given 3-periodic tangle are called the \emph{nearest ground states}.
Similarly to the crossing number, the untangling number with respect to $U$ can be minimised over all unit cells to give the \emph{minimum untangling number of $K$} \cite{andriamanalina2025untanglingnumber3periodictangles}. A third invariant is the \emph{normalised crossing number with respect to $U$}, defined as $c(K,U)/c(K_0,U_0)$, where $K_0$ is a ground state of $K$ and $U_0$ its unit cell connected to $U$ by finitely many crossing changes. This invariant is defined only when $c(K_0,U_0)$ is not zero.

\begin{figure*}[p]
     \begin{subfigure}[b]{0.2455\textwidth}
    \centering
        \includegraphics[width=0.6\textwidth]{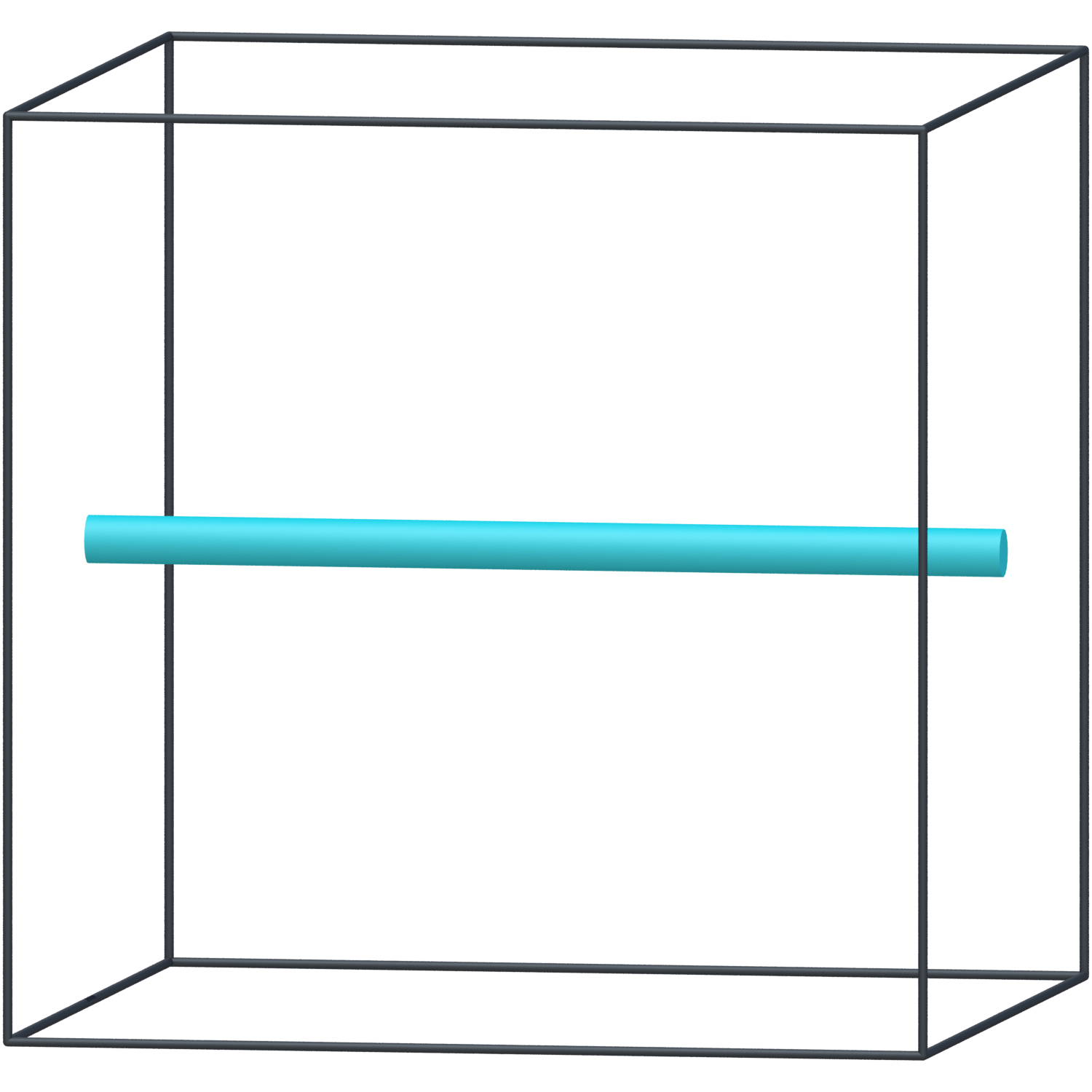}
        \caption{0,0,0; $\left[ \frac{0}{0}\frac{0}{0}\frac{\overline{0.2}}{1}
        \frac{\overline{0.2}}{1}\frac{\overline{0.2}}{1}\frac{\overline{0.2}}{1} \right]$}\label{fig:unidirectional_cylinders_uc}
    \end{subfigure}
    \begin{subfigure}[b]{0.2455\textwidth}
    \centering
        \includegraphics[width=0.6\textwidth]{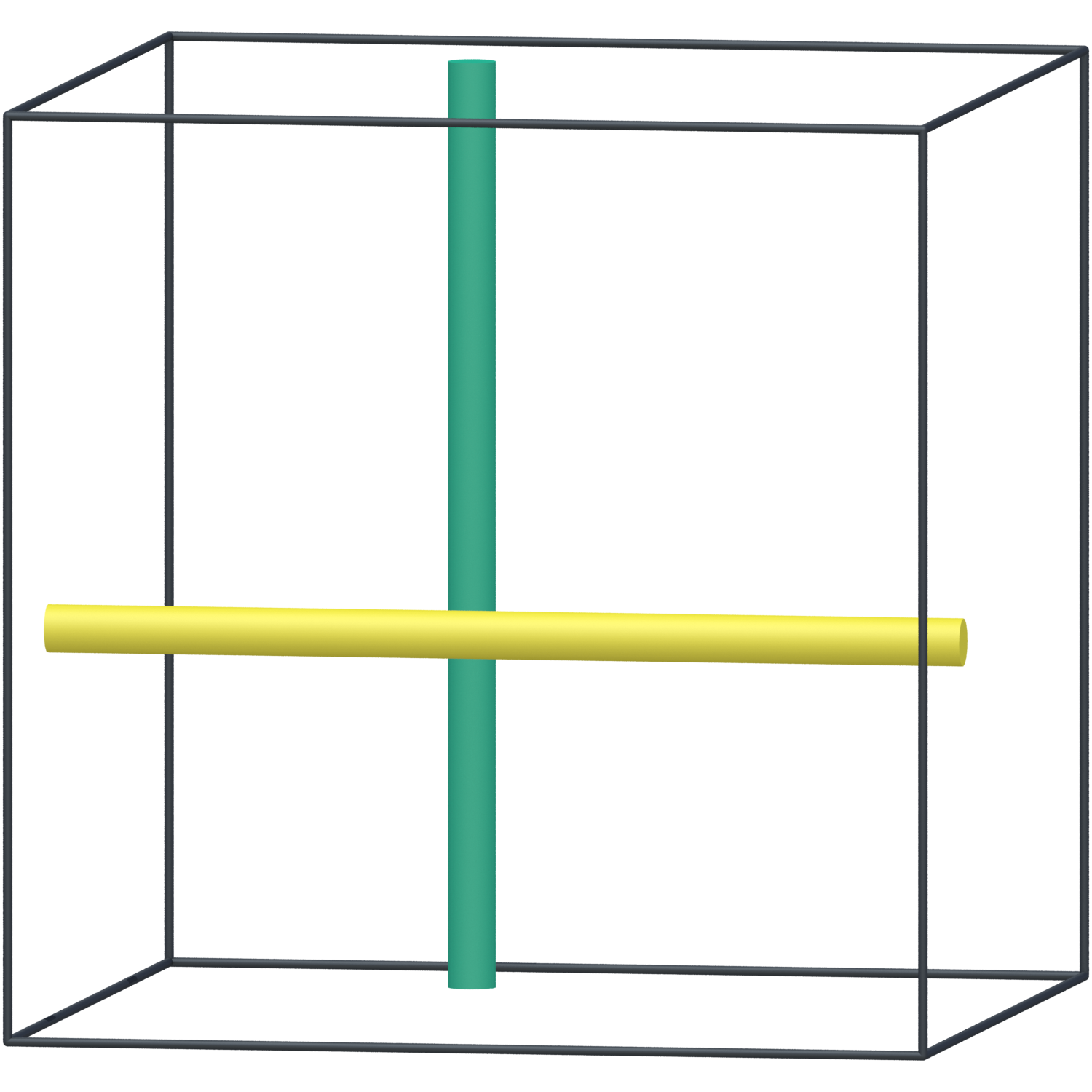}
        \caption{(1,0,0); $\left[ \frac{\overline{0.4}}{2}\frac{0.6}{2}\frac{\overline{0.4}}{2}\frac{\overline{0.4}}{2}\frac{\overline{0.4}}{2}\frac{\overline{0.4}}{2} \right]$}\label{fig:bidirectional_cylinders_uc}
    \end{subfigure}
    \begin{subfigure}[b]{0.2455\textwidth}
    \centering
        \includegraphics[width=0.6\textwidth]{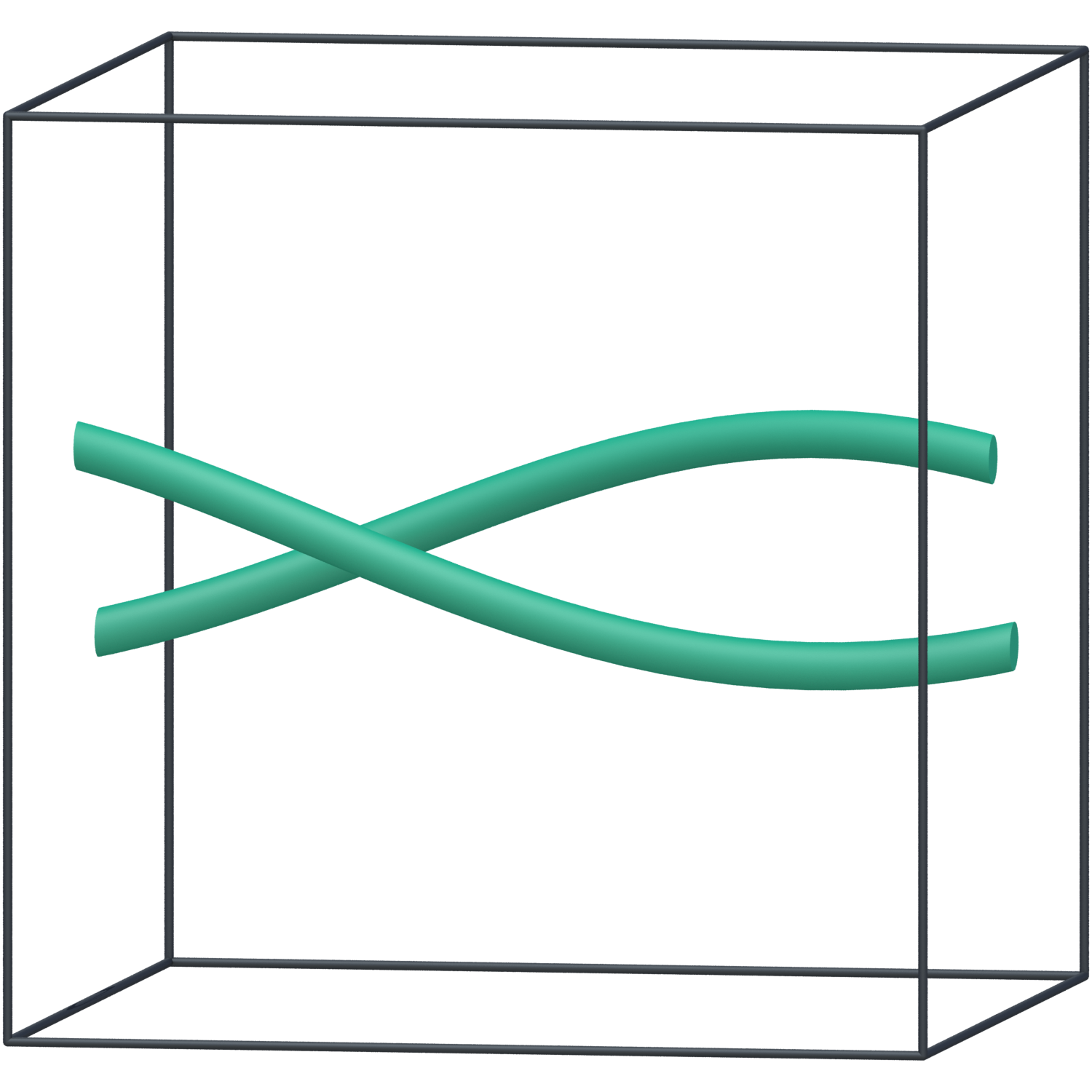}
        \caption{1,1,0; $\left[\frac{0.6}{2}\frac{0.6}{2}\frac{0.6}{2}\frac{\overline{0.4}}{2}\frac{\overline{0.4}}{2}\frac{\overline{0.4}}{2} \right]$}\label{fig:helices_plus_uc}
    \end{subfigure}
    \begin{subfigure}[b]{0.2455\textwidth}
    \centering
        \includegraphics[width=0.6\textwidth]{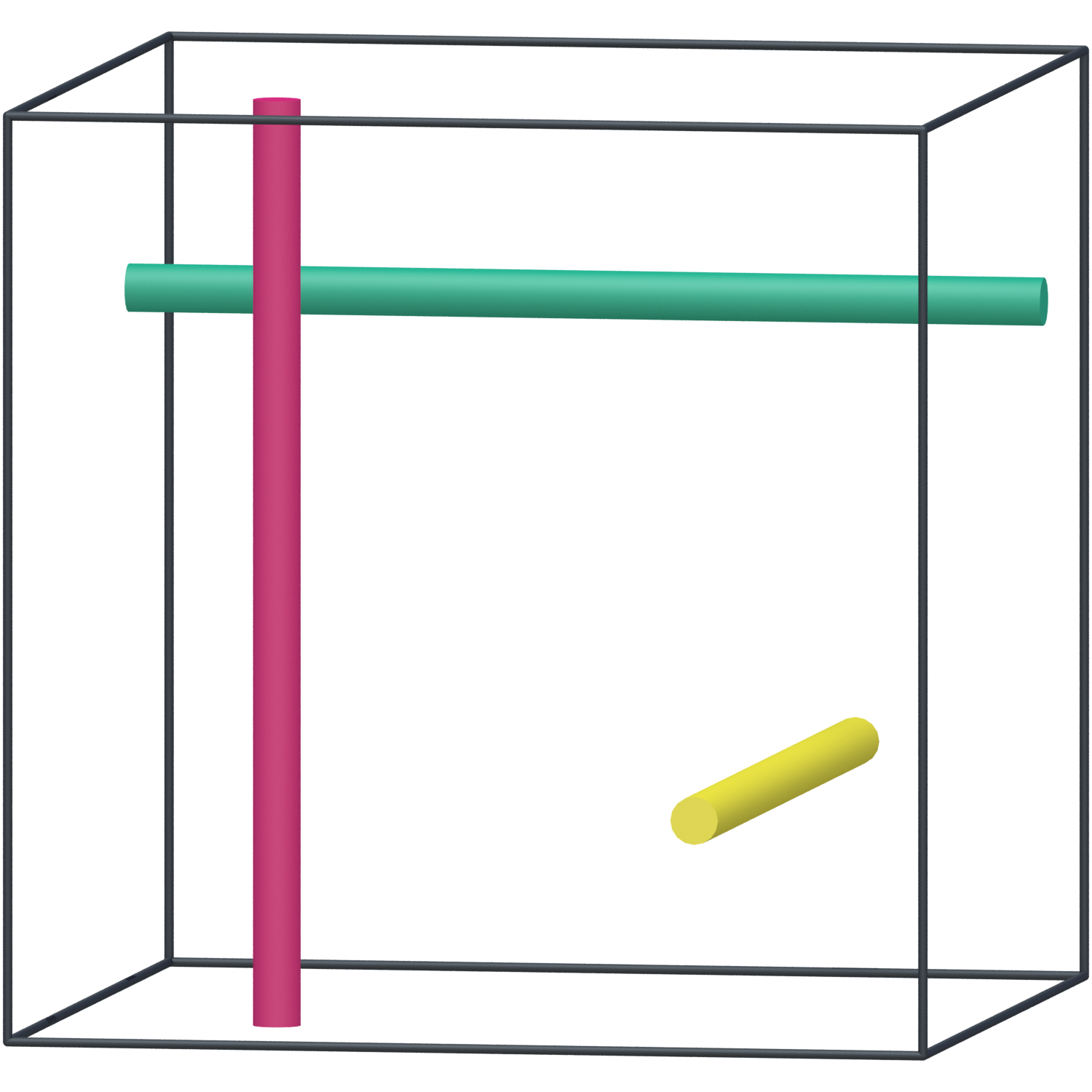}
        \caption{1,1,1; $\left[\frac{0.3}{1}\frac{0.6}{2}\frac{0.6}{2}\frac{0.3}{1}\frac{0.3}{1}\frac{0.6}{2}\right]$; $\Pi^{\star}$}\label{fig:pi_star_uc}
    \end{subfigure}

    \vskip\baselineskip
    
    \begin{subfigure}[b]{0.2455\textwidth}
    \centering
        \includegraphics[width=0.6\textwidth]{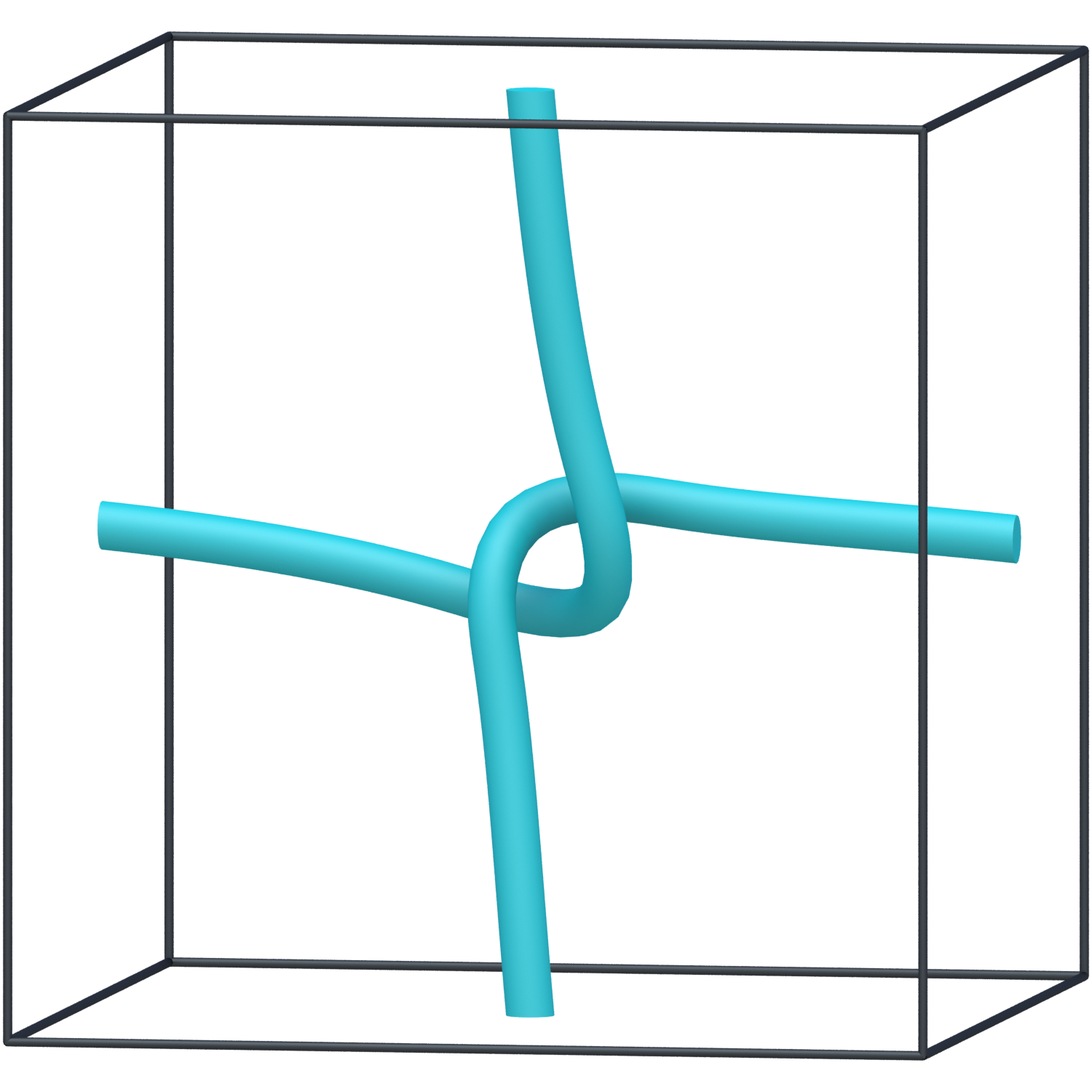}
        \caption{2,1,1; $\left[\frac{0.3}{1}\frac{1.6}{2}\frac{\overline{0.4}}{2}\frac{0.3}{1}\frac{0.3}{1}\frac{\overline{0.4}}{2}\right]$}\label{fig:unidirectional_cylinders_1,1,2_1_minus_uc}
    \end{subfigure}
    \begin{subfigure}[b]{0.2455\textwidth}
    \centering
        \includegraphics[width=0.6\textwidth]{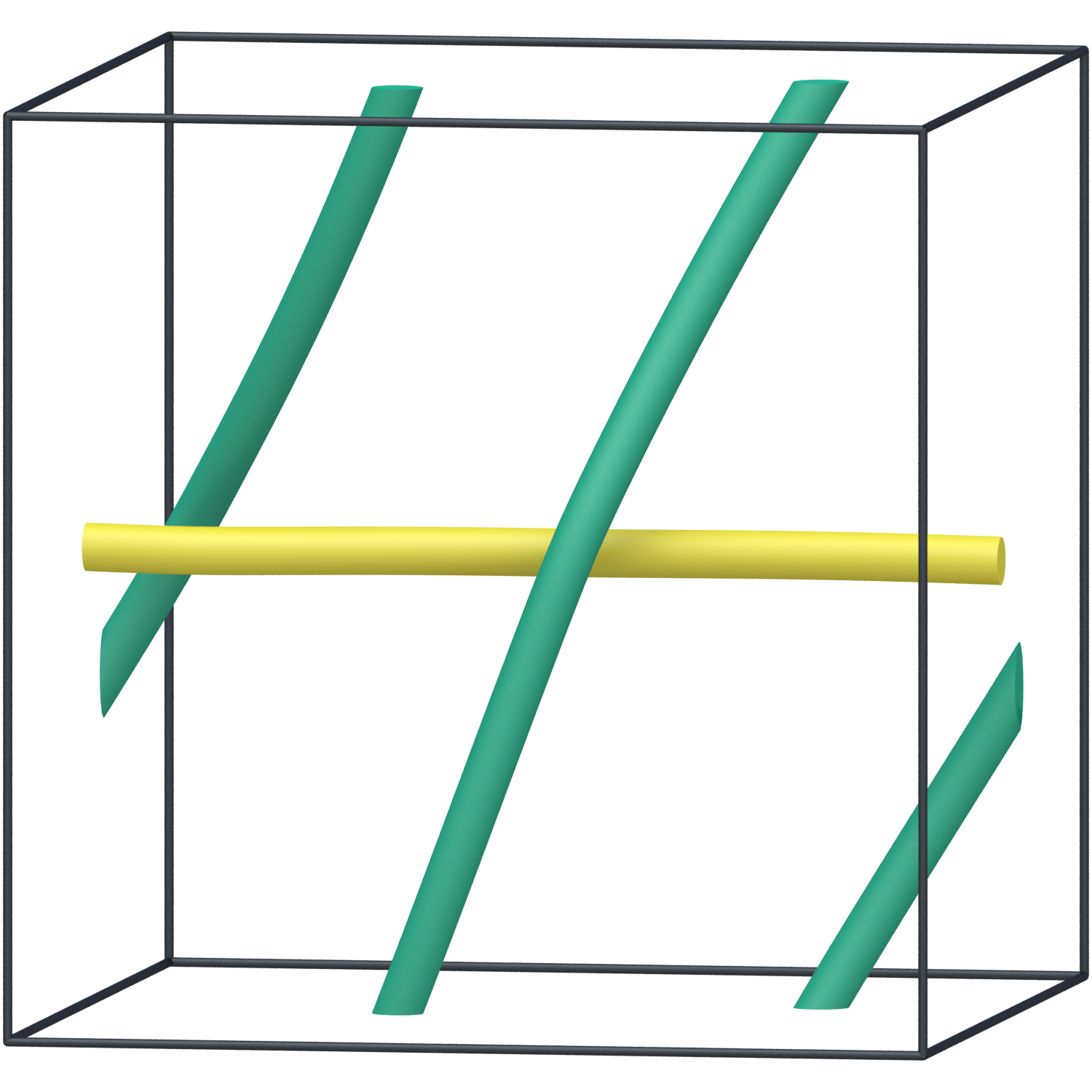}
        \caption{2,2,1; $\left[\frac{\overline{0.4}}{2}\frac{0.6}{2}\frac{1.6}{2}\frac{\overline{0.4}}{2}\frac{\overline{0.4}}{2}\frac{\overline{0.4}}{2} \right]$}\label{fig:bidirectional_cylinders_1,2,2_1_uc}
    \end{subfigure}
    \begin{subfigure}[b]{0.2455\textwidth}
    \centering
        \includegraphics[width=0.6\textwidth]{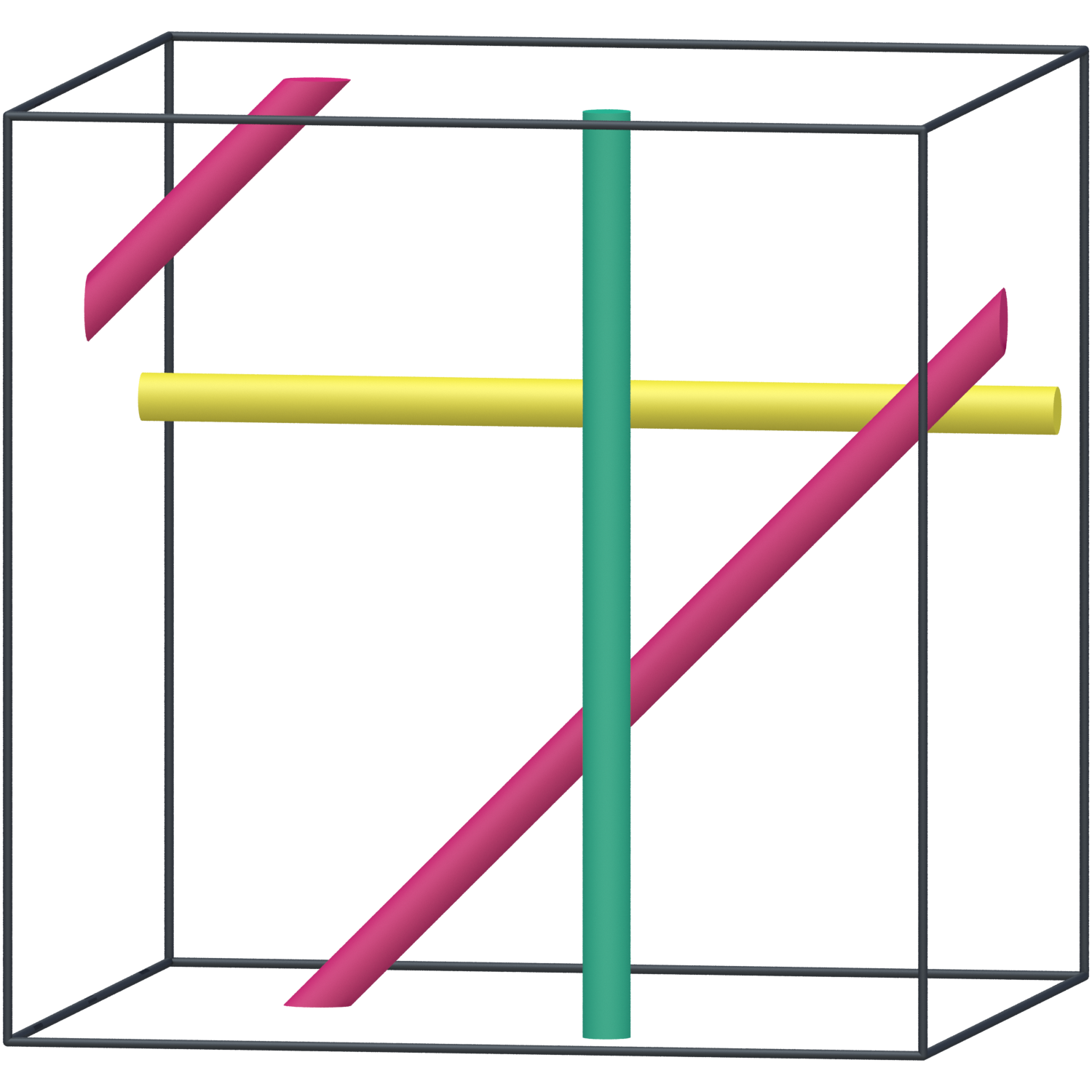}
        \caption{3,0,0; $\left[\frac{0}{0}\frac{0.6}{2}\frac{0.1}{2}\frac{0.1}{2}\frac{\overline{0.9}}{2}\frac{\overline{0.9}}{2}\right]$}\label{fig:tridirectional_cylinders_uc}
    \end{subfigure}
    \begin{subfigure}[b]{0.2455\textwidth}
    \centering
        \includegraphics[width=0.6\textwidth]{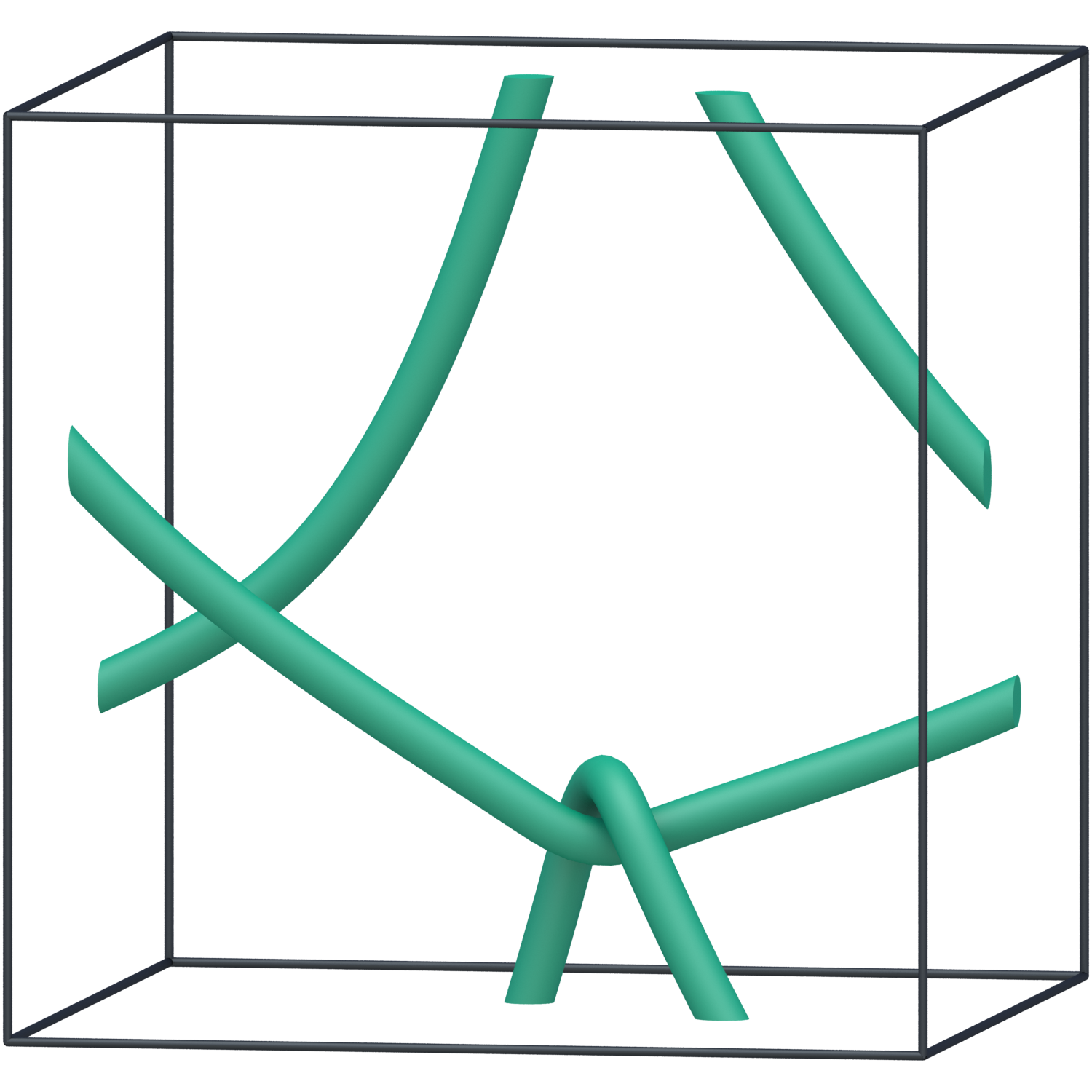}
        \caption{3,1,2; $\left[\frac{\overline{1.4}}{2}\frac{0.6}{2}\frac{0.6}{2}\frac{\overline{0.4}}{2}\frac{\overline{0.4}}{2}\frac{\overline{0.4}}{2} \right]$}\label{fig:helices_plus_1,2,3_1_uc}
    \end{subfigure}

    \vskip\baselineskip
    
    \begin{subfigure}[b]{0.2455\textwidth}
    \centering
        \includegraphics[width=0.6\textwidth]{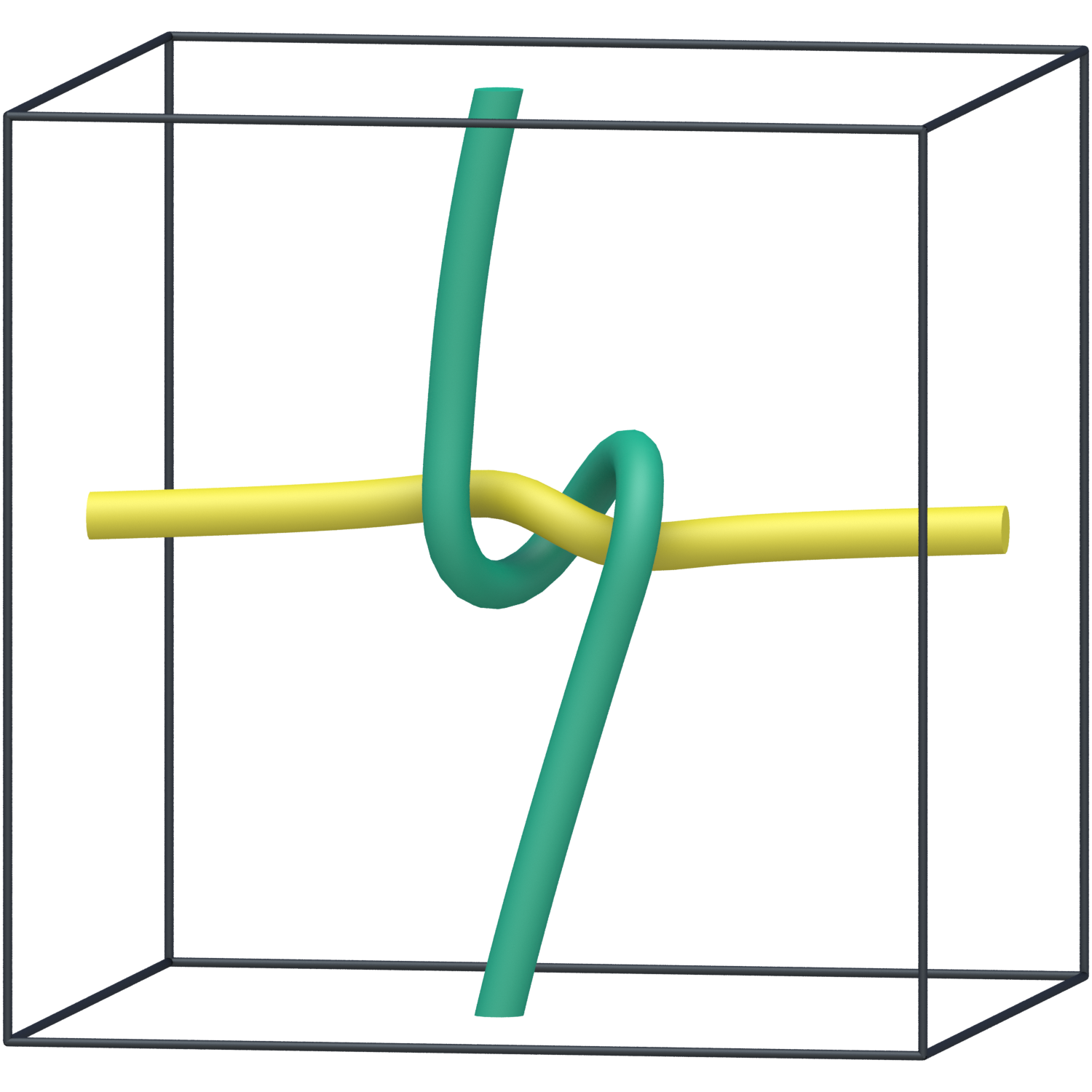}
        \caption{3,2,1; $\left[\frac{0}{0}\frac{2.6}{2}\frac{0.3}{1}\frac{0.3}{1}\frac{0.3}{1}\frac{0.3}{1}\right]$}\label{fig:bidirectional_cylinders_1,2,3_1_plus_uc}
    \end{subfigure}
    \begin{subfigure}[b]{0.2455\textwidth}
    \centering
        \includegraphics[width=0.6\textwidth]{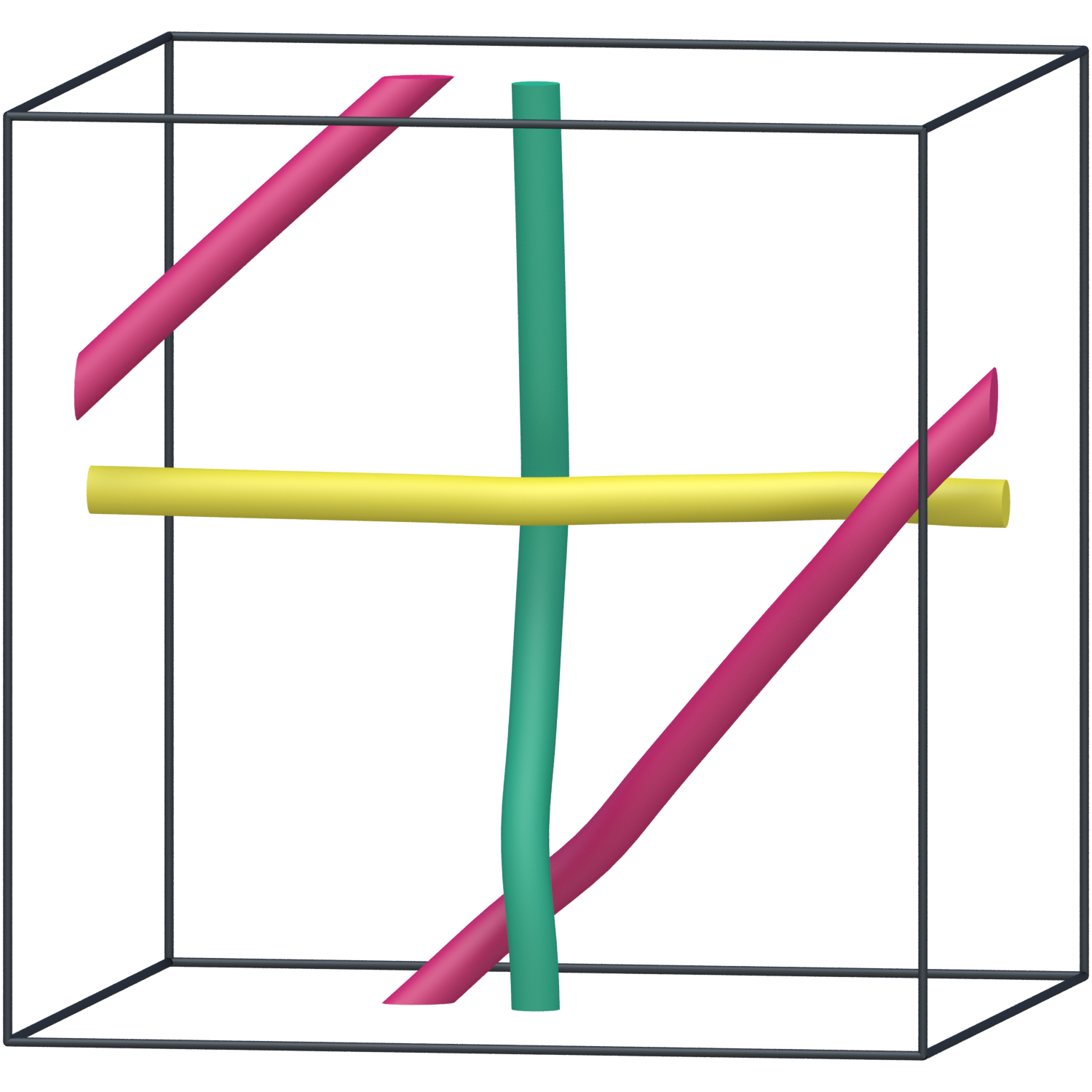}
        \caption{3,2,2; $\left[\frac{0}{0}\frac{\overline{1.4}}{2}\frac{0.1}{2}\frac{0.1}{2}\frac{\overline{0.9}}{2}\frac{\overline{0.9}}{2}\right]$}\label{fig:tridirectional_cylinders_plus_2,2,3_1_uc}
    \end{subfigure}
    \begin{subfigure}[b]{0.2455\textwidth}
    \centering
        \includegraphics[width=0.6\textwidth]{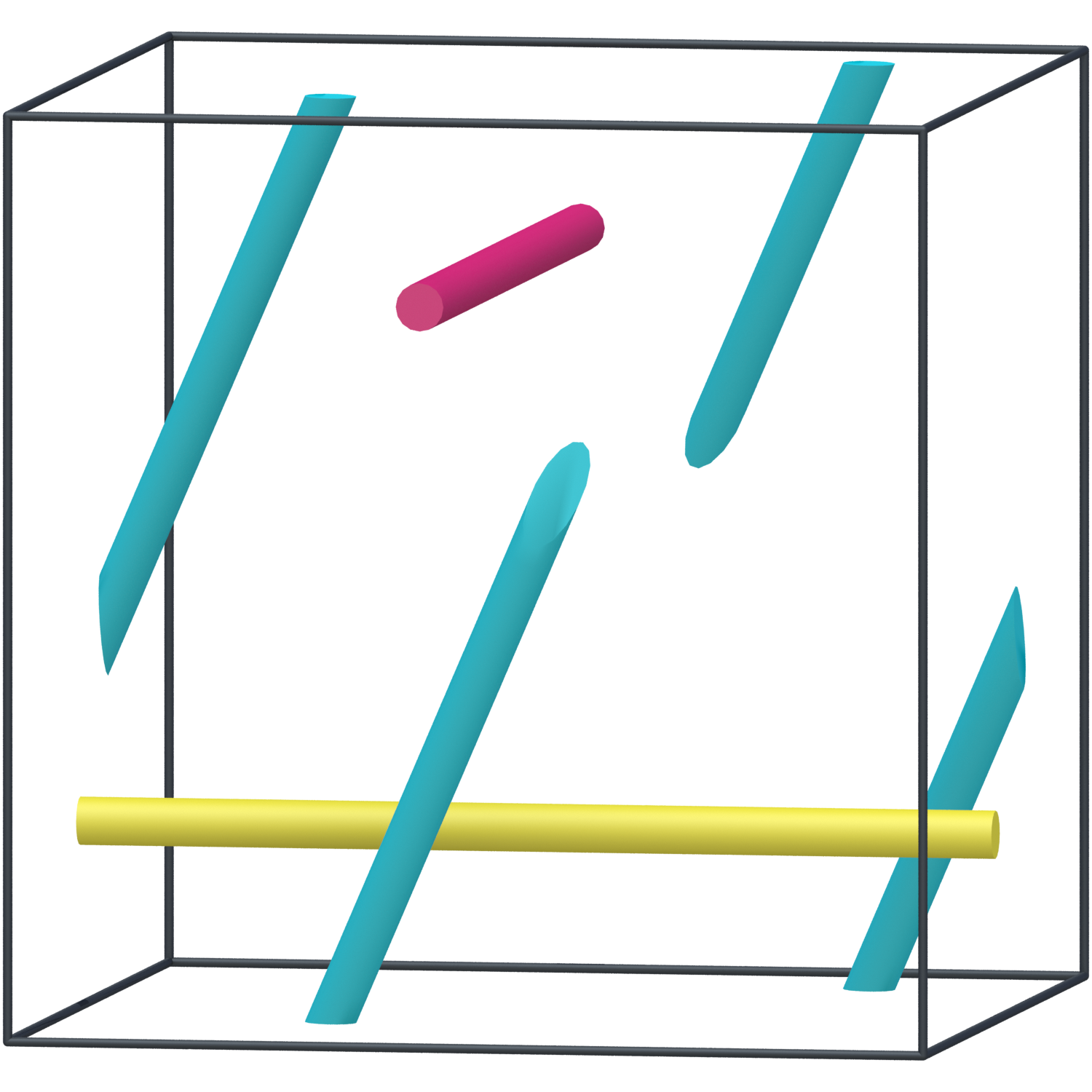}
        \caption{2,2,3; $\left[\frac{1.6}{2}\frac{\overline{0.4}}{2}\frac{\overline{0.4}}{2}\frac{\overline{0.4}}{2}\frac{\overline{0.4}}{2}\frac{\overline{0.4}}{2}\right]$; $\Pi^{+}$}\label{fig:pi_plus_smallest_uc}
    \end{subfigure}    
    \begin{subfigure}[b]{0.2455\textwidth}
    \centering
        \includegraphics[width=0.6\textwidth]{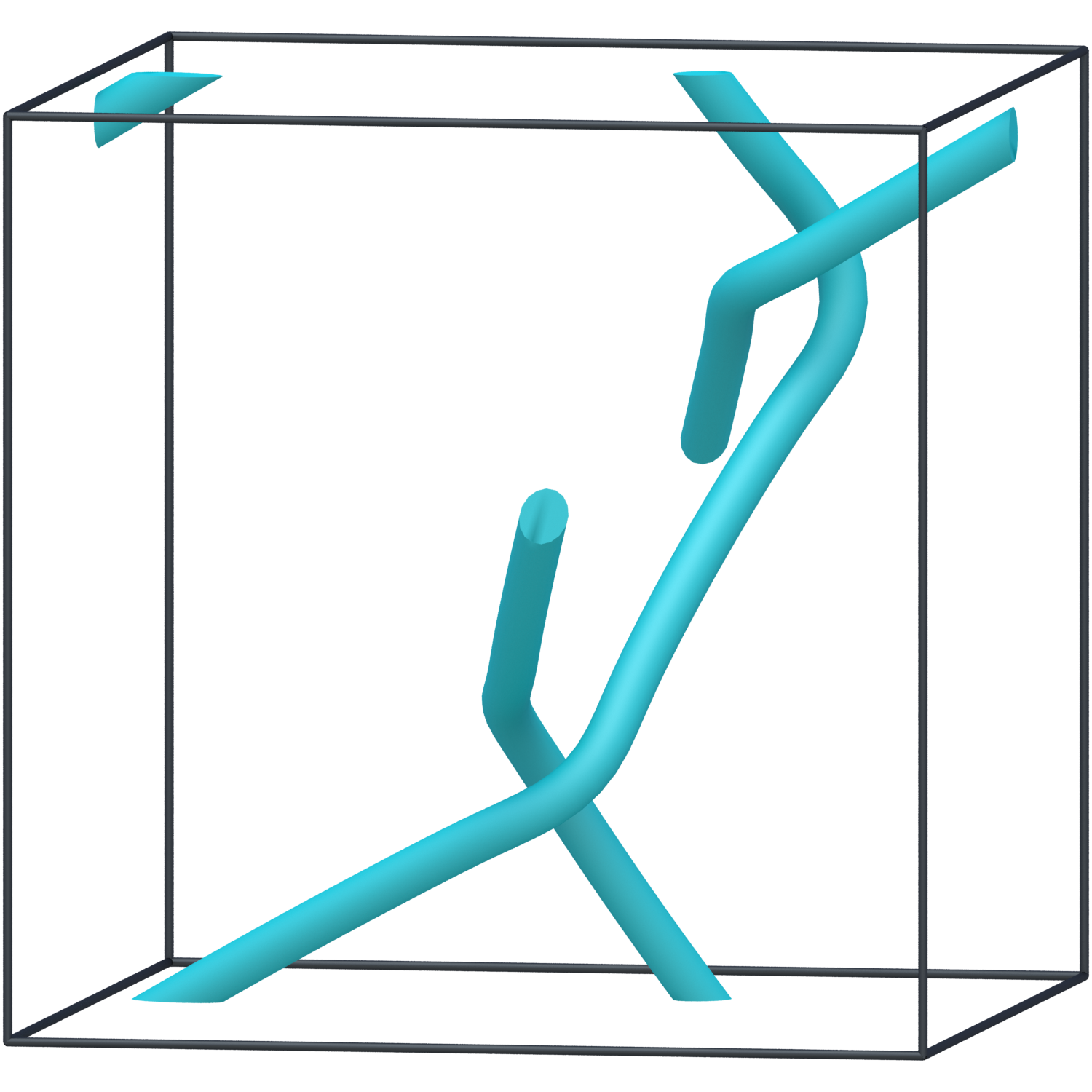}
        \caption{2,3,2; $\left[\frac{\overline{0.2}}{1}\frac{\overline{0.2}}{1}\frac{\overline{0.2}}{1}\frac{\overline{0.2}}{1}\frac{\overline{1.4}}{2}\frac{\overline{1.4}}{2}\right]$}\label{fig:unidirectional_cylinders_2,3,2_1_plus_uc}
    \end{subfigure}

    \vskip\baselineskip
    
    \begin{subfigure}[b]{0.2455\textwidth}
    \centering
        \includegraphics[width=0.6\textwidth]{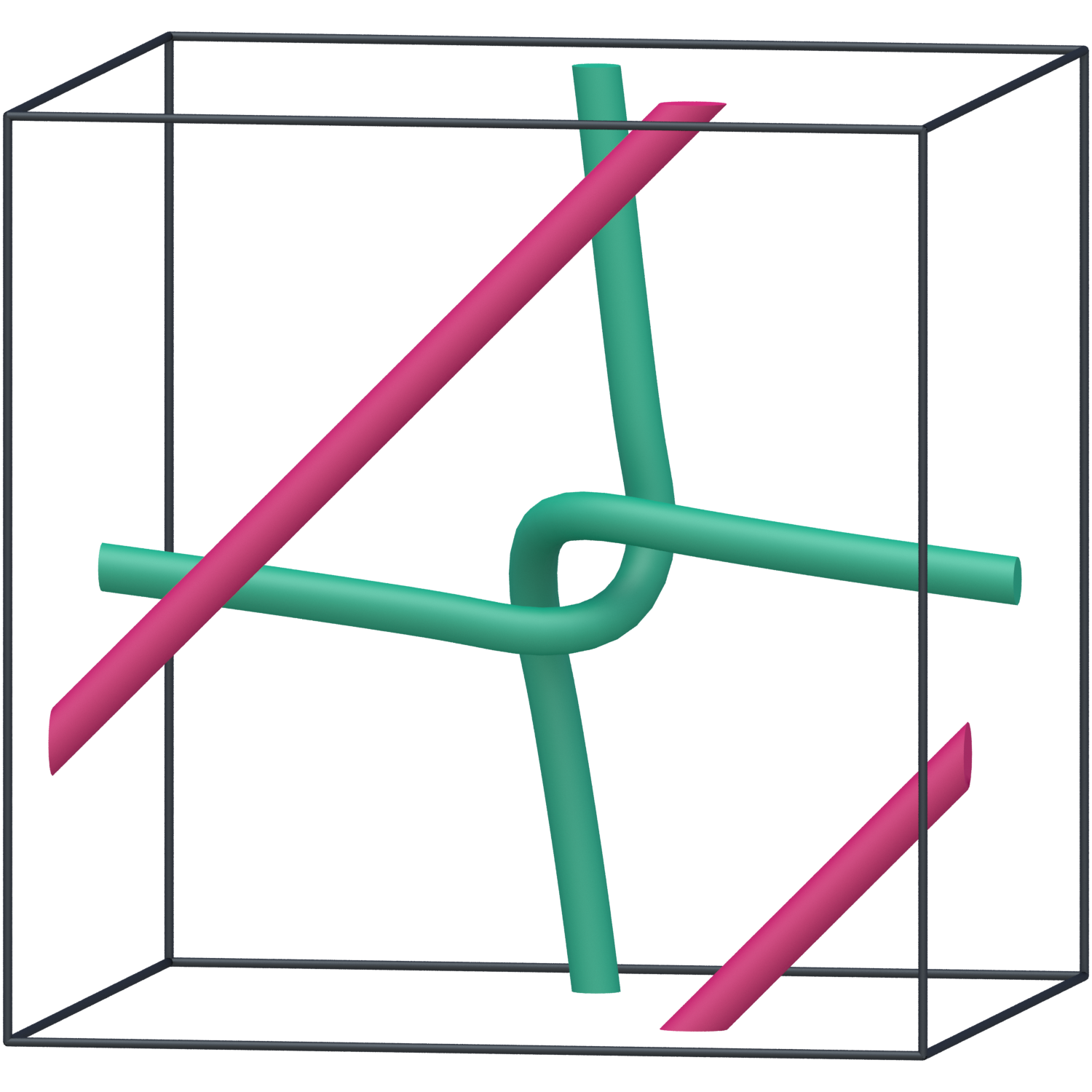}
        \caption{4,1,1; $\left[\frac{\overline{1.4}}{2}\frac{0.6}{2}\frac{\overline{0.4}}{2}\frac{\overline{0.4}}{2}\frac{\overline{0.4}}{2}\frac{\overline{0.4}}{2} \right]$}\label{fig:unidirectional_cylinders_1,1,4_1_plus_uc}
    \end{subfigure}
    \begin{subfigure}[b]{0.2455\textwidth}
    \centering
        \includegraphics[width=0.6\textwidth]{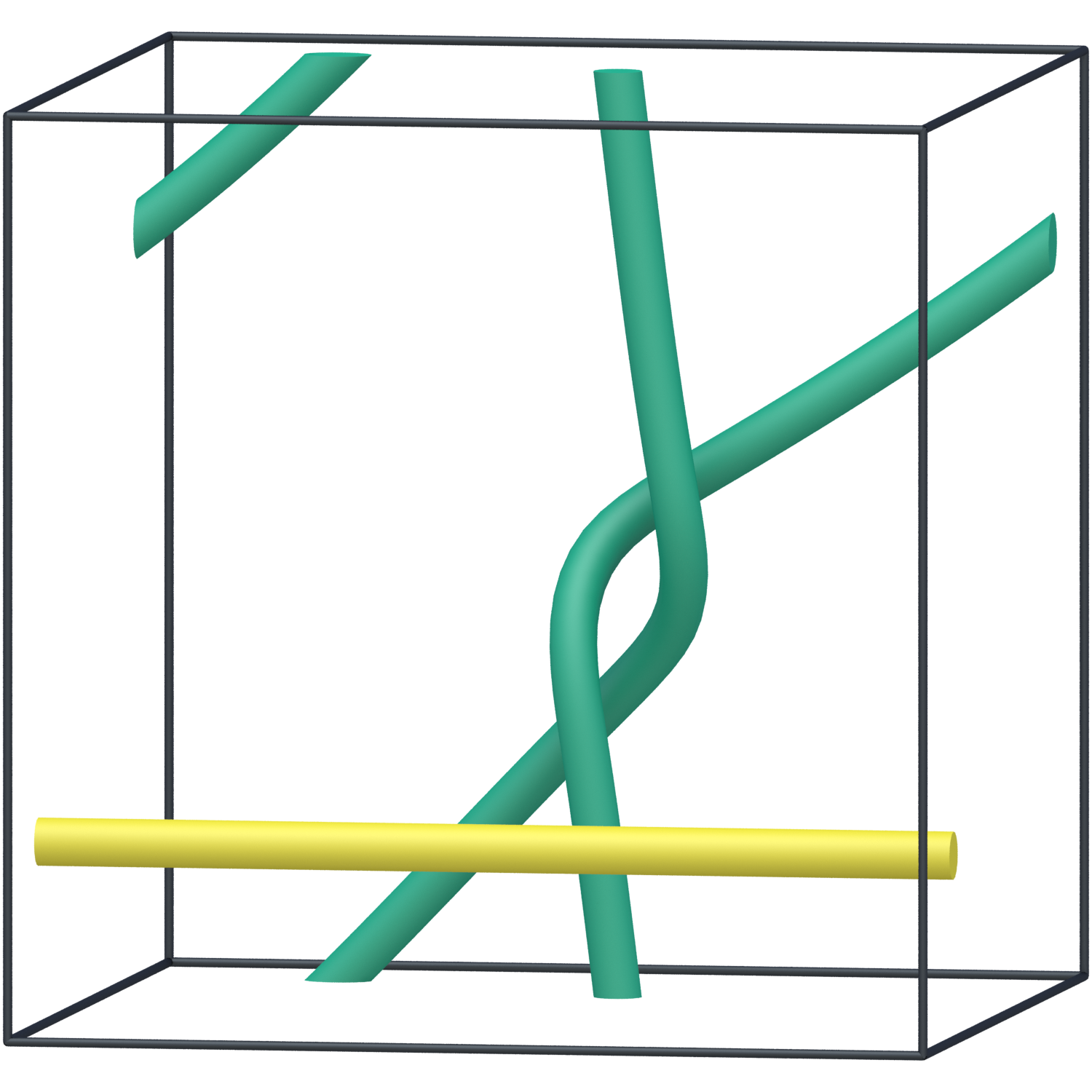}
        \caption{4,1,1; $\left[\frac{1.6}{2}\frac{0.6}{2}\frac{\overline{0.4}}{2}\frac{\overline{0.4}}{2}\frac{\overline{0.4}}{2}\frac{\overline{0.4}}{2}\right]$}\label{fig:bidirectional_cylinders_1,1,4_1_minus_uc}
    \end{subfigure}
    \begin{subfigure}[b]{0.2455\textwidth}
    \centering
        \includegraphics[width=0.6\textwidth]{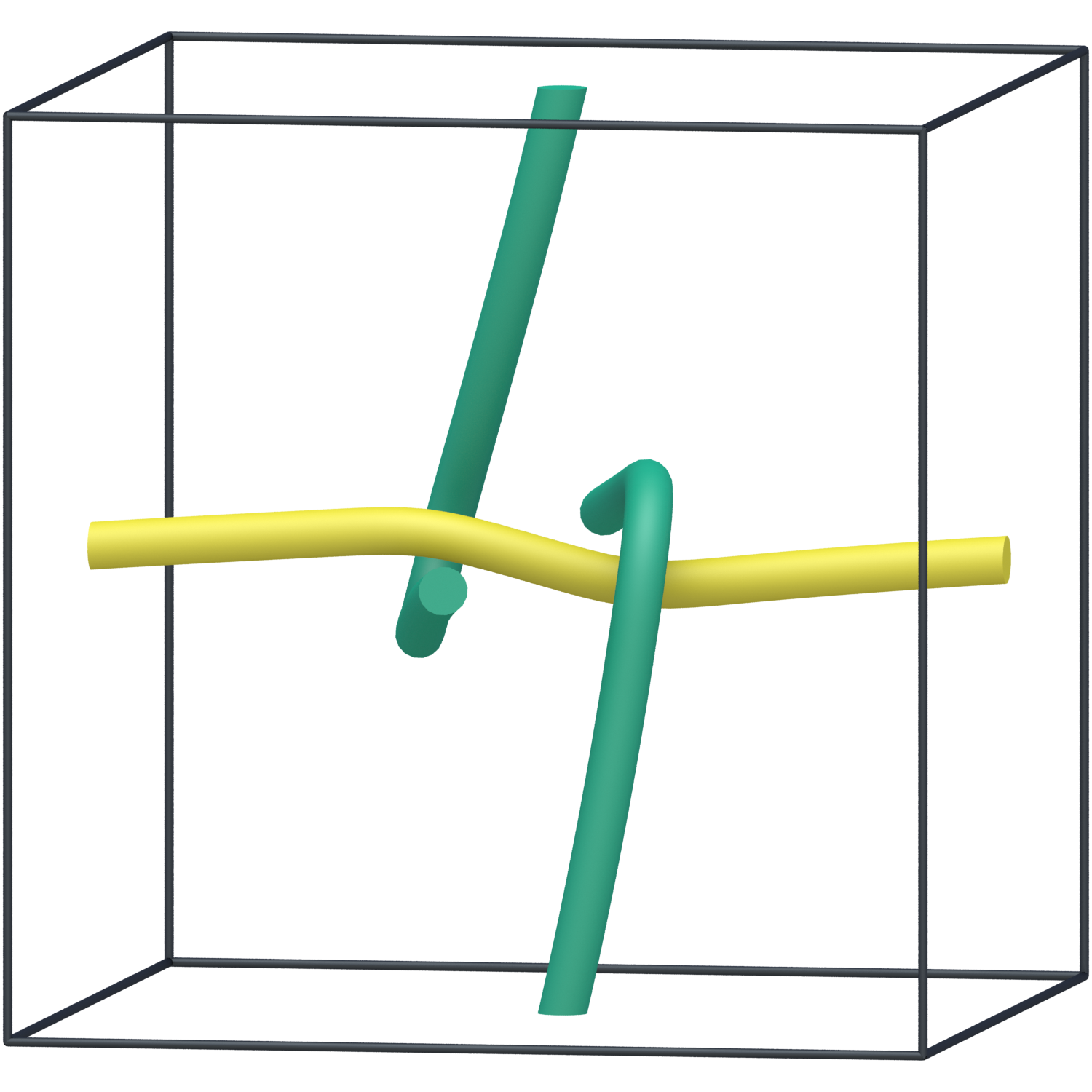}
        \caption{3,3,2; $\left[\frac{\overline{0.2}}{1}\frac{\overline{0.2}}{1}\frac{\overline{0.2}}{1}\frac{\overline{0.2}}{1}\frac{1.6}{2}\frac{1.6}{2}\right]$}\label{fig:bidirectional_cylinders_2,3,3_1}
    \end{subfigure}
    \begin{subfigure}[b]{0.2455\textwidth}
    \centering
        \includegraphics[width=0.6\textwidth]{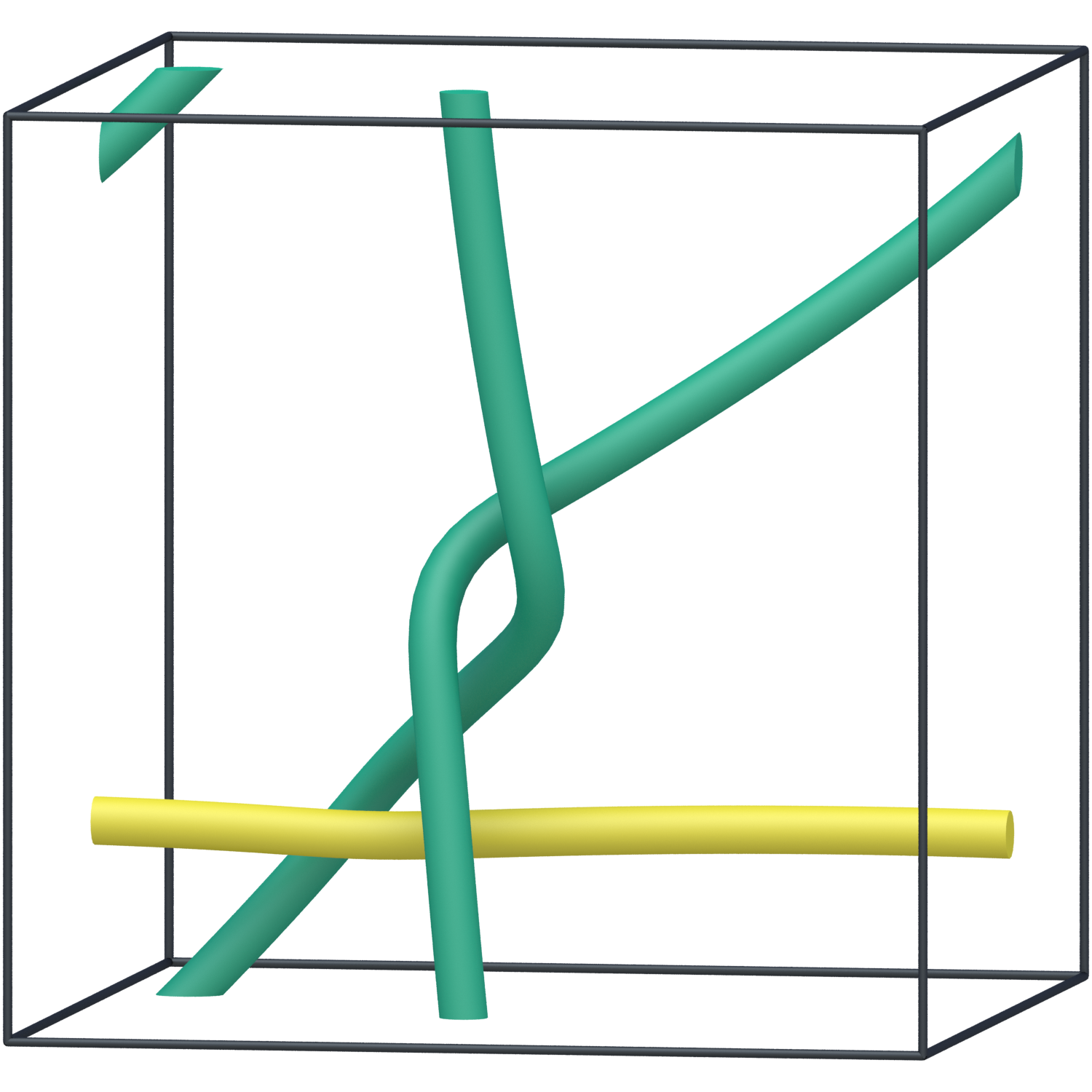}
        \caption{4,3,1; $\left[\frac{1.6}{2}\frac{0.6}{2}\frac{1.6}{2}\frac{\overline{0.4}}{2}\frac{\overline{0.4}}{2}\frac{\overline{0.4}}{2}\right]$}\label{fig:bidirectional_cylinders_1,3,4_1_minus_uc}
    \end{subfigure}

    \vskip\baselineskip
    
    \begin{subfigure}[b]{0.2455\textwidth}
    \centering
        \includegraphics[width=0.6\textwidth]{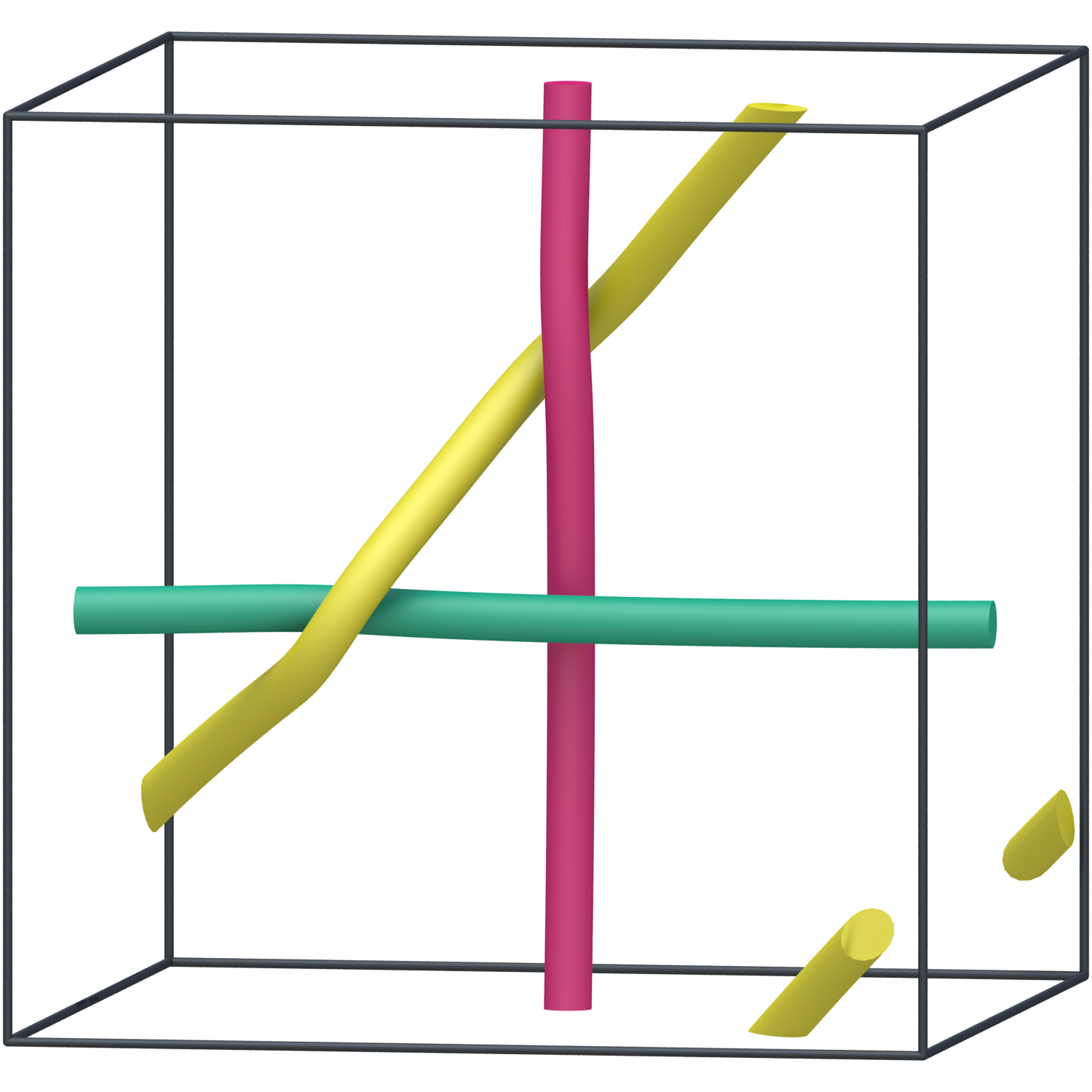}
        \caption{3,3,3; $\left[\frac{0.3}{1}\frac{\overline{1.4}}{2}\frac{\overline{1.4}}{2}\frac{0.3}{1}\frac{0.3}{1}\frac{\overline{1.4}}{2}\right]$}\label{fig:pi_star_3,3,3_1_plus_uc}
    \end{subfigure}
    \begin{subfigure}[b]{0.2455\textwidth}
    \centering
        \includegraphics[width=0.6\textwidth]{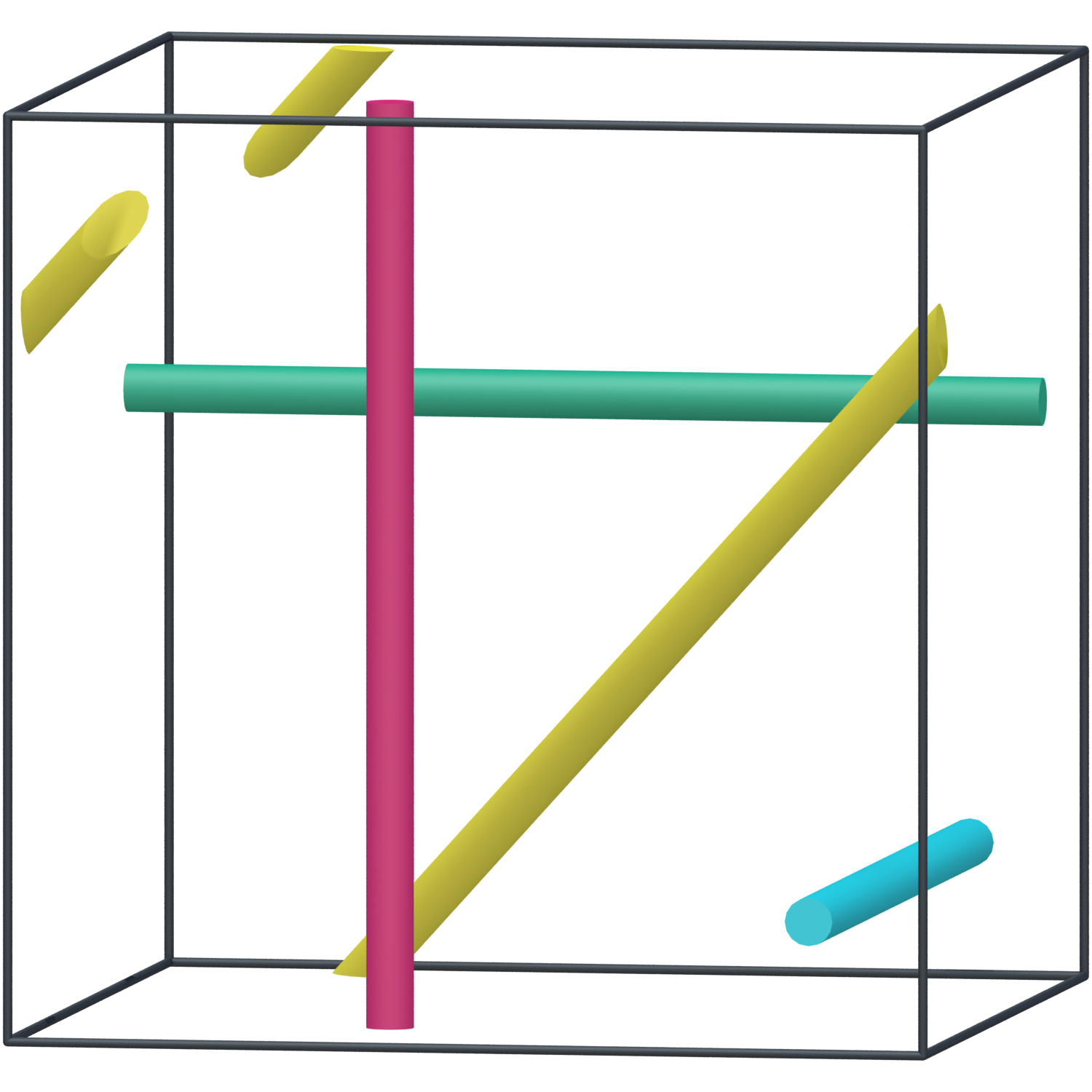}
        \caption{3,3,3; $\left[\frac{\overline{1.4}}{2}\frac{\overline{1.4}}{2}\frac{0.6}{2}\frac{0.6}{2}\frac{0.6}{2}\frac{0.6}{2} \right]$; $\Gamma$}\label{fig:gamma_smallest_uc}
    \end{subfigure}
    \begin{subfigure}[b]{0.2455\textwidth}
    \centering
        \includegraphics[width=0.6\textwidth]{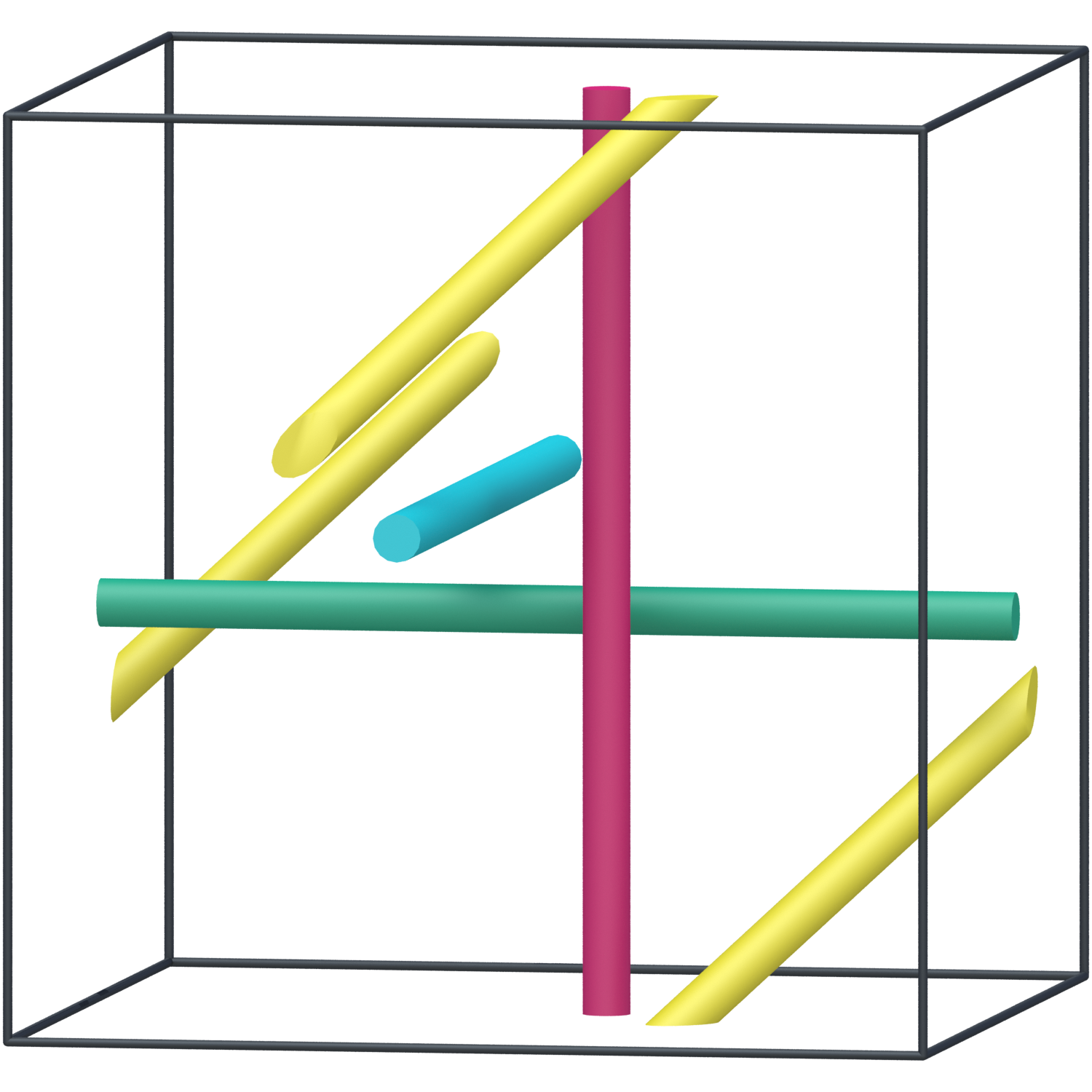}
        \caption{3,3,3; $\left[\frac{0.6}{2}\frac{0.6}{2}\frac{0.6}{2}\frac{0.6}{2}\frac{0.6}{2}\frac{0.6}{2}\right]$; $\Sigma^{+}$}\label{fig:sigma_plus_smallest_uc}
    \end{subfigure}
    \begin{subfigure}[b]{0.2455\textwidth}
    \centering
        \includegraphics[width=0.6\textwidth]{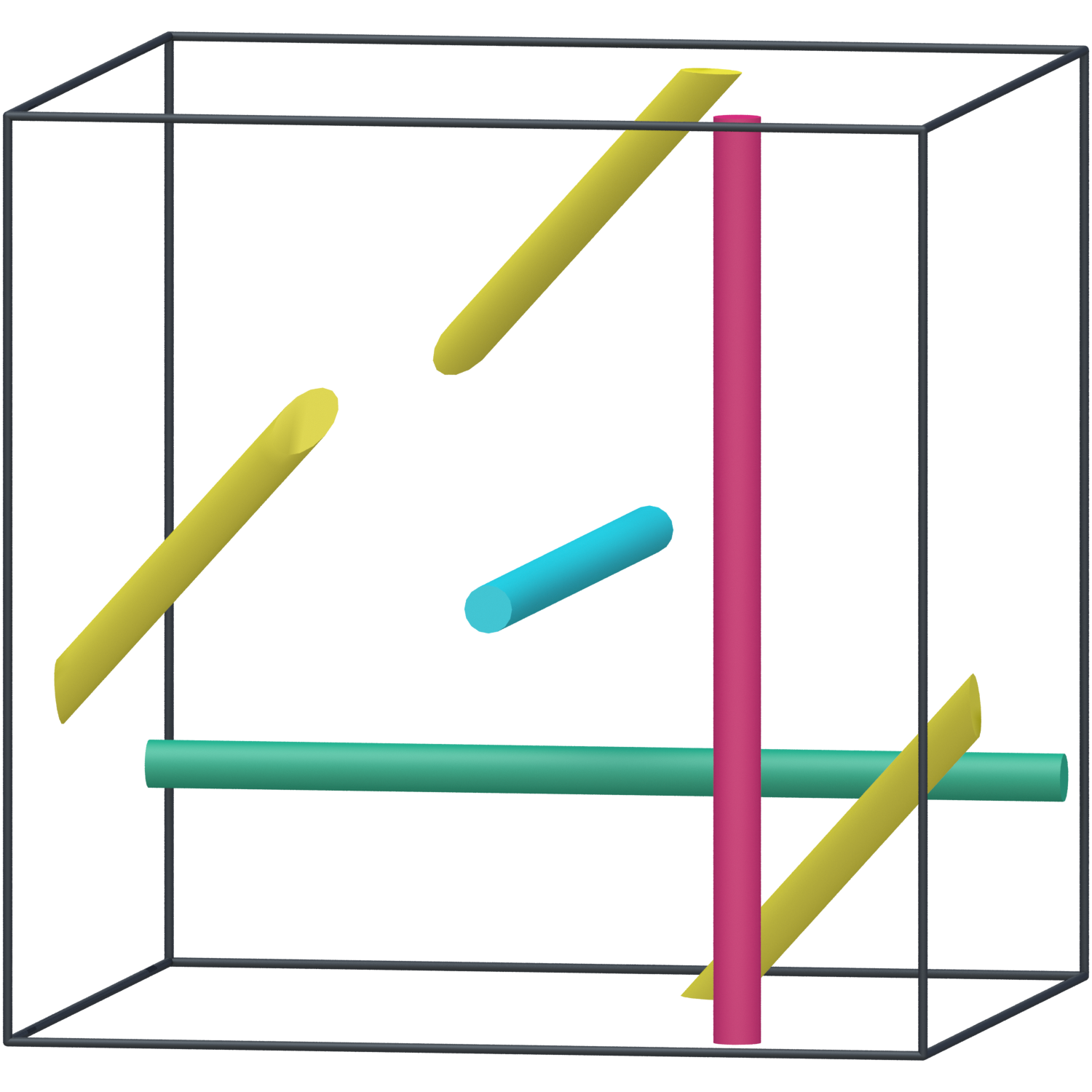}
        \caption{3,3,3; $\left[\frac{\overline{1.4}}{2}\frac{\overline{1.4}}{2}\frac{\overline{1.4}}{2}\frac{0.6}{2}\frac{0.6}{2}\frac{0.6}{2}\right]$; $\Omega^{+}$}\label{fig:omega_plus_smallest_uc}
    \end{subfigure}

    \vskip\baselineskip
    
    \begin{subfigure}[b]{0.2455\textwidth}
    \centering
        \includegraphics[width=0.6\textwidth]{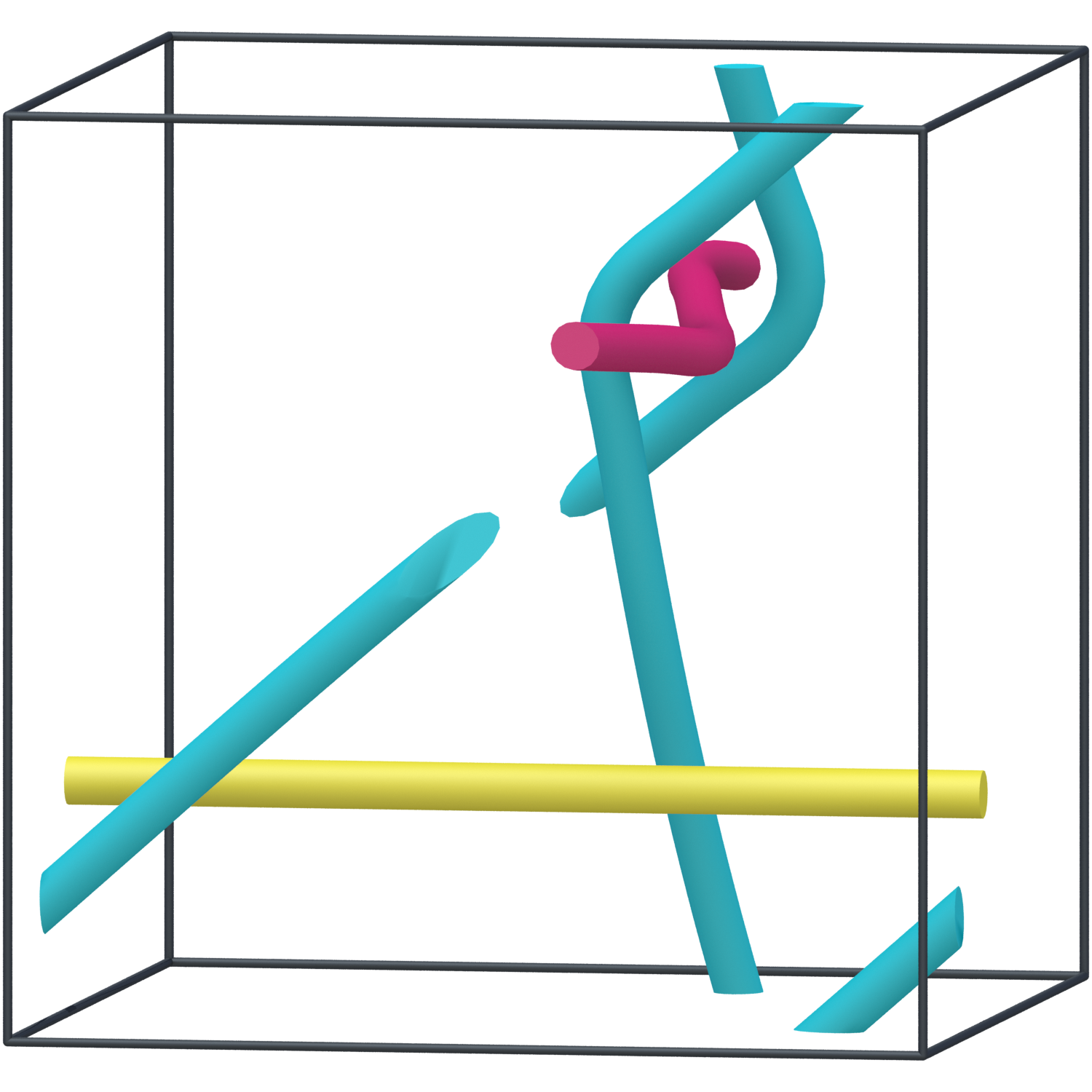}
        \caption{2,4,5; $\left[\frac{1.6}{2}\frac{1.6}{2}\frac{\overline{0.4}}{2}\frac{\overline{0.4}}{2}\frac{\overline{0.4}}{2}\frac{\overline{0.4}}{2} \right]$}\label{fig:pi_plus_2,4,5_1_smallest_uc}
    \end{subfigure}
    \begin{subfigure}[b]{0.2455\textwidth}
    \centering
        \includegraphics[width=0.6\textwidth]{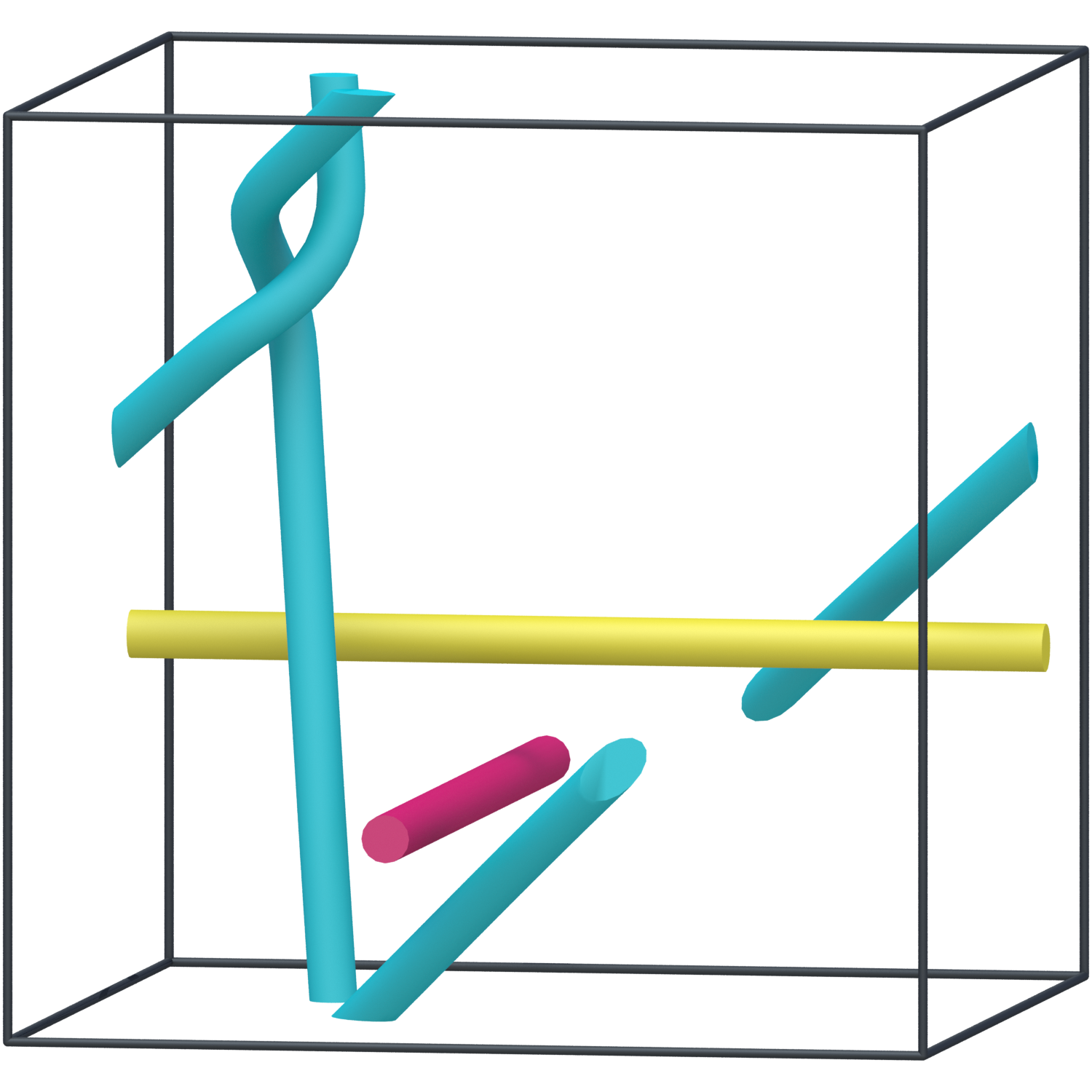}
        \caption{4,4,4; $\left[\frac{0.6}{2}\frac{1.6}{2}\frac{0.6}{2}\frac{0.6}{2}\frac{0.6}{2}\frac{0.6}{2}\right]$}\label{fig:pi_plus_4,4,4_1_smallest_uc}
    \end{subfigure}
    \begin{subfigure}[b]{0.2455\textwidth}
    \centering
        \includegraphics[width=0.6\textwidth]{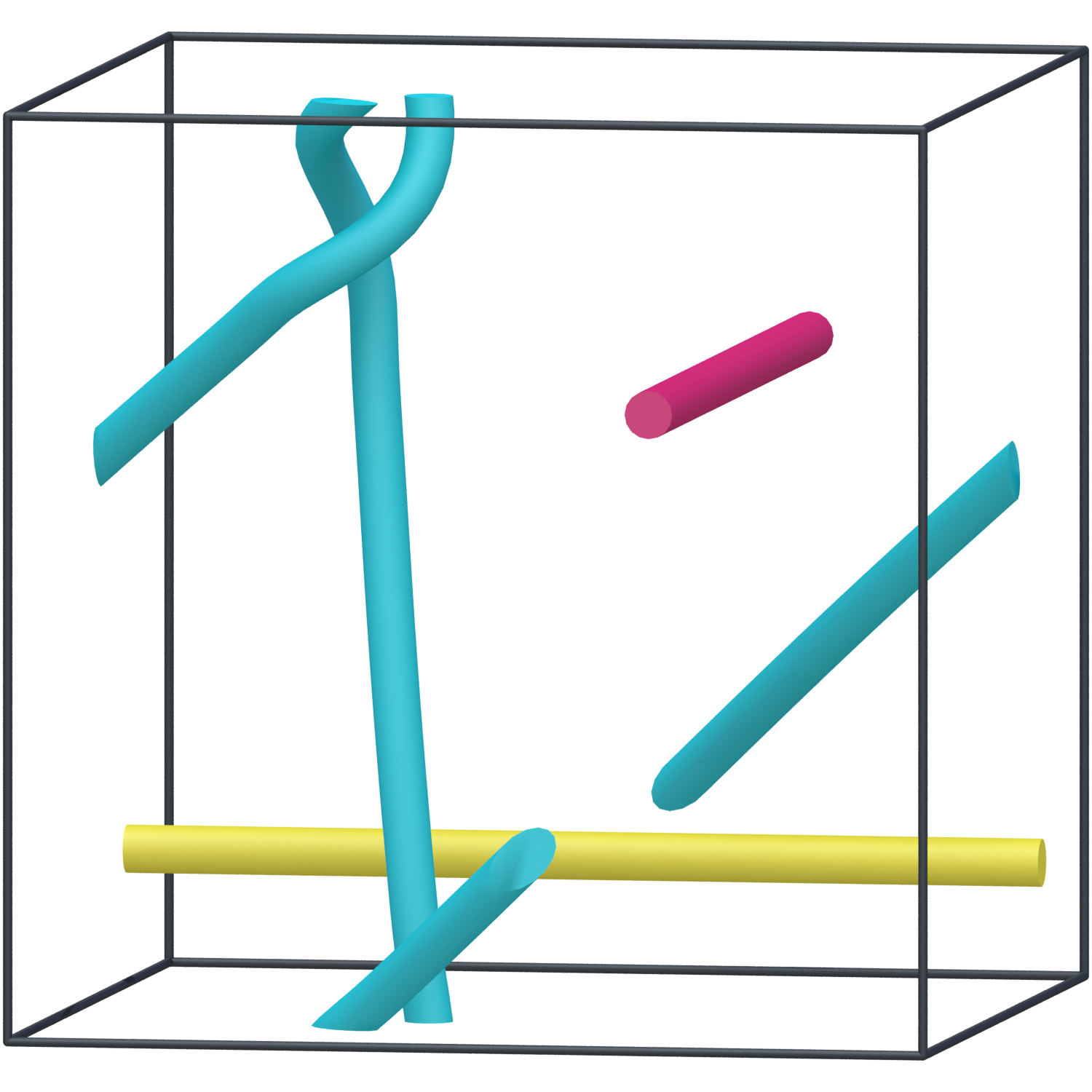}
        \caption{4,4,4; $\left[\frac{0.6}{2}\frac{1.6}{2}\frac{\overline{1.4}}{2}\frac{0.6}{2}\frac{0.6}{2}\frac{0.6}{2}\right]$}\label{fig:pi_minus_4,4,4_2_smallest_uc}
    \end{subfigure}
    \begin{subfigure}[b]{0.2455\textwidth}
    \centering
        \includegraphics[width=0.6\textwidth]{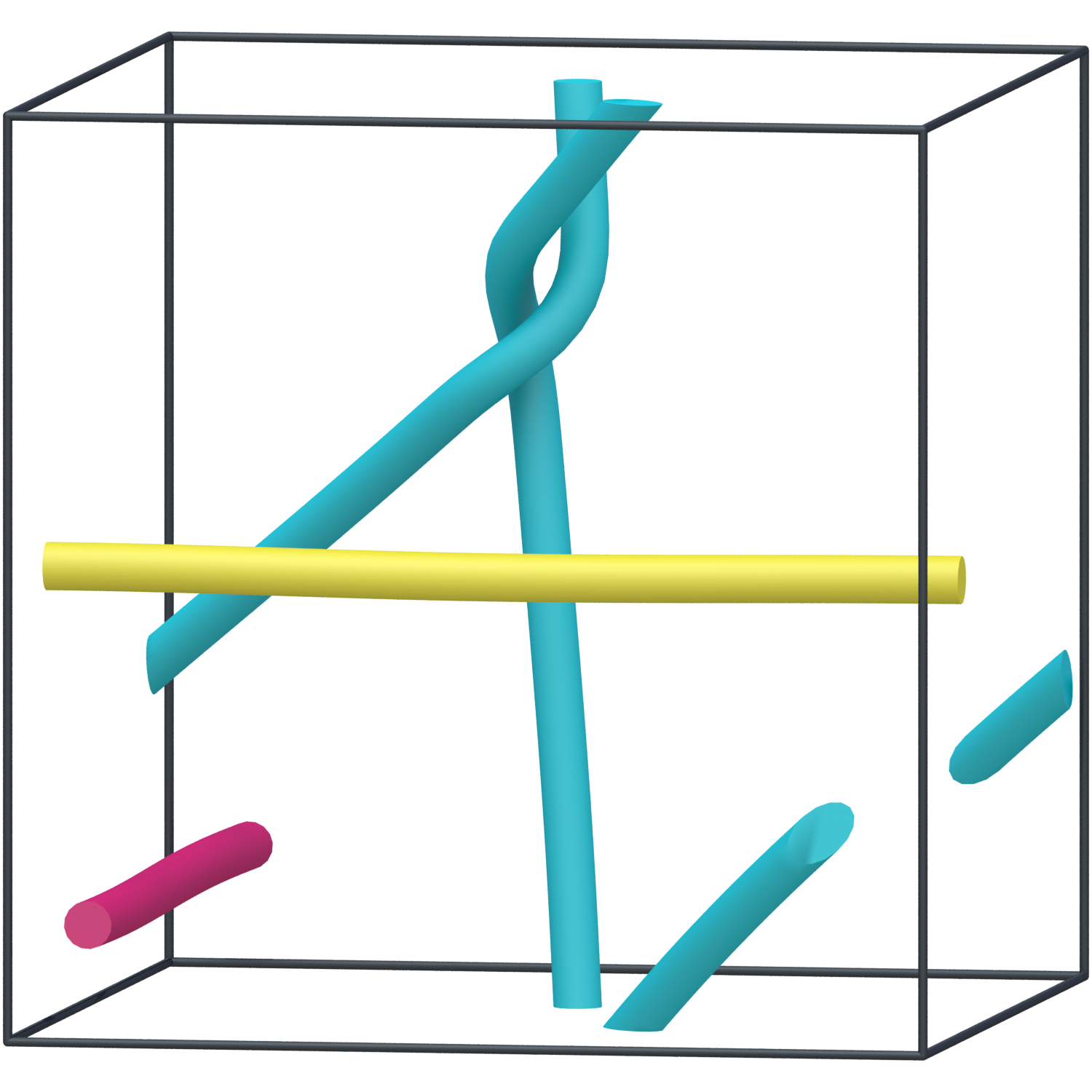}
        \caption{4,4,4; $\left[\frac{\overline{1.4}}{2}\frac{1.6}{2}\frac{\overline{1.4}}{2}\frac{0.6}{2}\frac{0.6}{2}\frac{0.6}{2}\right]$}\label{fig:pi_plus_4,4,4_3_uc}
    \end{subfigure}
     
    \caption{Table of the simplest 3-periodic tangles constructed by aligning and connecting single or double helices on \textbf{srs\textsuperscript{-}}, listed in increasing order of the crossing number. Each figure caption gives the minimum crossing number triplet of the structure, determined from the front, top and right views of the displayed unit cell. Most of these minimum crossing number triplets are best-known upper bounds found through extensive exploration. Each figure caption also gives a tangle index, which can be used to construct the structure on \textbf{srs\textsuperscript{-}}, and, in some cases, a name that is commonly used in structural chemistry. The table includes neither structures containing loops nor mirror images of chiral structures. The unit cells displayed in (j), (l), (m) and (n) are the unit cells that realise the crossing numbers of $\Pi^{+}$, $\Gamma$, $\Sigma^{+}$, $\Omega^{+}$, respectively, where the rod axes have been sheared. Since the enumeration includes only single or double helices, some structures with small crossing numbers are not included, such as a packing of triple helices with a minimum crossing number triplet of $2,2,0$.}
    \label{fig:table_of_simplest_3p_tangles}
\end{figure*}

The crossing number enables the tabulation of 3-periodic tangles in a manner analogous to the tabulation of knots in traditional knot tables. We present in Fig.~\ref{fig:table_of_simplest_3p_tangles} a table displaying the simplest 3-periodic tangles, represented by their unit cells. The listed structures are generated by aligning and connecting single or double helices on \textbf{srs\textsuperscript{-}}, and the unit cells are ordered by increasing crossing number. As mentioned before, the majority of these crossing numbers are best-known upper bounds rather than exact values.

In the setting of ambient isotopy, the enumerated 3-periodic tangles in TangleBase\textsuperscript{3P} are primarily classified by crossing number, using a nomenclature analogous to the Alexander-Briggs notation for knots \cite{alexander_briggs}, which is described in detail in the Supplementary Information. Since most invariants depend on the choice of unit cell, several pages in the database present isotopic structures that differ only in the unit cells considered. Each representative of an isotopy class is called a \emph{relaxed tangle}, and there are currently over a hundred such representatives. These relaxed tangles can be retrieved using minimum crossing number triplets with respect to any unit cell. This enables the retrieval of the representatives associated with the crossing numbers, such as those shown in Fig.~\ref{fig:table_of_simplest_3p_tangles}, as well as other representatives with different unit cells, including those obtained from the unit cell of \textbf{srs} associated with its symmetry group, that we call the \emph{initial cube unit cell}, for which we provide further information in the Supplementary Information. Each page dedicated to a given relaxed tangle displays its untangling number, normalised crossing number, and nearest ground state(s), all determined with respect to the unit cell considered on said page.

\section*{Filament axes}
\begin{figure*}[ht]
    \centering    
    \begin{subfigure}[b]{0.3\textwidth}
        \centering
        \includegraphics[width=\textwidth]{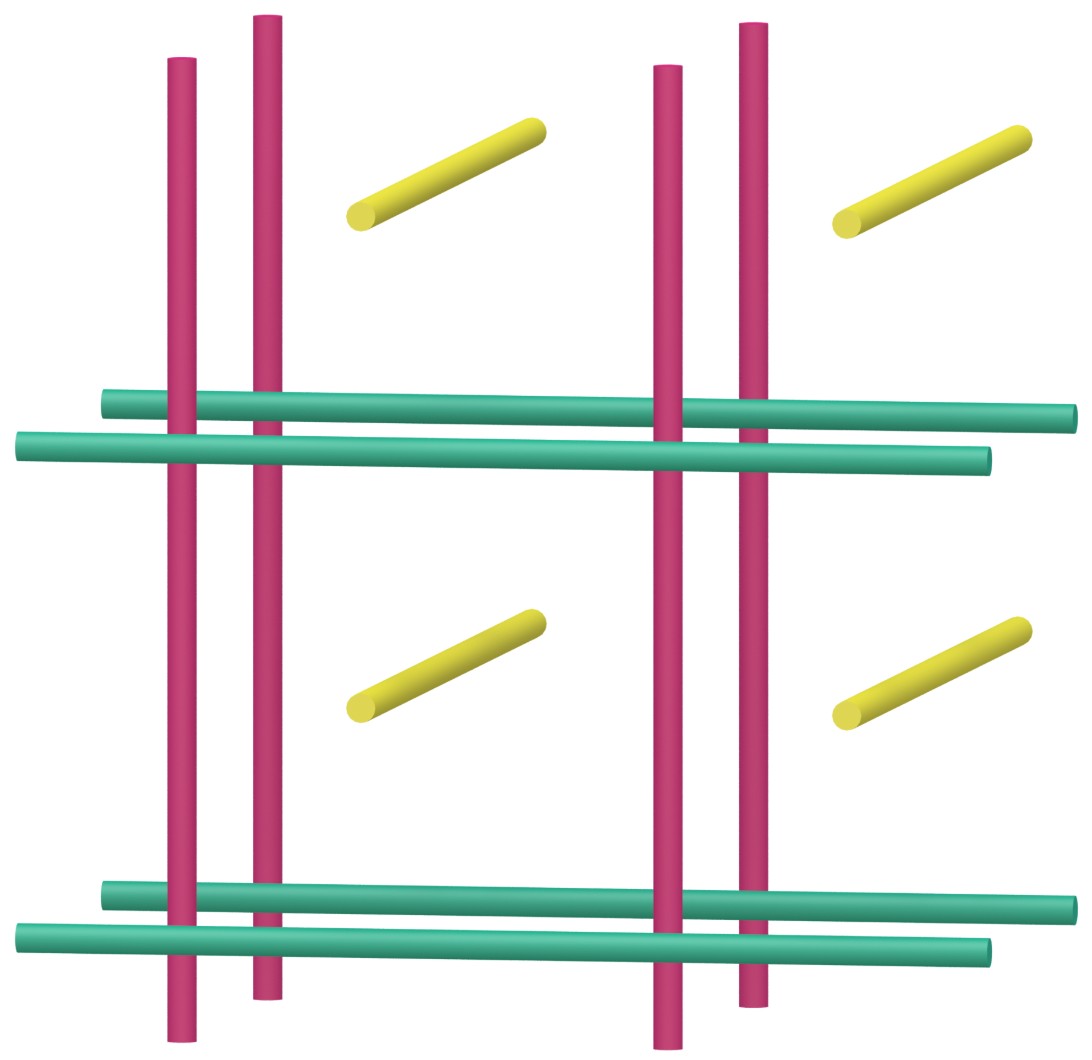}
        \caption{$\Pi^{\star}$; $\left[\frac{0.3}{1}\frac{0.6}{2}\frac{0.6}{2}\frac{0.3}{1}\frac{0.3}{1}\frac{0.6}{2}\right]$ (sheared)}
        \label{fig:pi_star_extended}
    \end{subfigure}
    \begin{subfigure}[b]{0.3\textwidth}
        \centering
        \includegraphics[width=\textwidth]{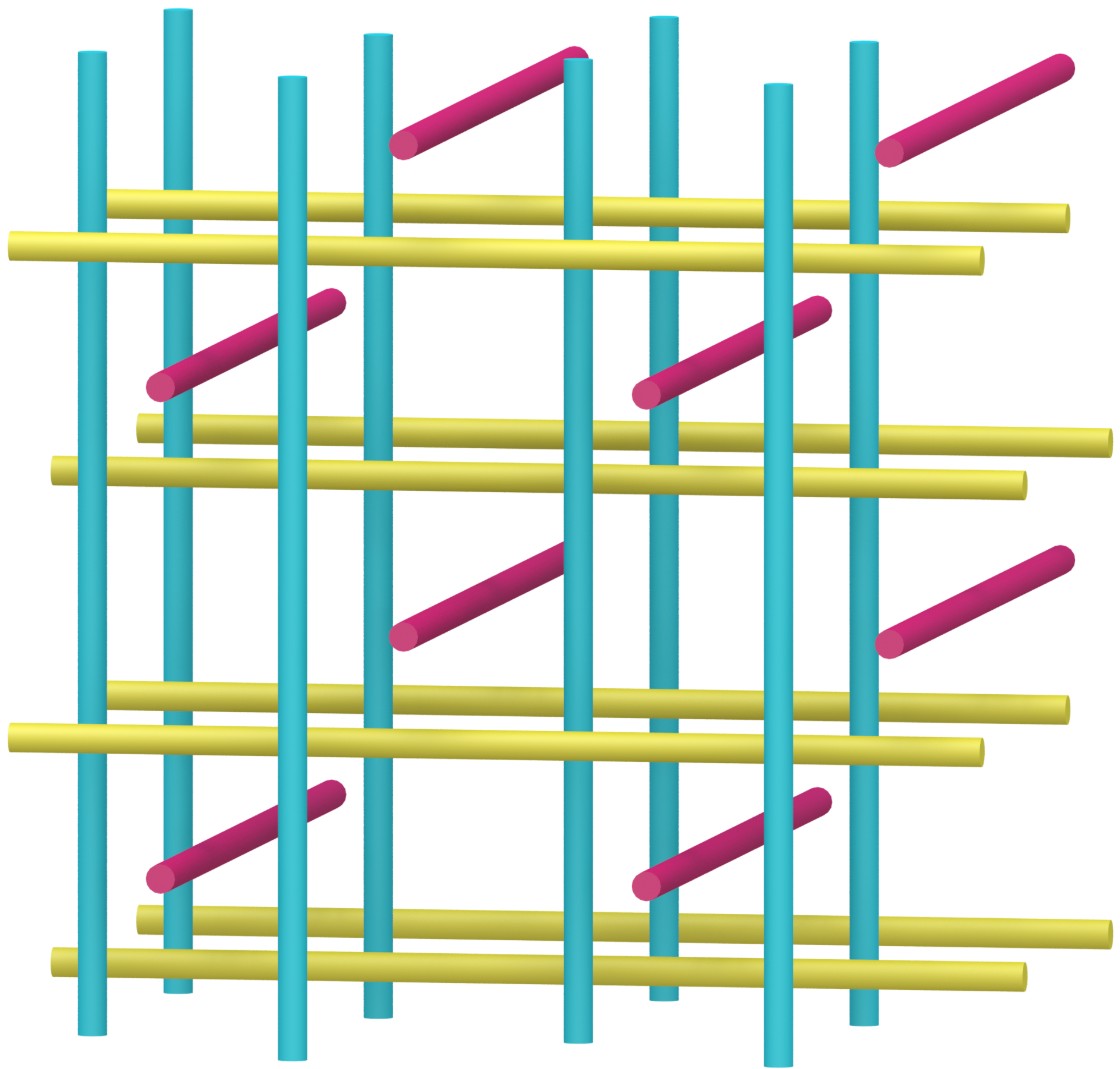}
        \caption{$\Pi^{-}$; $\left[\frac{\overline{0.4}}{2}\frac{\overline{0.4}}{2}\frac{\overline{0.4}}{2}\frac{\overline{0.4}}{2}\frac{\overline{0.4}}{2}\frac{\overline{0.4}}{2}\right]$}
        \label{fig:pi_minus_extended}
    \end{subfigure}
    \begin{subfigure}[b]{0.3\textwidth}
        \centering
        \includegraphics[width=\textwidth]{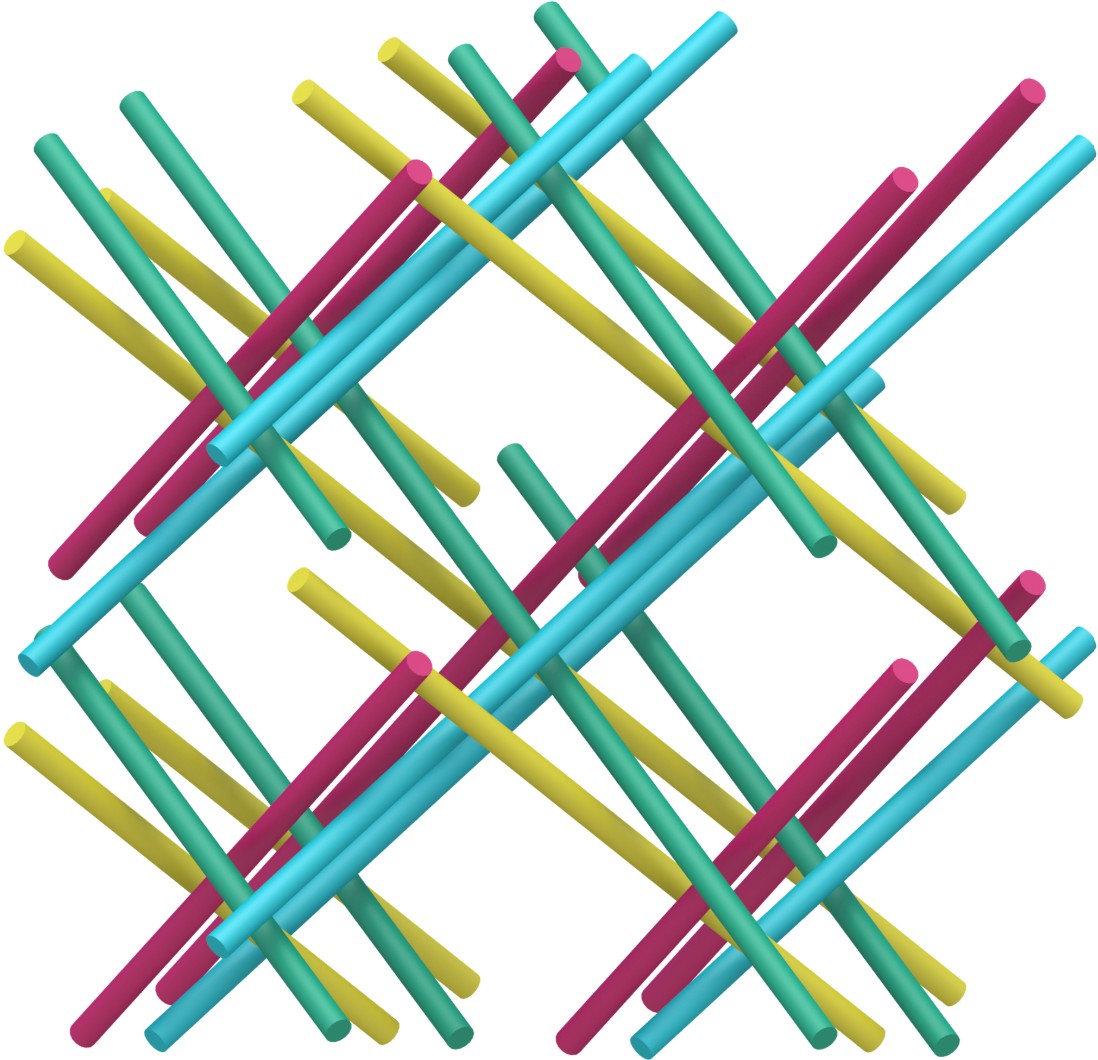}
        \caption{$\Sigma^{+}$; $\left[\frac{0.6}{2}\frac{0.6}{2}\frac{0.6}{2}\frac{0.6}{2}\frac{0.6}{2}\frac{0.6}{2}\right]$}
        \label{fig:sigma_plus_extended}
    \end{subfigure}

    \vskip\baselineskip
    
    \begin{subfigure}[b]{0.3\textwidth}
        \centering
        \includegraphics[width=\textwidth]{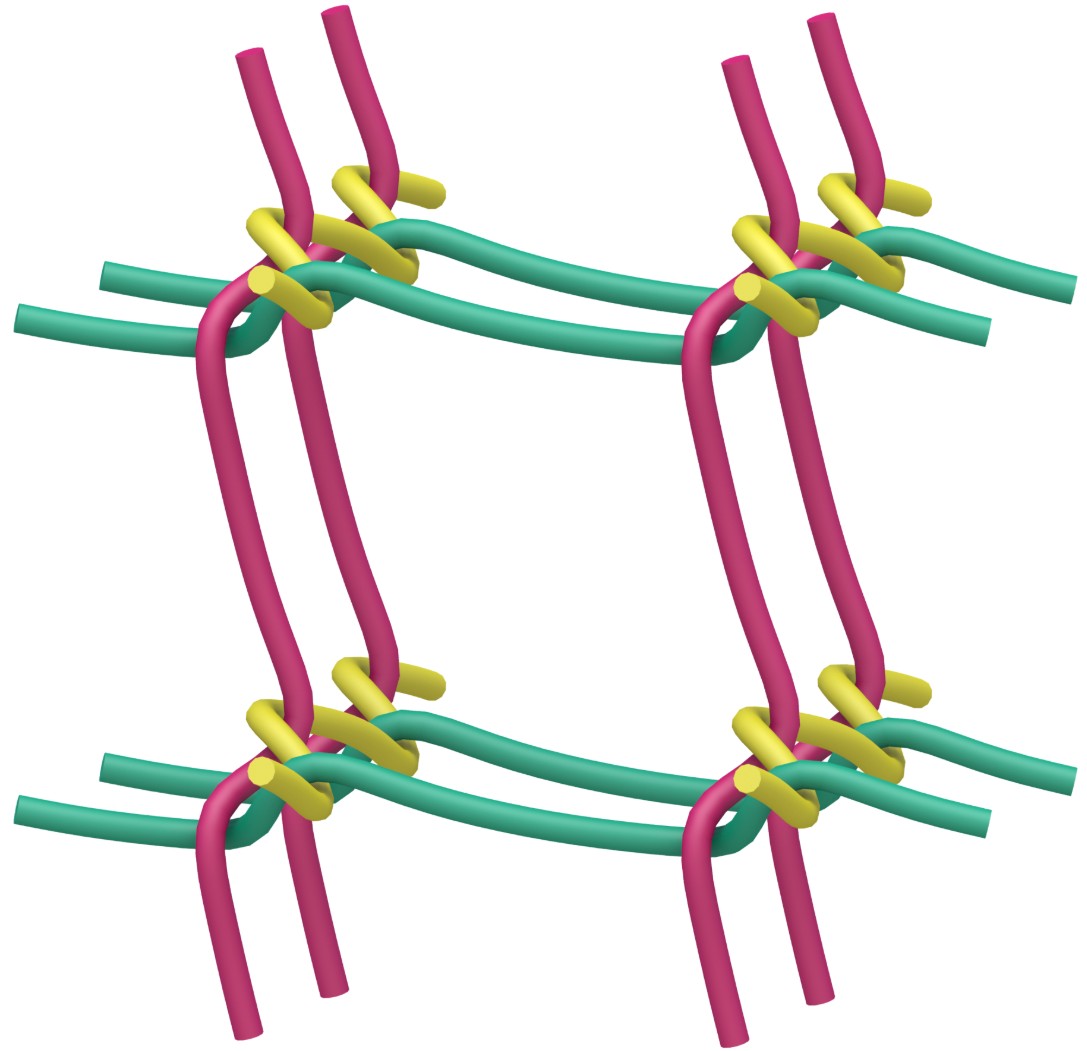}
        \caption{$\left[\frac{0.3}{1}\frac{\overline{1.4}}{2}\frac{\overline{1.4}}{2}\frac{0.3}{1}\frac{0.3}{1}\frac{\overline{1.4}}{2}\right]$ (sheared)}
        \label{fig:highly_symmetric_tangled_pi_star_extended}
    \end{subfigure}
    \begin{subfigure}[b]{0.3\textwidth}
        \centering
        \includegraphics[width=\textwidth]{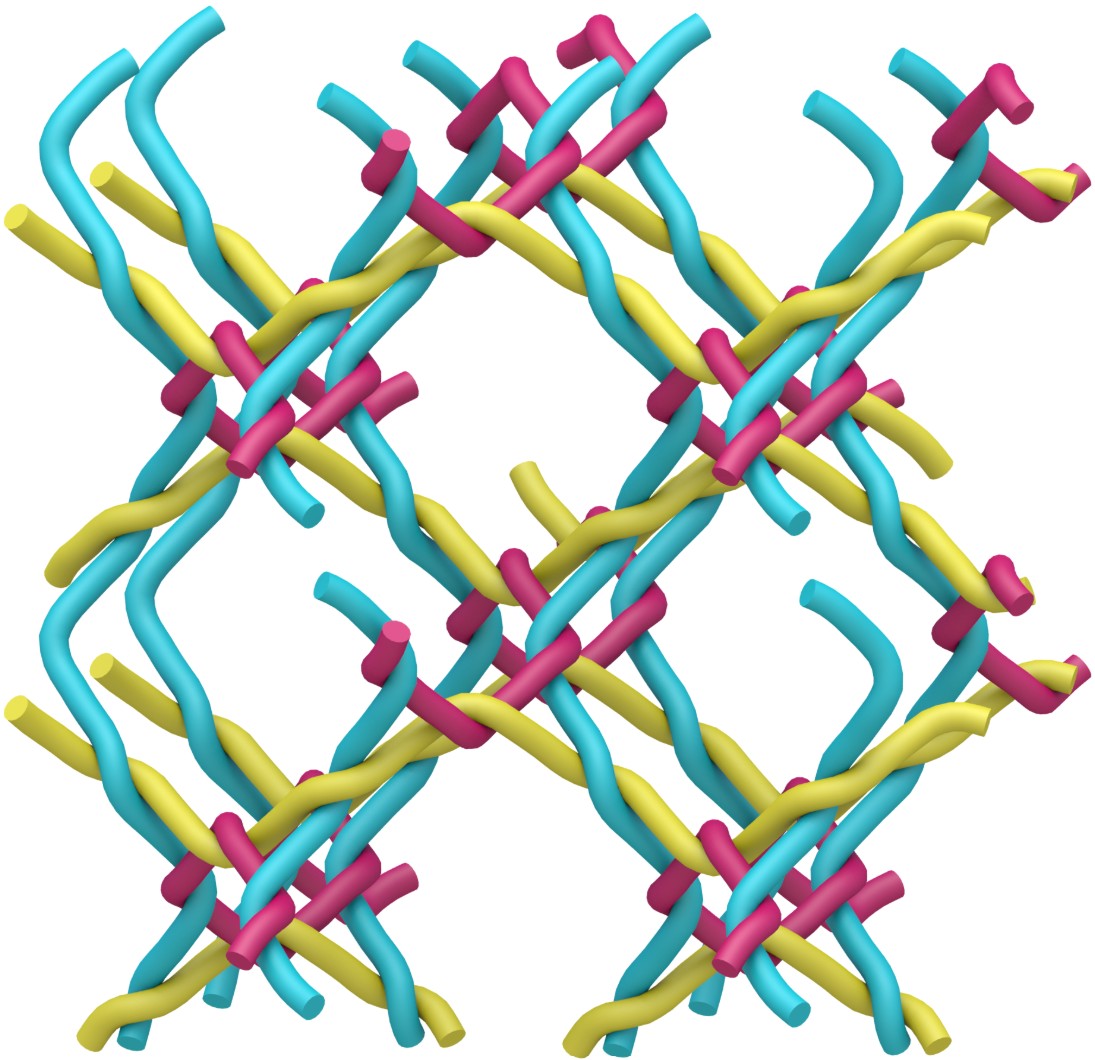}
        \caption{$\left[\frac{1.6}{2}\frac{1.6}{2}\frac{1.6}{2}\frac{1.6}{2}\frac{1.6}{2}\frac{1.6}{2}\right]$}
        \label{fig:highly_symmetric_tangled_pi_plus_extended}
    \end{subfigure}
    \begin{subfigure}[b]{0.3\textwidth}
        \centering
        \includegraphics[width=\textwidth]{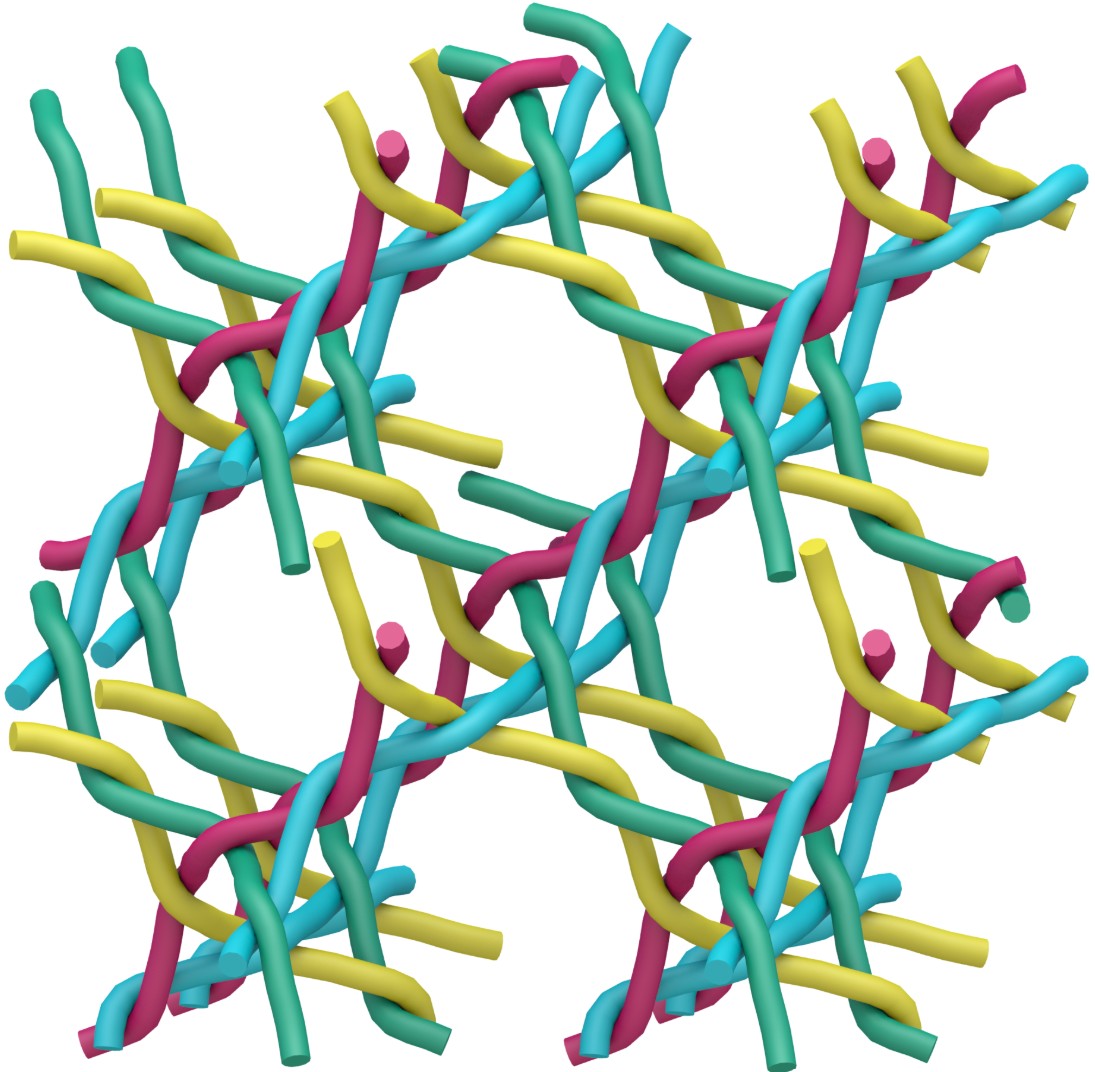}
        \caption{$\left[\frac{\overline{1.4}}{2}\frac{\overline{1.4}}{2}\frac{\overline{1.4}}{2}\frac{\overline{1.4}}{2}\frac{\overline{1.4}}{2}\frac{\overline{1.4}}{2}\right]$}
        \label{fig:highly_symmetric_tangled_sigma_plus_extended}
    \end{subfigure} 
    \caption{In the usual basis of space, the filament axes of the rod packings in (a), (b), and (c) can be represented by the vectors $(1,0,0)$, $(0,1,0)$, and $(0,0,1)$ for $\Pi^{\star}$ and $\Pi^{-}$ in (a) and (b), respectively, and by $(1,1,1)$, $(-1,1,1)$, $(1,-1,1)$, and $(1,1,-1)$ for $\Sigma^{+}$ in (c). The filament axes of the 3-periodic tangles in (d), (e), and (f) coincide with those of the corresponding rod packings. The axis packings are the least tangled 3-periodic tangles, formed by placing filaments along a given set of axes. The rod packings are typical examples of axis packings, and any 3-periodic tangle that is not ambient isotopic to an axis packing can be regarded as a more tangled variant of one. For example, the structures in (d), (e), and (f) can be regarded as more tangled variants of $\Pi^{\star}$, $\Pi^{-}$, and $\Sigma^{+}$, respectively. In the setting of ambient isotopy, filament types are preserved under periodic isotopy deformations: uniaxial filaments remain uniaxial, biaxial filaments remain biaxial, and so on. Each figure caption gives a tangle index with which the corresponding 3-periodic tangle can be constructed on \textbf{srs\textsuperscript{-}}, however, only configurations of $\Pi^{\star}$ with sheared axes can be obtained with the genus-3 translational unit of \textbf{srs\textsuperscript{-}}.}
    \label{fig:axis_packings_discussion}
\end{figure*}

The filament axes of 3-periodic tangles constitute an excellent starting point for their description \cite{Evans:eo5020}. 
A given tangle is 3-periodic if there exist three non-coplanar vectors $b_1$, $b_2$, and $b_3$ such that translation by any of these vectors leaves the tangle invariant. Each individual filament, however, also has a single axis of periodicity given by a vector $v$ with integer coordinates in the basis $\left\lbrace b_1,b_2,b_3 \right\rbrace$. We present in Figs.~\ref{fig:pi_star_extended}, \ref{fig:pi_minus_extended}, and \ref{fig:sigma_plus_extended}, the $\Pi^{\star}$, $\Pi^{-}$, and $\Sigma^{+}$ rod packings, respectively. In the usual basis of space, their filament axes, with integer coordinates, are $(1,0,0)$, $(0,1,0)$, and $(0,0,1)$ for $\Pi^{\star}$ and $\Pi^{-}$, and $(1,1,1)$, $(-1,1,1)$, $(1,-1,1)$, and $(1,1,-1)$ for $\Sigma^{+}$. Other examples of more tangled structures are displayed in Figs.~\ref{fig:highly_symmetric_tangled_pi_star_extended}, \ref{fig:highly_symmetric_tangled_pi_plus_extended}, and \ref{fig:highly_symmetric_tangled_sigma_plus_extended}. Their filament axes coincide with those of the $\Pi^{\star}$, $\Pi^{-}$, and $\Sigma^{+}$ rod packings, respectively.

Unlike the rod packings, the filament components of the 3-periodic tangles shown in Figs.~\ref{fig:highly_symmetric_tangled_pi_star_extended}, \ref{fig:highly_symmetric_tangled_pi_plus_extended}, and \ref{fig:highly_symmetric_tangled_sigma_plus_extended} cannot be deformed into straight lines lying along their axes. This suggests that the rod packings are the least tangled 3-periodic tangles whose filaments lie along these sets of axes. We call \emph{axis packings} the least tangled 3-periodic tangles that can be formed with a given set of axes, with rod packings being the typical examples. Several axis packings may share the same axes. For example, the filament axes of the $\Sigma^{+}$, $\Omega^{+}$, and $\Gamma$ rod packings are $(1,1,1)$, $(-1,1,1)$, $(1,-1,1)$, and $(1,1,-1)$  \cite{cubic_rod_packings}. Any 3-periodic tangle that is not ambient isotopic to an axis packing can be regarded as a tangled variant of one. For example, the three structures displayed in Figs.~\ref{fig:highly_symmetric_tangled_pi_star_extended}, \ref{fig:highly_symmetric_tangled_pi_plus_extended}, and \ref{fig:highly_symmetric_tangled_sigma_plus_extended} can be regarded as tangled variants of the $\Pi^{\star}$, $\Pi^{-}$, and $\Sigma^{+}$ rod packings, respectively.

Filament axes remain an excellent starting point for the description of 3-periodic tangles even in the setting of ambient isotopy, because their types remain invariant under any isotopy deformation that preserves periodicity. Indeed, any such deformation may only shear or scale the basis $\left\lbrace b_1,b_2,b_3\right\rbrace$, which preserves the filament types: uniaxial filaments remain uniaxial, biaxial filaments remain biaxial, and so on. For example, the filament axes of $\Pi^{\star}$, shown in Fig.~\ref{fig:pi_star_extended}, remain three non-coplanar axes, even under periodic isotopy deformations.

This notion of an axis packing is closely related to that of a ground state described previously, in fact, they coincide \cite{andriamanalina2025untanglingnumber3periodictangles}. Still, the two concepts differ in their construction: the former is purely geometric and can be constructed in space, whereas the latter is topological and can only be defined by considering a unit cell and related crossing diagrams.

The enumerated 3-periodic tangles in TangleBase\textsuperscript{3P} can be retrieved by their numbers of filament axes, and the pages for relaxed tangles display their nearest ground states. Each nearest ground state, or simply axis packing when not regarded as the ground state that realises the untangling number of a given relaxed tangle, has its own dedicated page presenting both geometric data, such as the filament axes, and topological data, such as the minimum crossing number triplet of the axis packing. This reflects the dual geometric and topological nature of axis packings. At the time of writing, the database contains about fifty pages of axis packings.

\section*{Discussion and conclusion}
In this manuscript, we presented a systematic enumeration of 3-periodic tangles constructed using the \textbf{srs} network, the highly regular genus-3 3-periodic network of degree 3, as a scaffold for aligning helices along its edges and connecting around its vertices. This enables the encoding of a given resulting structure by a \emph{tangle index} of the form $\left[\frac{t_1}{n_1}\frac{t_2}{n_2}\frac{t_3}{n_3}\frac{t_4}{n_4}\frac{t_5}{n_5}\frac{t_6}{n_6}\right]$, where the $n_i$'s indicate the numbers of strands of the helices used in the construction, and the $t_i$'s indicate their degrees of twisting given by $\frac{t_i}{n_i} \times 2\pi$. This tangle index immediately permits the extraction of geometric information on the constructed tangle, including its space group, filament axes, and entanglement complexity as measured through the total twist. The manuscript is accompanied by the TangleBase\textsuperscript{3P} database, which catalogues the simplest 3-periodic tangles constructed on \textbf{srs} with single and doubles helices. The pages in the database are organised according to the three levels detailed in the manuscript: those for tangle indices, those for relaxed tangles, and those for axis packings. These respectively present the geometric properties of the enumerated tangles as they lie on the edges of \textbf{srs}, such as their space groups and total twists; their isotopy invariants, such as minimum crossing number triplets, untangling numbers, and normalised crossing numbers; and the geometric and topological properties of their simplest `untangled' variants, including their filament axes and minimum crossing number triplets. Database records can also be retrieved according to several of these properties, including filament axes, minimum crossing number triplets, space groups, the numbers of strands in the helices used to construct the tangles, and twist classes. TangleBase\textsuperscript{3P} therefore demonstrates how the extensive library of structures obtained through this enumeration can be efficiently organised and catalogued using the concepts developed in this paper.

The enumeration on \textbf{srs} can be considered as a starting point of a broader enumeration, based on the generic technique of tangling on network scaffolds. We propose that the complexity of a 3-periodic tangle can be best characterised in terms of some key basic properties, including the genus of its underlying network skeleton, the numbers of strands of the helices, and their degrees of twisting. These properties provide a natural basis for organising the construction and enumeration of 3-periodic tangles, starting with skeletons of low genus and progressively extending to higher genus. Focusing on genus 3, the minimum required to span three periodic directions, the \textbf{srs} network is a particularly natural starting point to be used as scaffold: among the highly symmetric genus-3 3-periodic networks \textbf{pcu}, \textbf{dia}, and \textbf{srs}, the translational unit of \textbf{srs} is the only one with degree 3, the minimum possible. Moreover, the translational units of \textbf{pcu} and \textbf{dia} can be obtained from that of \textbf{srs} by collapsing edges and merging the vertices they join. A figure demonstrating this transformation is provided in the Supplementary Information. Consequently, any tangle that can be constructed along the edges of the genus-3 translational units of \textbf{pcu} or \textbf{dia} can also be constructed using the \textbf{srs} scaffold. More generally, vertices of degree greater than 3 can be split into lower-degree vertices joined by an edge, allowing constructions on higher-degree networks to be represented using degree-3 networks. The \textbf{srs} scaffold therefore provides a compact and versatile starting point for the systematic construction of tangles with genus-3 skeletons.
This choice does not, however, capture every possible genus-3 construction. For example, there are genus-3 networks of degree 3, such as \textbf{ths}, whose translational units cannot be obtained from that of \textbf{srs} simply by collapsing edges; additional edges are also required. Thus, some tangles that can be constructed using these networks may not be accessible through the \textbf{srs} scaffold. Our enumeration should therefore be understood as a systematic exploration of a broad family of 3-periodic tangles, rather than an exhaustive enumeration of tangles with genus-3 skeletons, with a blueprint for subsequent constructions that enable completeness.

A 3-periodic tangle constructed using a network scaffold has a complicated hierarchy of chirality over length scales. At the most generic scale, the chirality of the constructed tangle is governed by that of the network scaffold. Some axis packings are indeed chiral themselves, and it remains possible to construct each enantiomer of the axis packings on both \textbf{srs\textsuperscript{+}} and \textbf{srs\textsuperscript{-}}. For example, the rod packings $\Pi^{+}$, $\Sigma^{+}$, and $\Omega^{+}$, as well as their mirror images, can all be designed as tangles around either enantiomer of \textbf{srs}. At a more local scale, chirality may also be governed by the handedness of the helices used in its design. For example, the axis packing associated with the tangle index $\left[\frac{\overline{0.4}}{2}\frac{\overline{0.4}}{2}\frac{\overline{0.4}}{2}\frac{\overline{0.4}}{2}\frac{\overline{0.4}}{2}\frac{\overline{0.4}}{2}\right]$ is the $\Pi^{-}$ rod packing. The same axis packing is also associated with the 3-periodic tangles with tangle indices $\left[\frac{1.6}{2}\frac{1.6}{2}\frac{1.6}{2}\frac{1.6}{2}\frac{1.6}{2}\frac{1.6}{2}\right]$, with right-handed helices, and $\left[\frac{\overline{2.4}}{2}\frac{\overline{2.4}}{2}\frac{\overline{2.4}}{2}\frac{\overline{2.4}}{2}\frac{\overline{2.4}}{2}\frac{\overline{2.4}}{2}\right]$, with left-handed helices, since the $t_i$'s in these tangle indices belong to the same twist class. Structures with mixed helices can also be formed: $\left[\frac{1.6}{2}\frac{\overline{2.4}}{2}\frac{1.6}{2}\frac{\overline{2.4}}{2}\frac{1.6}{2}\frac{\overline{2.4}}{2}\right]$. Furthermore, chirality may not be preserved under ambient isotopy. Indeed, the tangle index $\left[\frac{0.3}{1}\frac{0.6}{2}\frac{0.6}{2}\frac{0.3}{1}\frac{0.3}{1}\frac{0.6}{2}\right]$ corresponds to the $\Pi^{\star}$ rod packing, 

\onecolumn

\noindent with helical filaments. Although the filaments are helical and hence chiral, the resulting 3-periodic tangle is isotopic to $\Pi^{\star}$ with straight filaments, which is achiral.
In all, this gives a complicated interplay of chirality on various length scales, potentially interesting in the context of material properties such as photonic effects.

In conclusion, we have established a systematic method for the construction, enumeration, classification, and geometric and topological analysis of a broad family of 3-periodic tangles, that we demonstrated here using the \textbf{srs} network. The accompanying database, TangleBase\textsuperscript{3P}, provides a concrete resource for the identification of 3-periodic filamentous structures across chemistry and materials science, and facilitates the exploration of relationships between geometry, topology, and material properties in such systems.

\section*{Acknowledgements}
This work was funded by the Deutsche Forschungsgemeinschaft (DFG, German Research Foundation) - Project number 468308535. We also acknowledge the education licence for Houdini/SideFX, which was used for visualisation. We thank Stephen Hyde for a longstanding collaboration on related topics.

\section*{Declaration of tool use}
AI tools were used for grammar checking and reviewing the paper. No results presented in the paper were generated using AI. All 3D images were created using SideFX Houdini, as acknowledged in the Acknowledgements section, without the use of AI. The 2D images were created using either Sketchbook or Inkscape, also without the use of AI.

\newpage

\renewcommand{\thefigure}{S\arabic{figure}}
\renewcommand{\thetable}{S\arabic{table}}
\renewcommand{\thesection}{S\arabic{section}}

\setcounter{figure}{0}
\setcounter{table}{0}
\setcounter{section}{0}

\begin{center}
    {\Huge \textbf{Supplementary Information}}
\end{center}

\tableofcontents

\section{Further details on the tangle index}

\begin{figure}[hbtp]
    \centering
        \begin{subfigure}[b]{0.32\textwidth}
            \centering
            \includegraphics[width=0.9\textwidth]{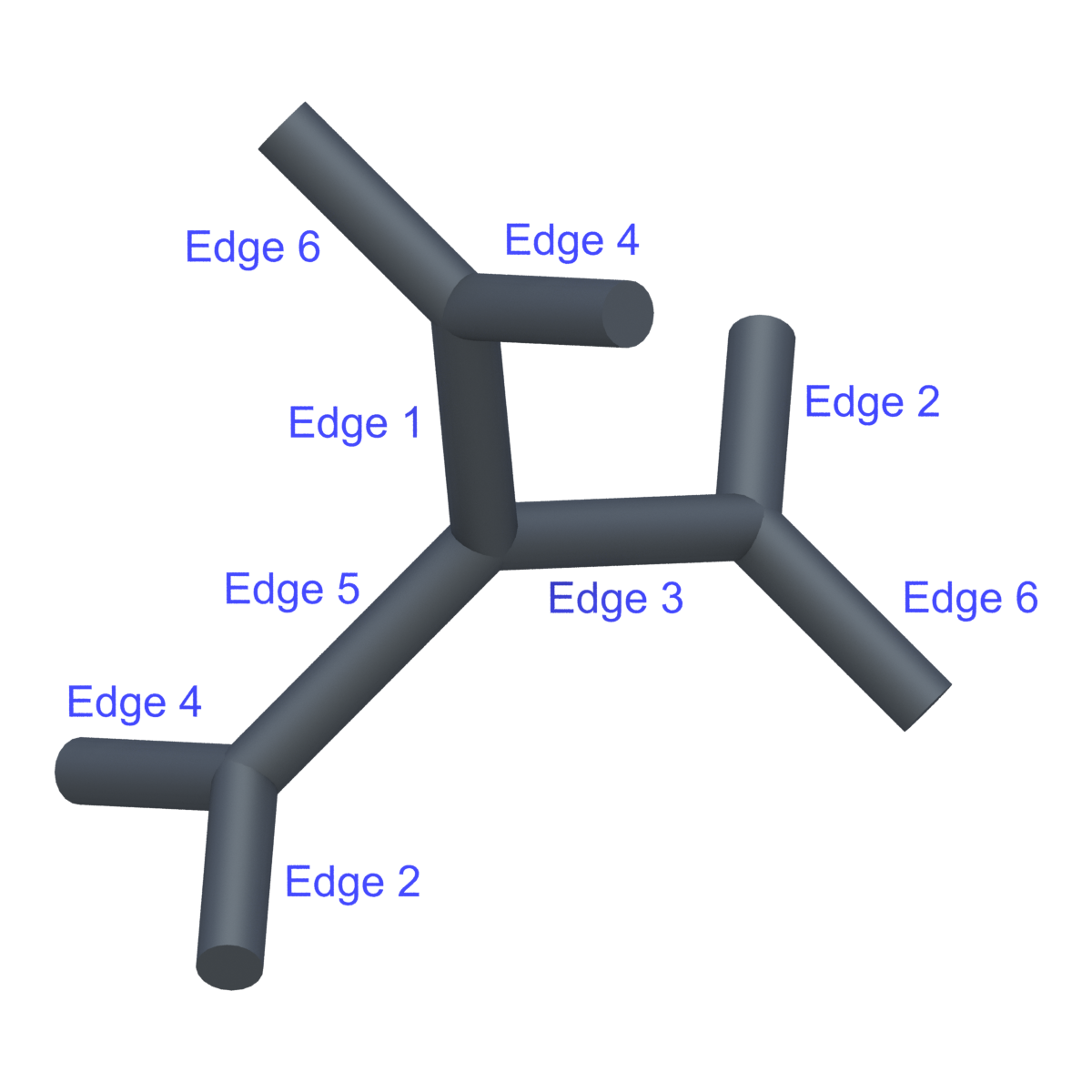}
            \caption{}
            \label{fig:tu_LH_srs_wo_dec}
        \end{subfigure}
        \begin{subfigure}[b]{0.32\textwidth}
            \centering
            \includegraphics[width=0.9\textwidth]{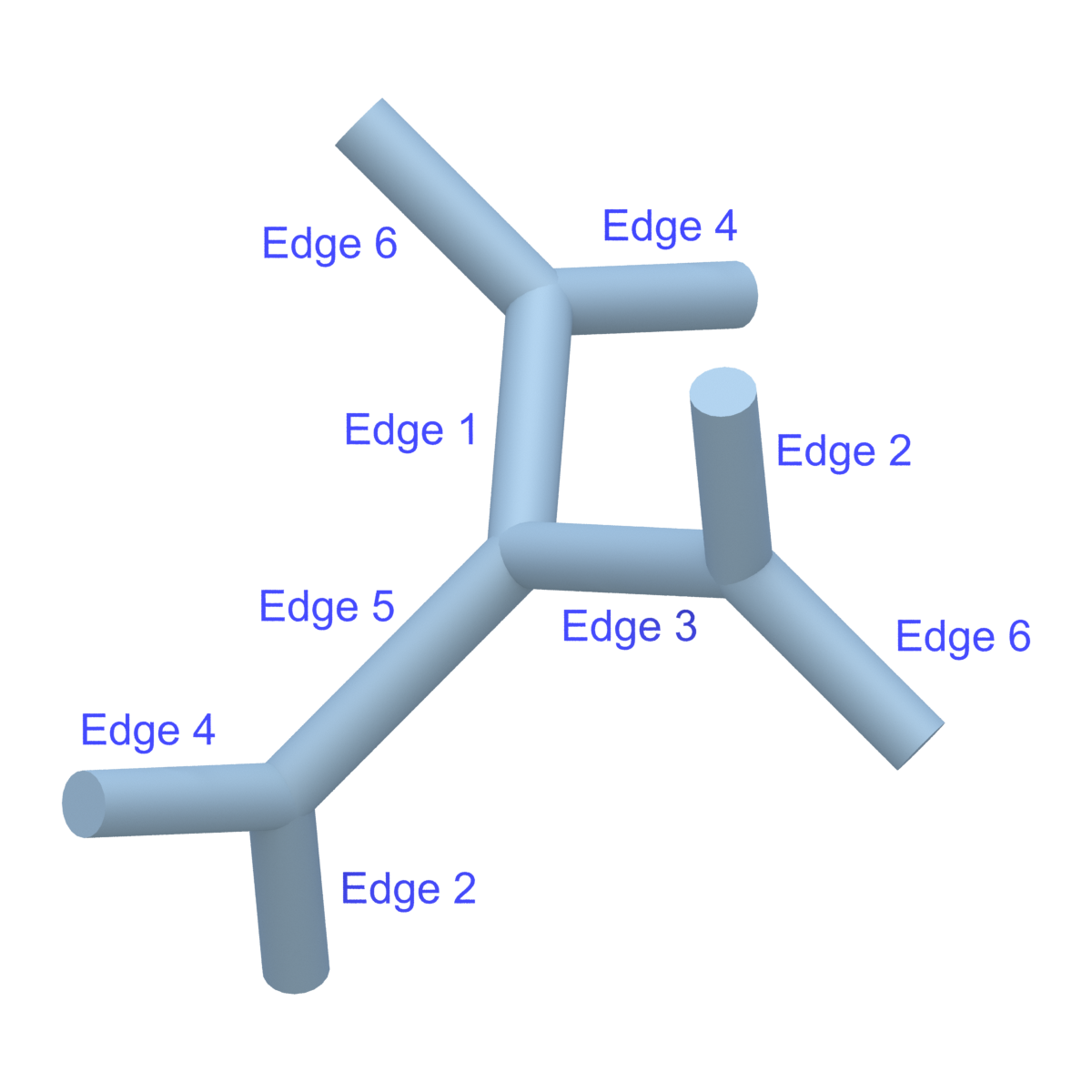}
            \caption{}
            \label{fig:tu_RH_srs_wo_dec}
        \end{subfigure}

        \vskip\baselineskip
        
        \begin{subfigure}[b]{0.32\textwidth}
            \centering
            \includegraphics[width=0.8\textwidth]{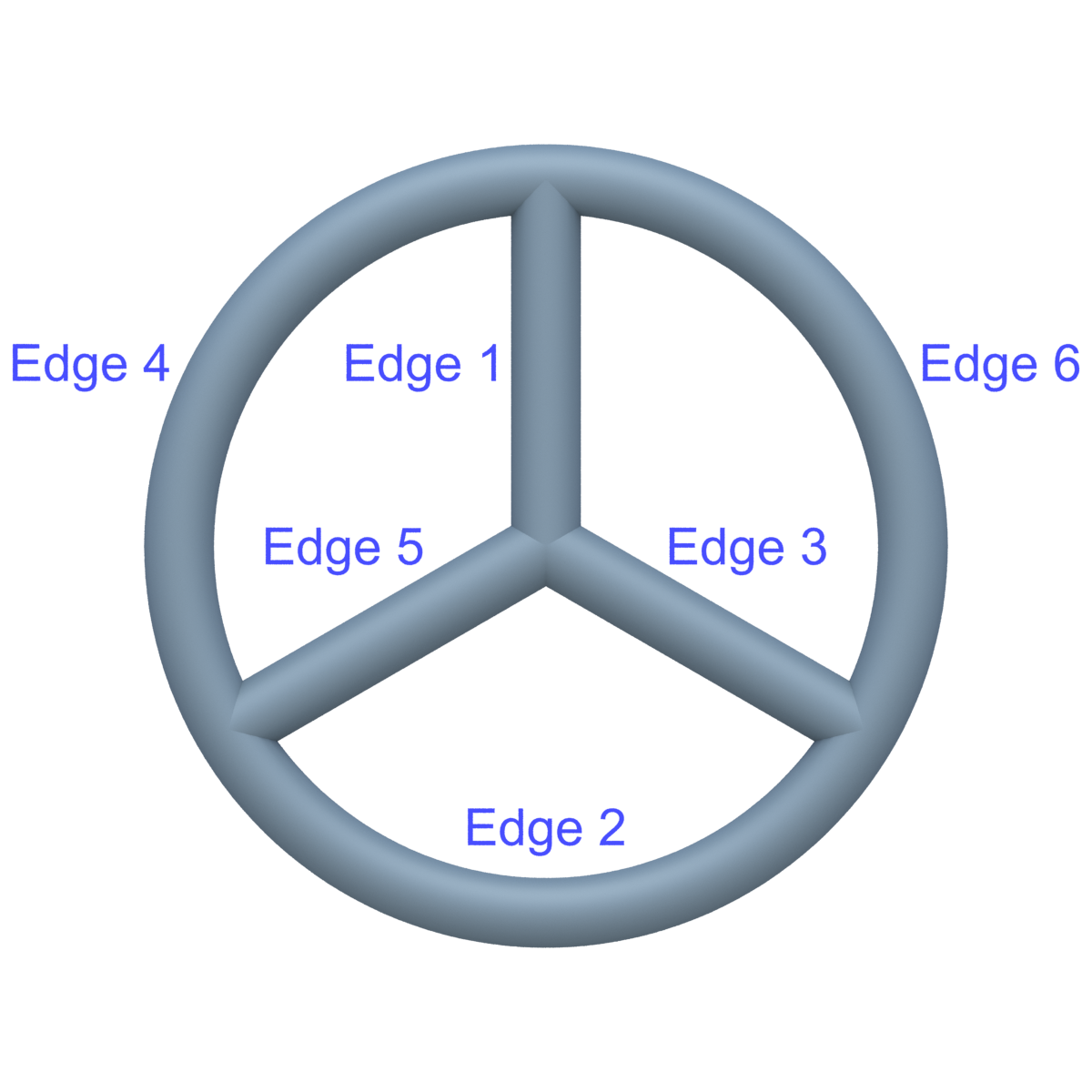}
            \caption{}
            \label{fig:K4}
        \end{subfigure}
        \begin{subfigure}[b]{0.32\textwidth}
            \centering
            \includegraphics[width=0.89\textwidth]{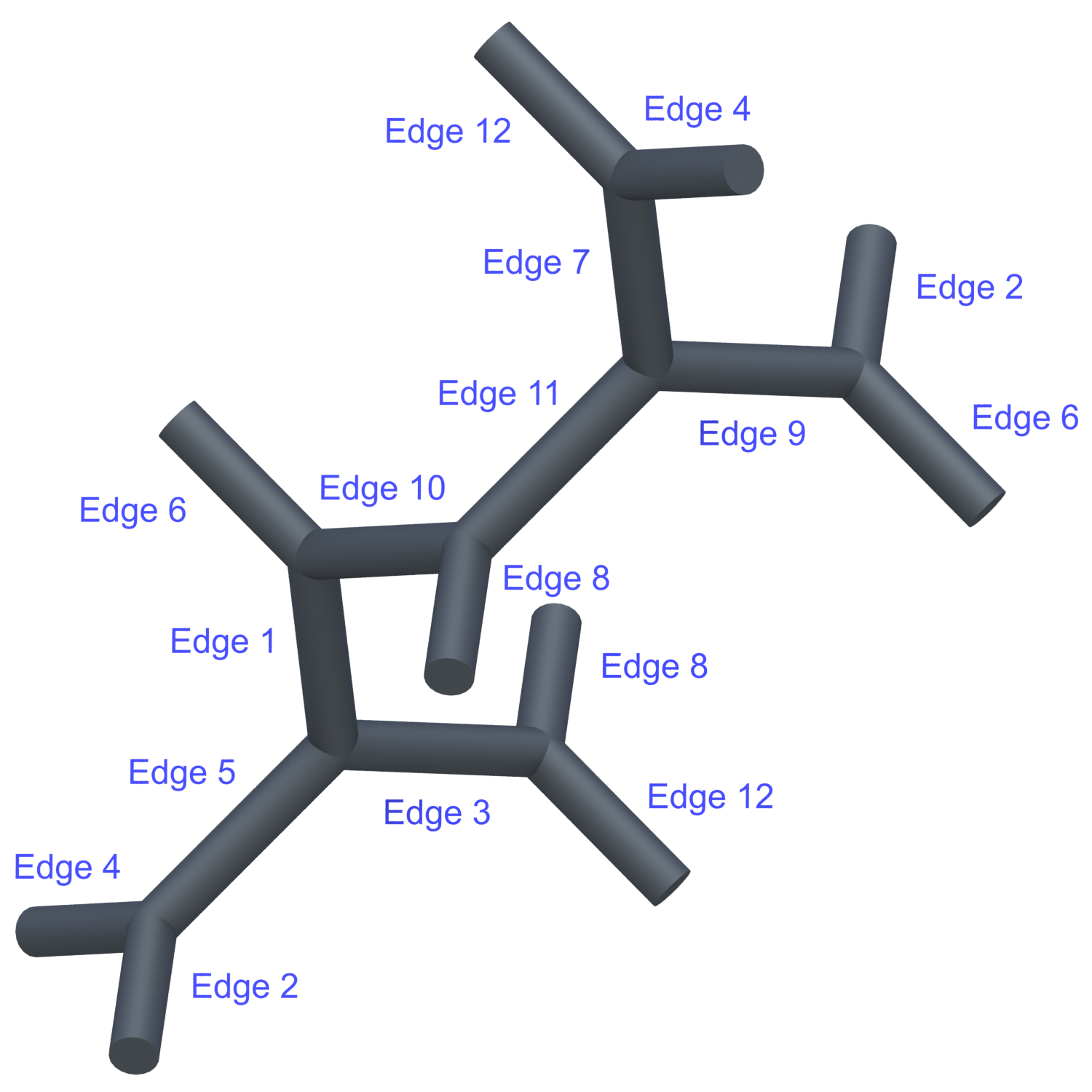}
            \caption{}
            \label{fig:genus_5_tu_srs}
        \end{subfigure} 
    \caption{(a) The genus-3 translational unit of \textbf{srs\textsuperscript{-}}. (b) The genus-3 translational unit of \textbf{srs\textsuperscript{+}}. (c) The complete graph $K_4$. (d) The genus-5 translational unit of \textbf{srs\textsuperscript{-}}.}
    \label{fig:tu_srs_and_K4}
\end{figure}

The genus-3 translational units of \textbf{srs\textsuperscript{-}} and \textbf{srs\textsuperscript{+}} are displayed in Figs.~\ref{fig:tu_LH_srs_wo_dec} and \ref{fig:tu_RH_srs_wo_dec}, respectively. The edges are labelled from $1$ to $6$, with some duplicated in a manner that reflects the translations that generate the enantiomers of \textbf{srs}. When these duplicated edges are glued, one obtains the complete graph $K_4$, shown in Fig.~\ref{fig:K4}. In Fig.~\ref{fig:genus_5_tu_srs}, we display a genus-5 translational unit of \textbf{srs\textsuperscript{-}}, obtained by gluing together two copies of the genus-3 translational unit. Increasing the number of glued copies in discrete increments increases the genus of the translational unit that is considered. This, in turn, permits the construction of new design patterns of 3-periodic tangles that would otherwise be inaccessible using the genus-3 translational unit, as will be seen later.

\subsection{Numbers of strands of helices}

\begin{figure}[hbtp]
    \centering
    \begin{subfigure}[b]{0.3\textwidth}
        \centering
        \includegraphics[width=0.6\textwidth]{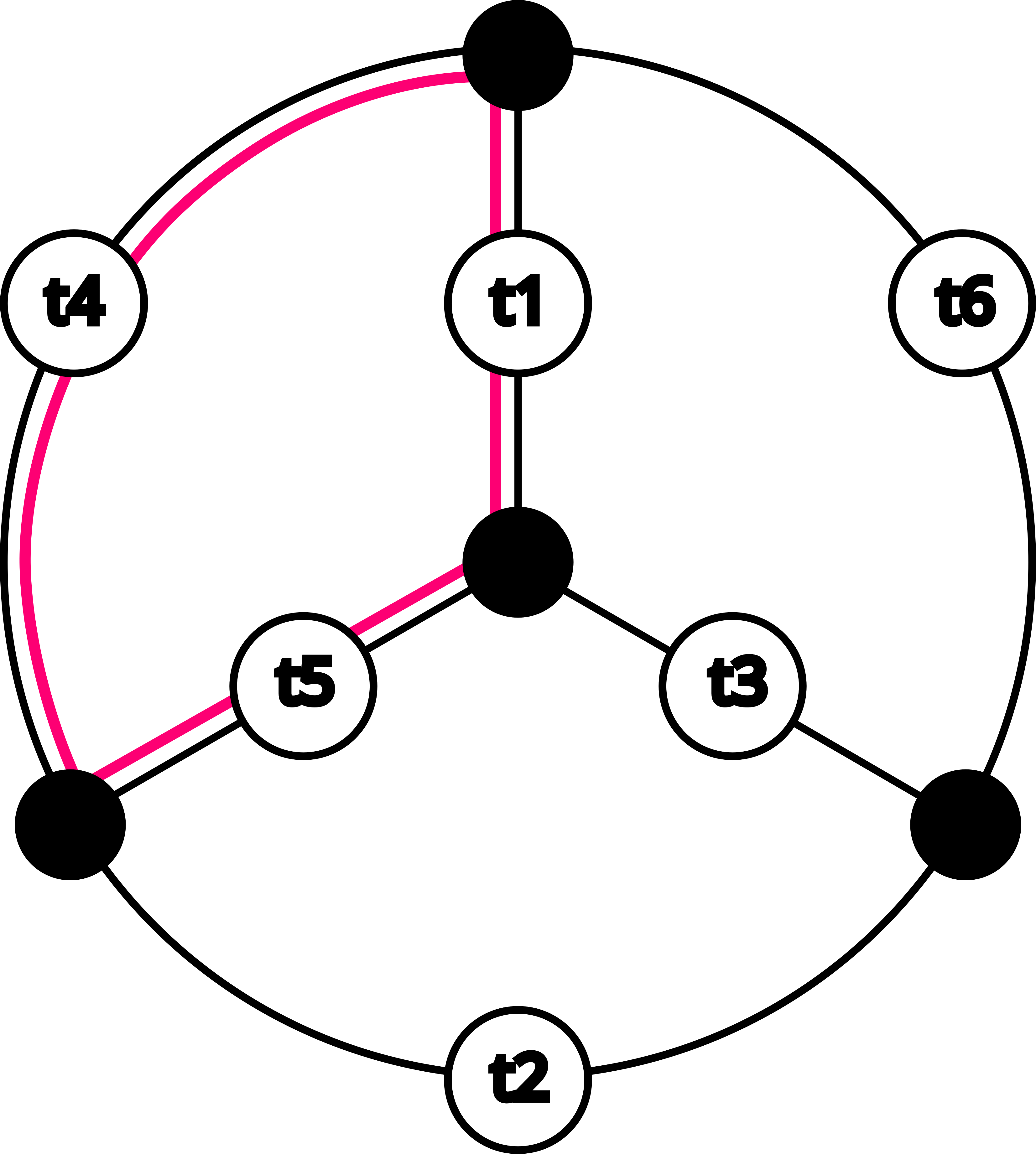}
        \caption{$\frac{t_1}{1}\frac{0}{0}\frac{0}{0}\frac{t_4}{1}\frac{t_5}{1}\frac{0}{0}$}
        \label{fig:complete_graph_K4_100110}
    \end{subfigure}
    \begin{subfigure}[b]{0.3\textwidth}
        \centering
        \includegraphics[width=0.6\textwidth]{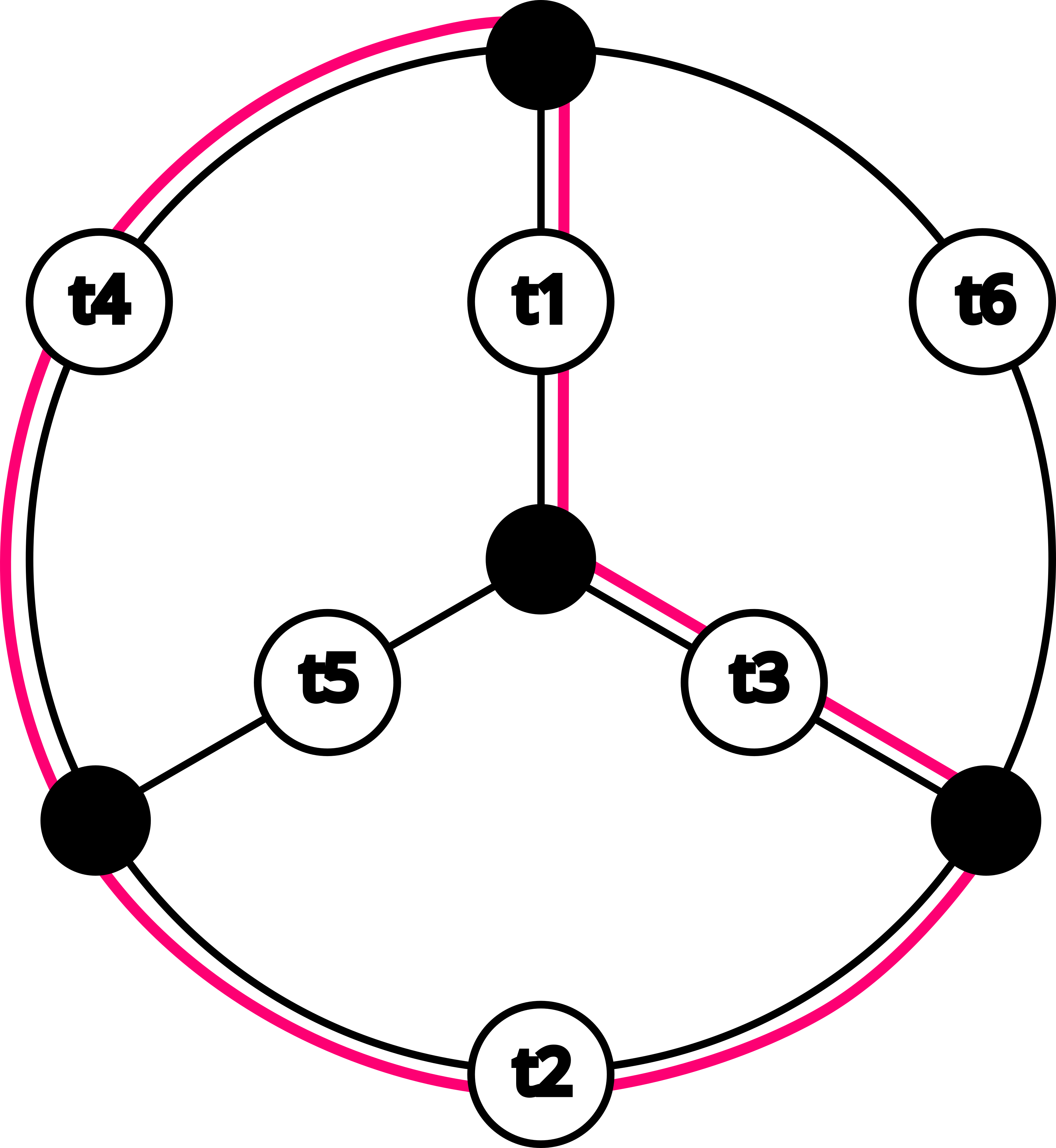}
        \caption{$\frac{t_1}{1}\frac{t_2}{1}\frac{t_3}{1}\frac{t_4}{1}\frac{0}{0}\frac{0}{0}$}
        \label{fig:complete_graph_K4_111100}
    \end{subfigure}
    \begin{subfigure}[b]{0.3\textwidth}
        \centering
        \includegraphics[width=0.6\textwidth]{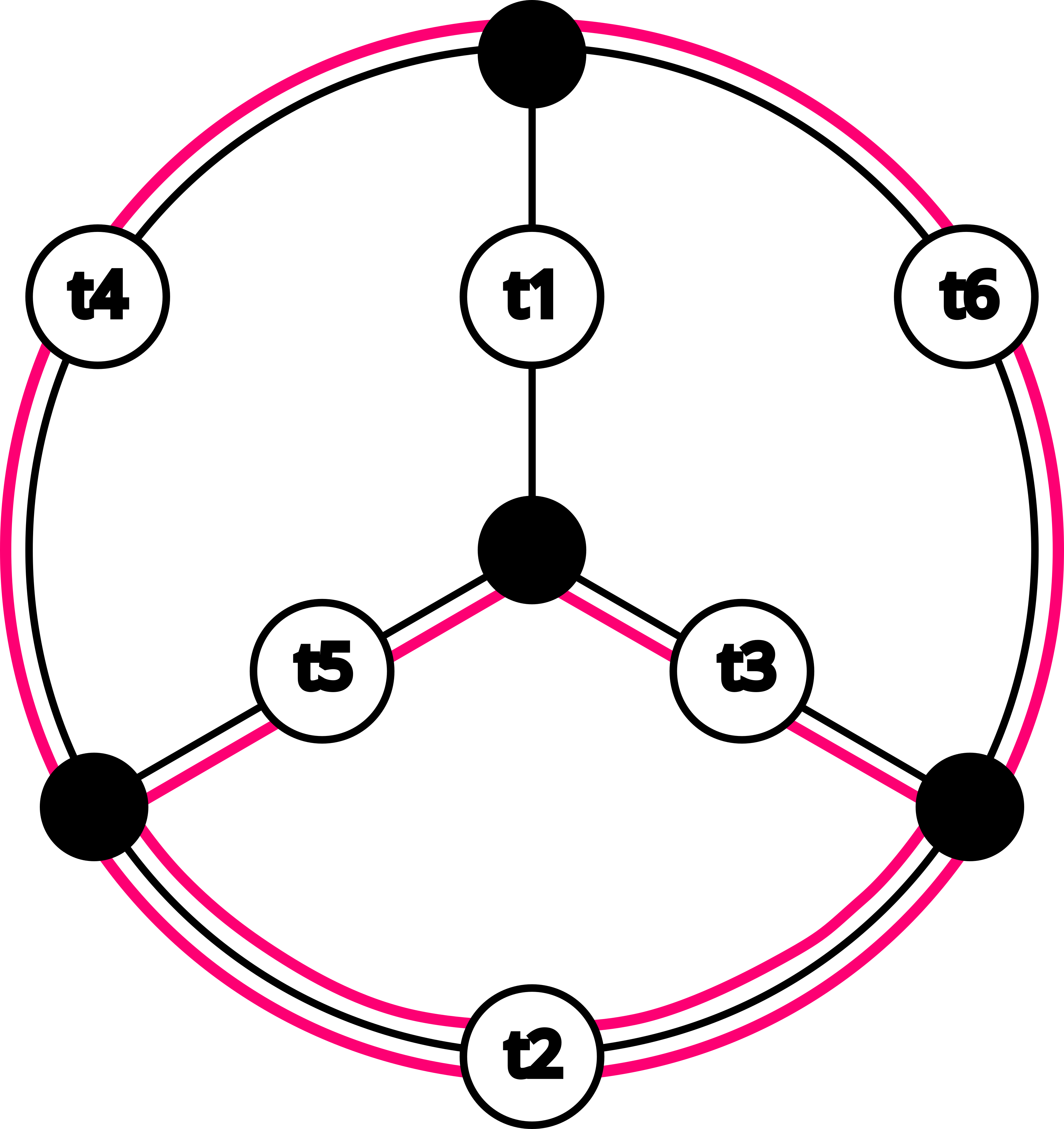}
        \caption{$\frac{0}{0}\frac{t_2}{2}\frac{t_3}{1}\frac{t_4}{1}\frac{t_5}{1}\frac{t_6}{1}$}
        \label{fig:complete_graph_K4_021111}
    \end{subfigure}

    \vskip\baselineskip

    \begin{subfigure}[b]{0.3\textwidth}
        \centering
        \includegraphics[width=0.6\textwidth]{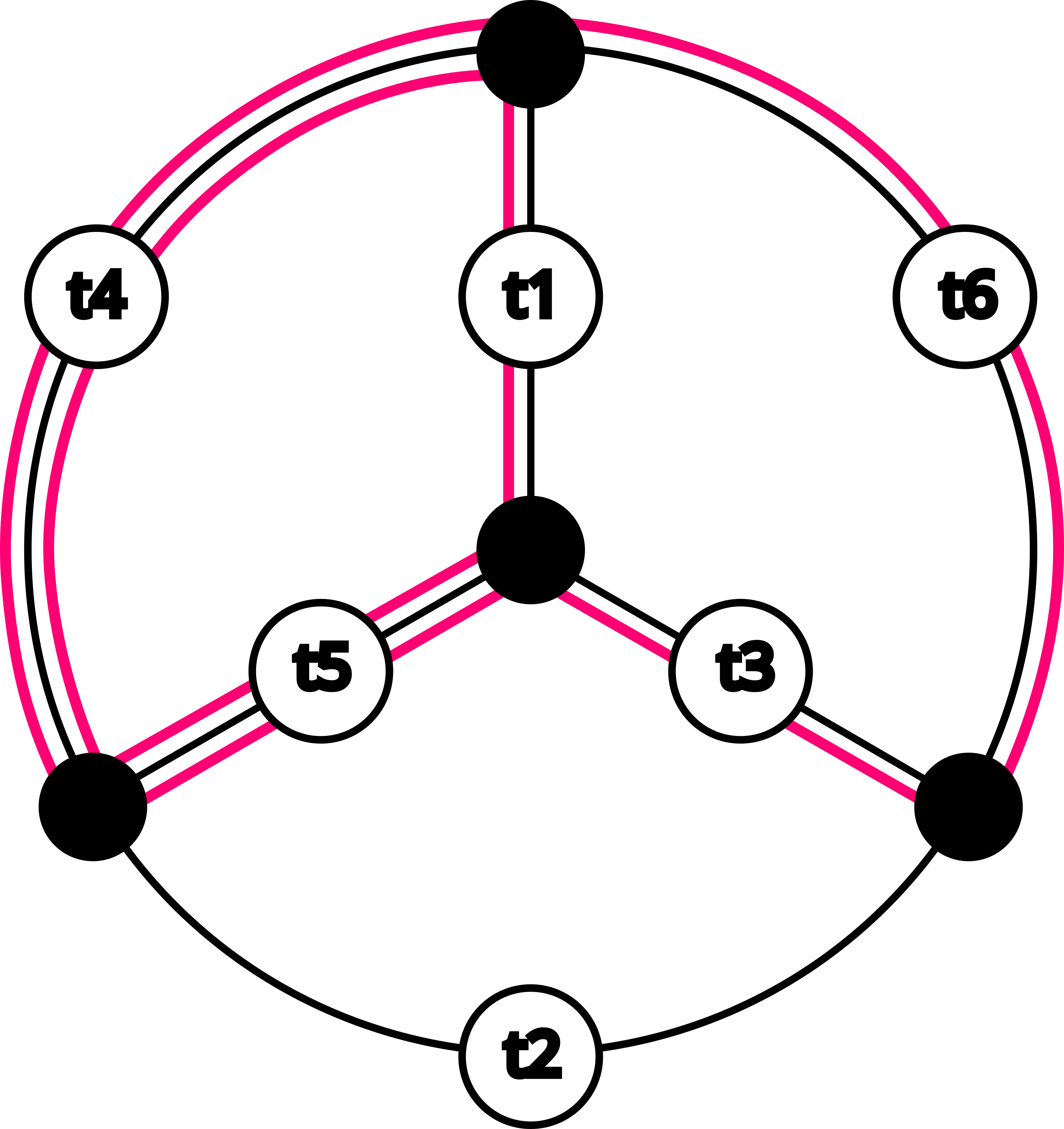}
        \caption{$\frac{t_1}{1}\frac{0}{0}\frac{t_3}{1}\frac{t_4}{2}\frac{t_5}{2}\frac{t_6}{1}$}
        \label{fig:complete_graph_K4_101221}
    \end{subfigure}
    \begin{subfigure}[b]{0.3\textwidth}
        \centering
        \includegraphics[width=0.6\textwidth]{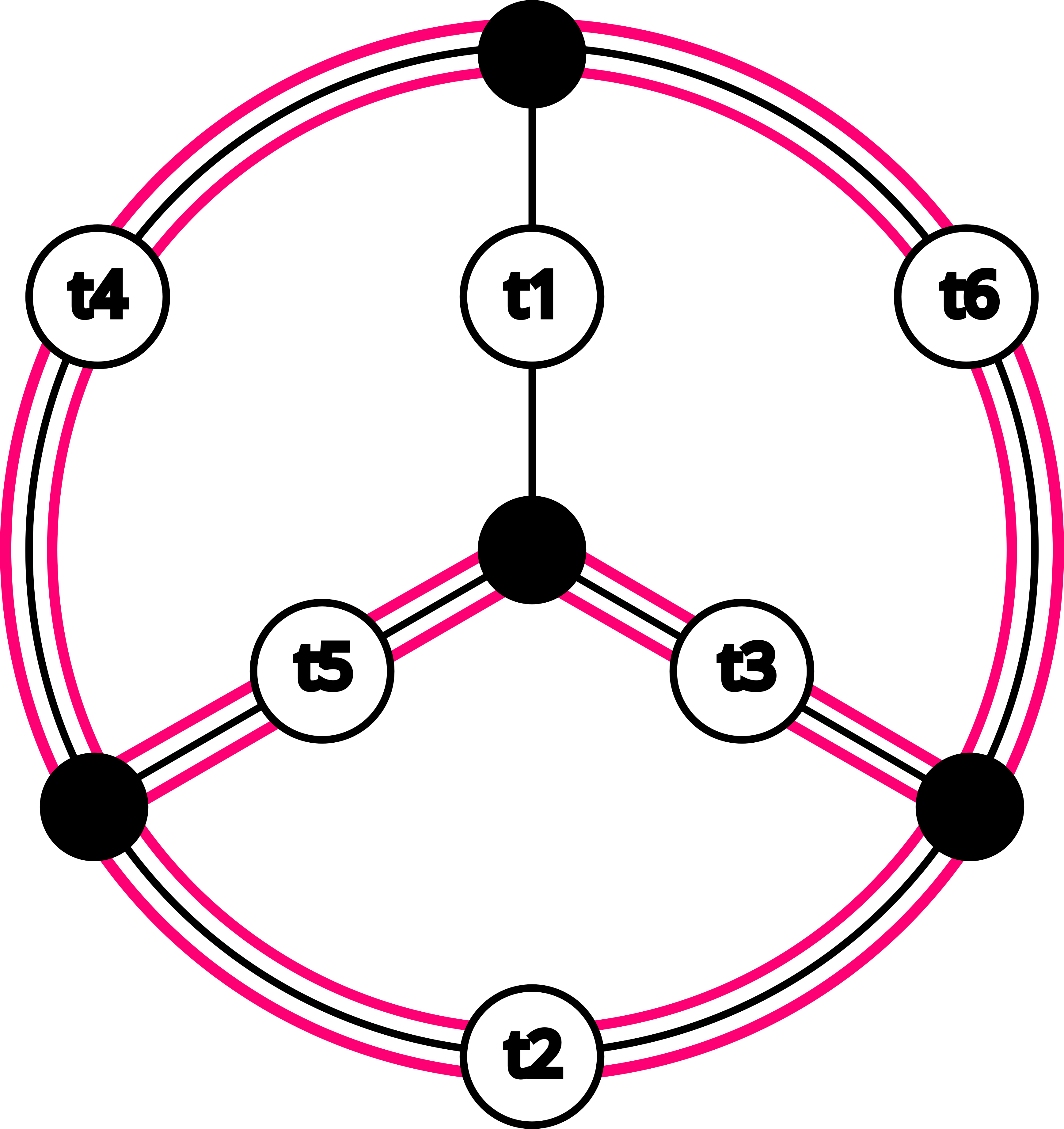}
        \caption{$\frac{0}{0}\frac{t_2}{2}\frac{t_3}{2}\frac{t_4}{2}\frac{t_5}{2}\frac{t_6}{2}$}
        \label{fig:complete_graph_K4_022222}
    \end{subfigure}
    \begin{subfigure}[b]{0.3\textwidth}
        \centering
        \includegraphics[width=0.6\textwidth]{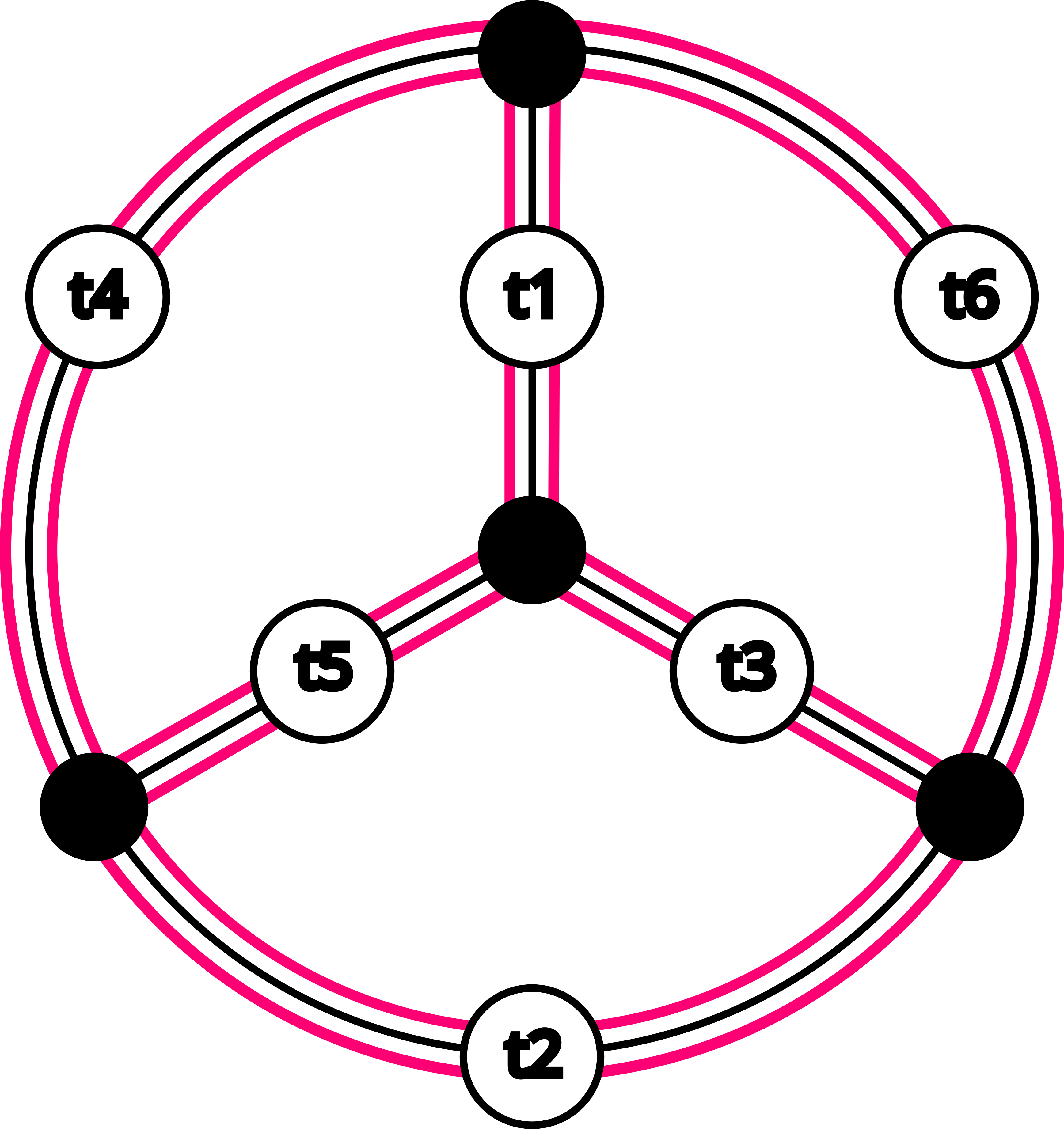}
        \caption{$\frac{t_1}{2}\frac{t_2}{2}\frac{t_3}{2}\frac{t_4}{2}\frac{t_5}{2}\frac{t_6}{2}$}
        \label{fig:complete_graph_K4_222222}
    \end{subfigure}
    \caption{Examples of decorations of the $K_4$ graph with closed loops. (a) Single helices are placed along Edges~$1$, $4$ and $5$. A closed loop is obtained by connecting the open ends of these single helices. The number of components along each edge can be increased while still ensuring that the open ends are connected, potentially resulting in more closed loops. This is illustrated in (c), where a double helix is placed along Edge~$2$. The actual number of closed loops (and the number of distinct components of the corresponding 3-periodic tangle) depends on the degree of twisting of the double helix, encoded by $t_2$. The decoration in (f) corresponds to the simplest and most symmetrical decoration where \textbf{srs} is the scaffold.}
    \label{fig:K4_and_number of strandss}
\end{figure}

To construct a 3-periodic tangle with \textbf{srs} acting as the scaffold, the edges of its translational unit are decorated with carefully chosen helices, whose open ends are then joined seamlessly at the vertices of the unit. The numbers of components of these helices can be obtained from the complete graph $K_4$, due to the correspondence between the translational unit of \textbf{srs} and this graph. Indeed, the quotient of a 3-periodic tangle on \textbf{srs} is a collection of closed loops that lie along the edges of $K_4$. Conversely, a collection of closed loops on $K_4$ corresponds to a decoration of the translational unit of \textbf{srs}, and therefore, to a 3-periodic tangle on \textbf{srs}, by reversing the edge-gluing transformation of the translational unit of \textbf{srs} into the $K_4$ graph. It suffices, therefore, to determine decorations of $K_4$ with closed loops. In Fig.~\ref{fig:complete_graph_K4_100110}, a single closed loop is obtained by placing single helices on Edges~$1$, $4$, and $5$, and by connecting the open ends of these single helices. Another single loop is given in Fig.~\ref{fig:complete_graph_K4_111100}, formed by single helices that lie on four different edges. The number of components per edge can be increased, potentially resulting in more closed loops. This is the case, for example, for the decoration in Fig.~\ref{fig:complete_graph_K4_021111}, where a double helix is placed along Edge~$2$. However, in this example, the number of closed loops (and therefore, the number of distinct components of the corresponding 3-periodic tangle) depends on the degree of twisting of the helix along Edge~$2$, which is encoded by $t_2$.

\subsection{Degrees of twisting of helices}
\begin{figure}[hbtp]
    \centering
    \begin{subfigure}[b]{0.19\textwidth}
        \centering
        \includegraphics[width=0.75\textwidth]{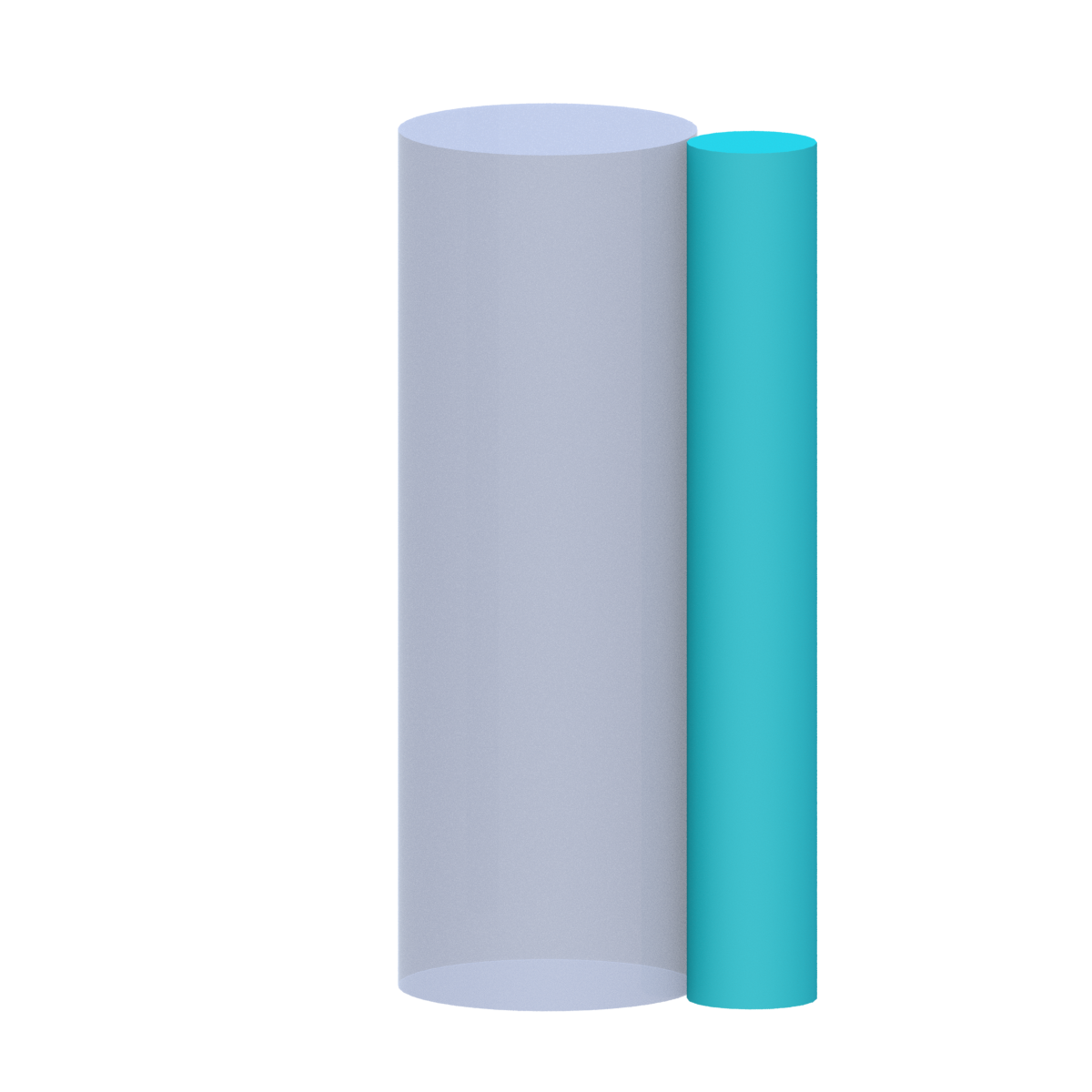}
        \caption{}
        \label{fig:edge_and_single_helix}
    \end{subfigure}
    \begin{subfigure}[b]{0.19\textwidth}
        \centering
        \includegraphics[width=0.75\textwidth]{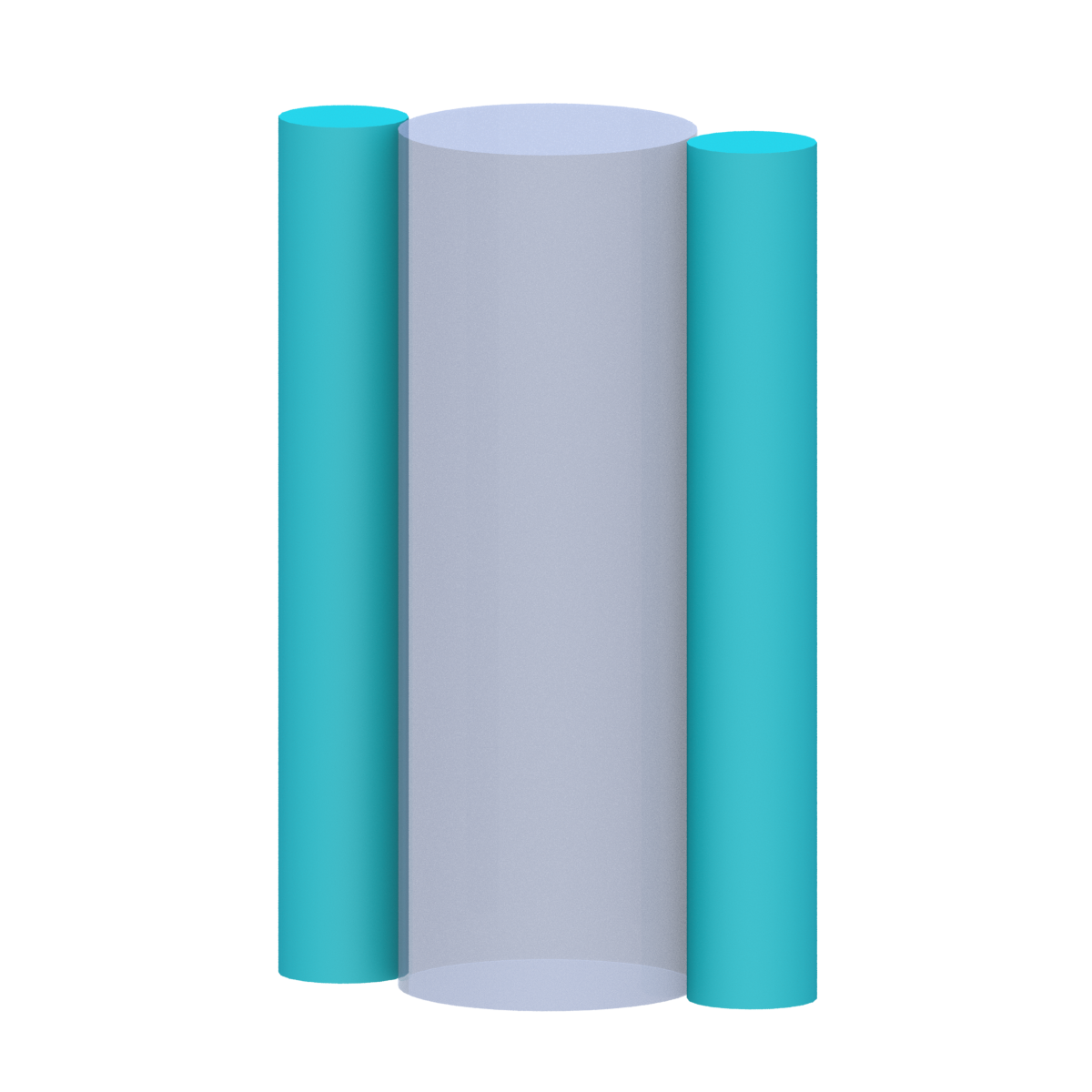}
        \caption{}
        \label{fig:edge_and_double_helix}
    \end{subfigure}
    \begin{subfigure}[b]{0.19\textwidth}
        \centering
        \includegraphics[width=0.75\textwidth]{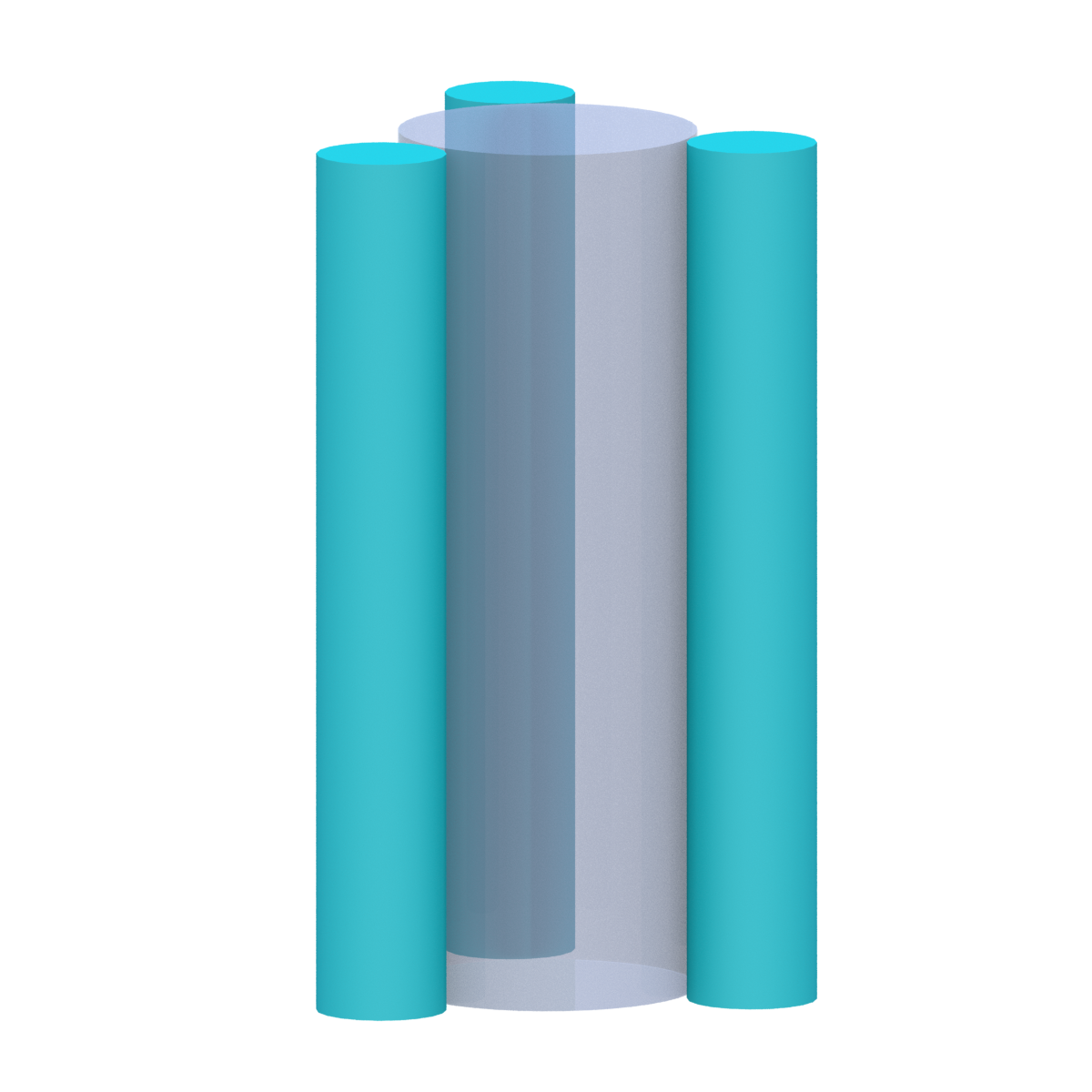}
        \caption{}
        \label{fig:edge_and_triple_helix}
    \end{subfigure}
    \begin{subfigure}[b]{0.19\textwidth}
        \centering
        \includegraphics[width=0.75\textwidth]{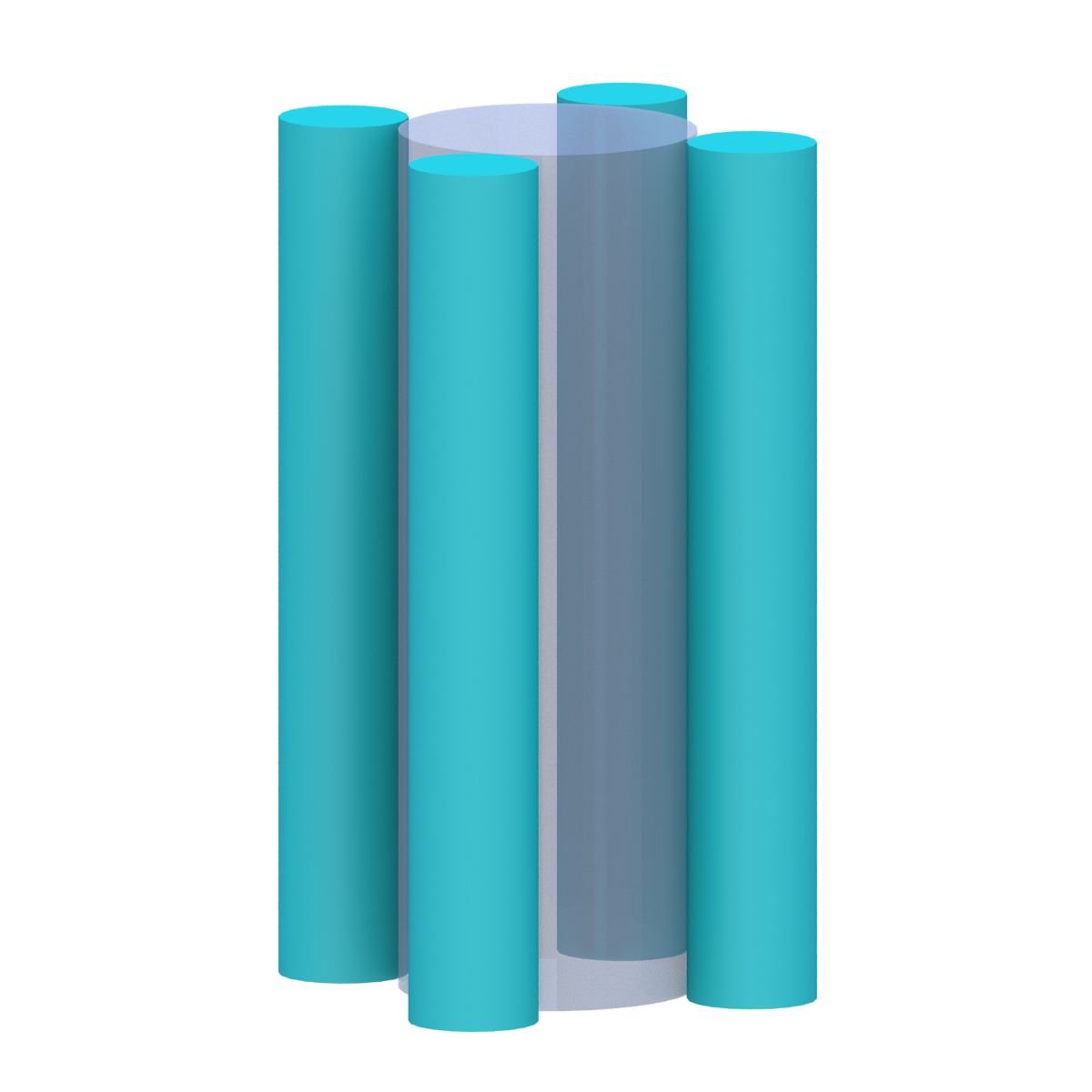}
        \caption{}
        \label{fig:edge_and_quadruple_helix}
    \end{subfigure}
    \begin{subfigure}[b]{0.19\textwidth}
        \centering
        \includegraphics[width=0.75\textwidth]{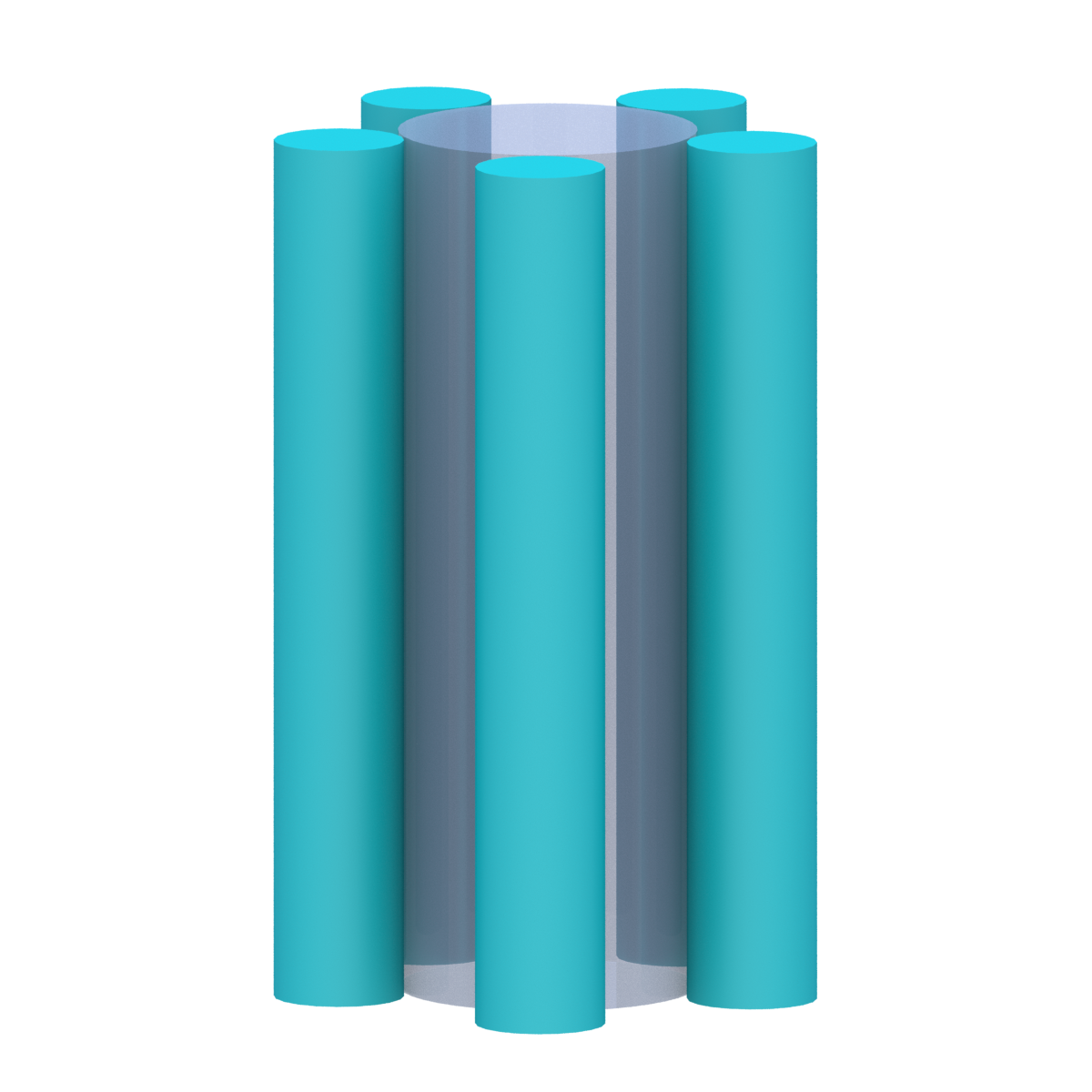}
        \caption{}
        \label{fig:edge_and_quintuple_helix}
    \end{subfigure}
    \caption{Arrangements of the components of various helices along one edge of the network scaffold. (a) The single component of a single helix has no special placement requirements. The components of a double helix (b), triple helix (c), quadruple helix (d) and quintuple helix (e) are positioned at angular intervals of $360^\circ/2$, $360^\circ/3$, $360^\circ/4$, and $360^\circ/5$, respectively.}
    \label{fig:edges_and_helices}
\end{figure}

Once their numbers of strands have been determined, the helices need to be carefully positioned in space along the edges of \textbf{srs}, which constrains the degrees of twisting they can adopt. Along a given edge, it is natural to arrange the components of a helix in a highly symmetric configuration, as presented in Fig.~\ref{fig:edges_and_helices}. For example, the two components of a double helix should be placed on opposite sides of the edge, forming an angle of $180^\circ$ between them. The three components of a triple helix should be positioned at $120^\circ$ intervals. Similarly, the components of a quadruple helix should be positioned at $360^\circ/4$ intervals, those of a quintuple helix at $360^\circ/5$ intervals, and so on and so forth.

\begin{figure}[hbtp]
    \centering
    \begin{subfigure}[b]{0.19\textwidth}
        \centering
        \includegraphics[width=0.75\textwidth]{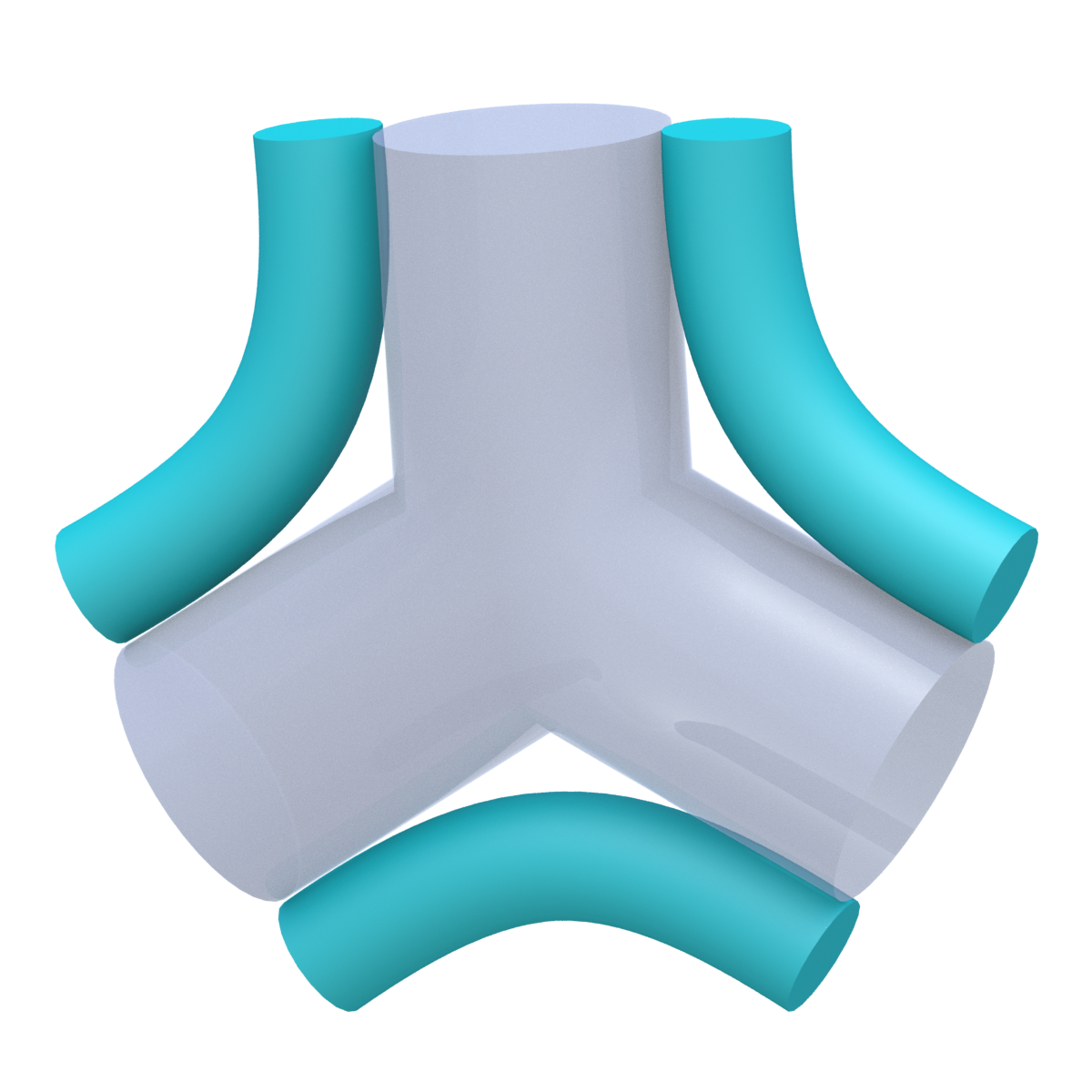}
        \caption{}
        \label{fig:joint_222}
    \end{subfigure}
    \begin{subfigure}[b]{0.19\textwidth}
        \centering
        \includegraphics[width=0.75\textwidth]{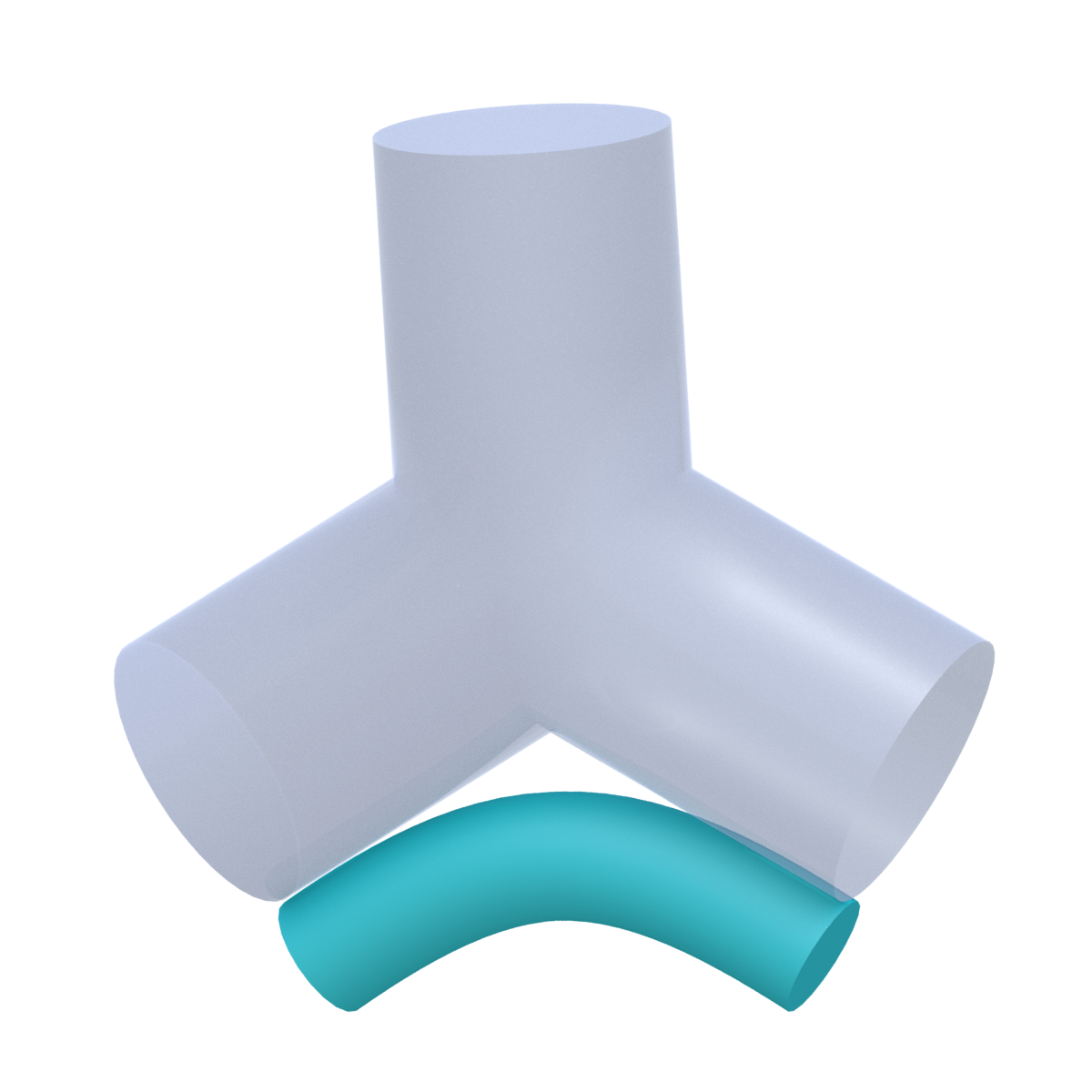}
        \caption{}
        \label{fig:joint_011}
    \end{subfigure}
    \begin{subfigure}[b]{0.19\textwidth}
        \centering
        \includegraphics[width=0.75\textwidth]{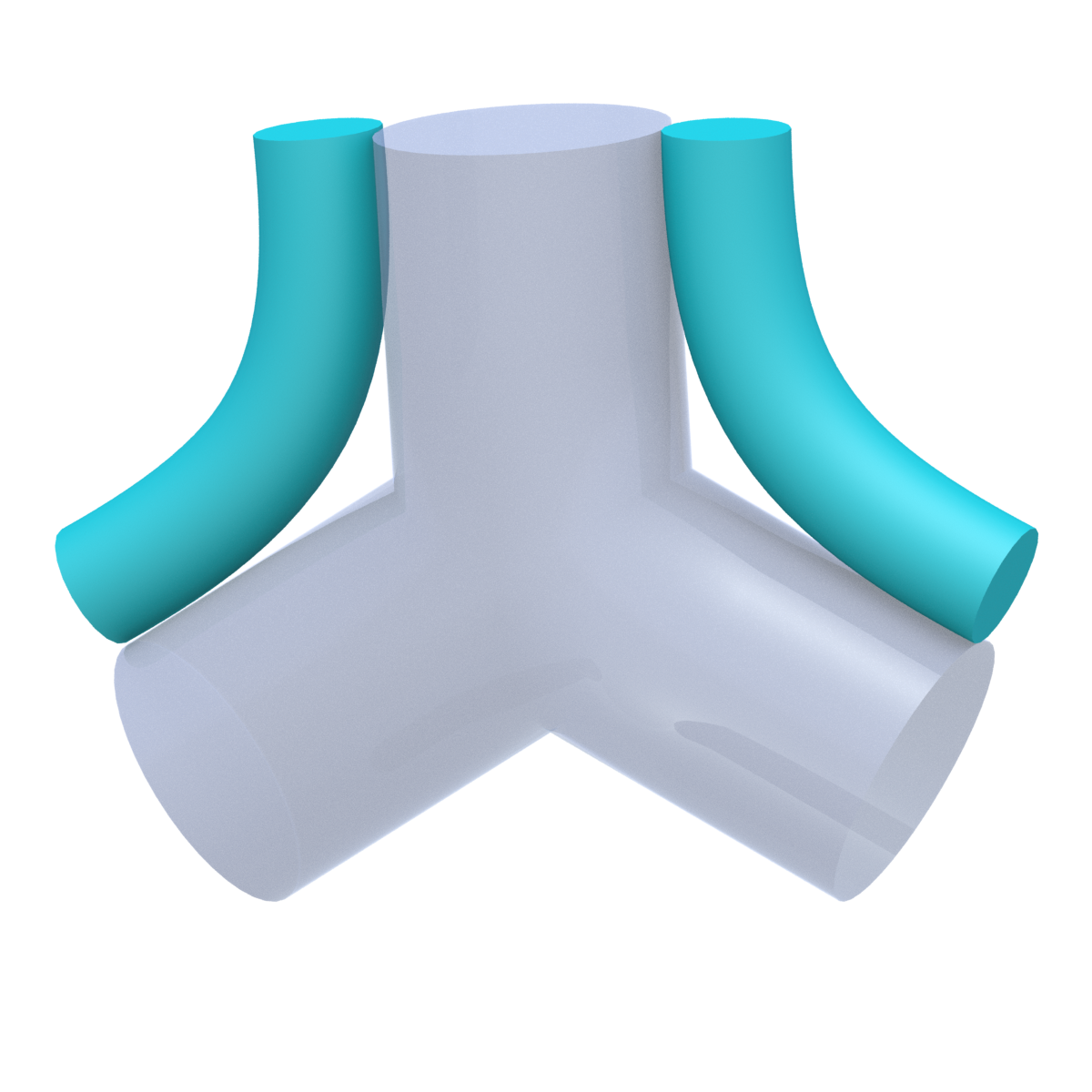}
        \caption{}
        \label{fig:joint_211}
    \end{subfigure}
    \begin{subfigure}[b]{0.19\textwidth}
        \centering
        \includegraphics[width=0.75\textwidth]{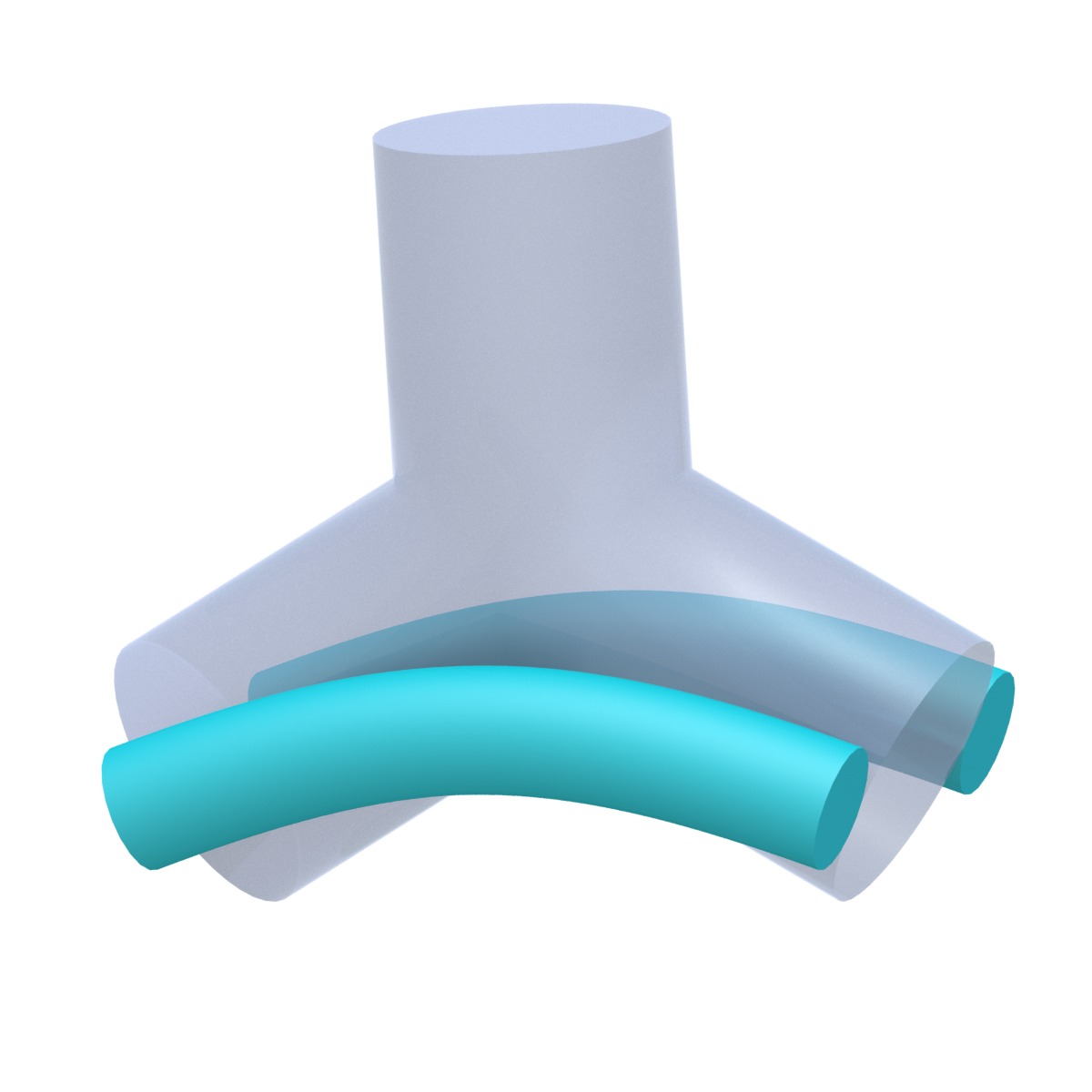}
        \caption{}
        \label{fig:joint_022}
    \end{subfigure}
    \begin{subfigure}[b]{0.19\textwidth}
        \centering
        \includegraphics[width=0.75\textwidth]{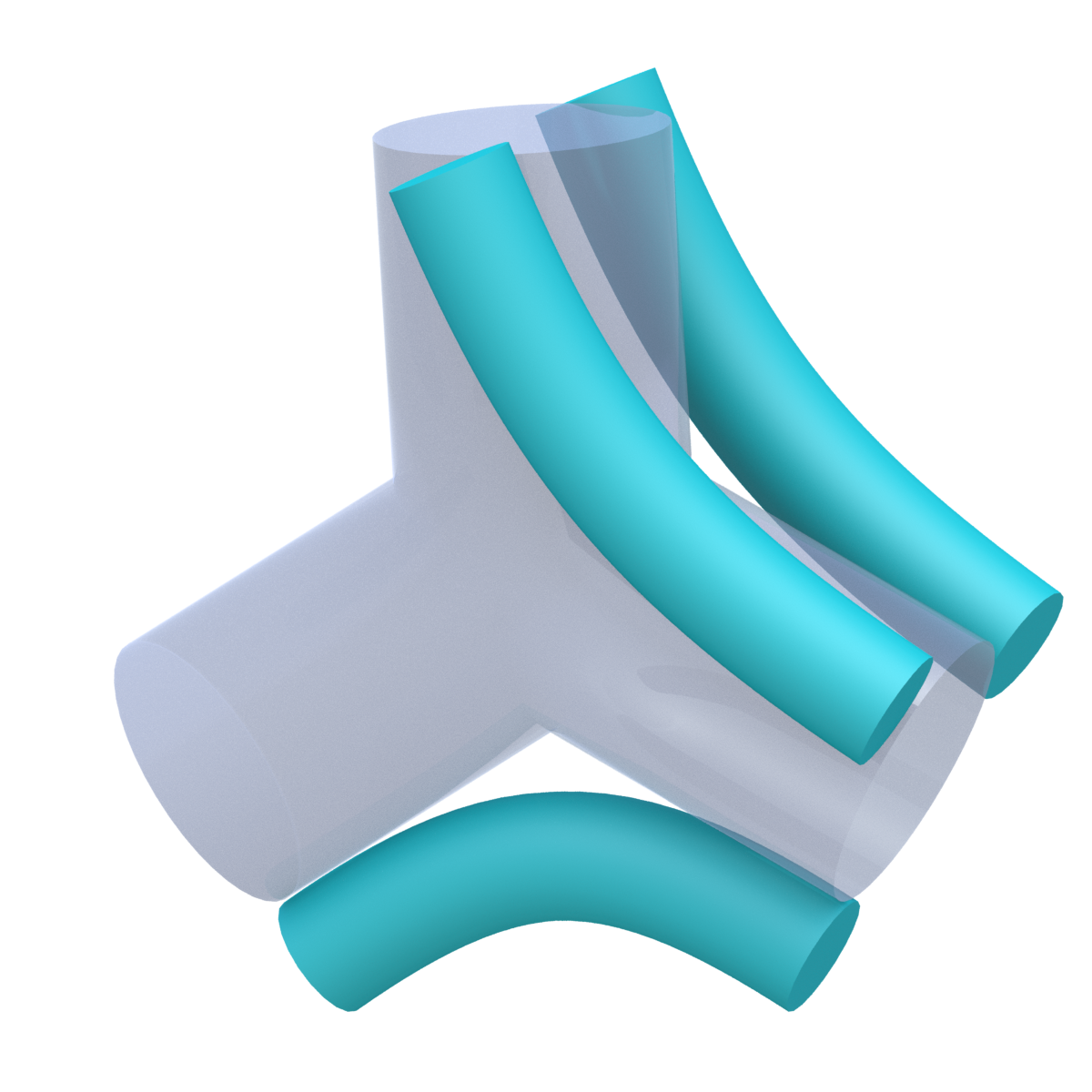}
        \caption{}
        \label{fig:joint_213}
    \end{subfigure}
    \caption{Joints connecting various helices that meet at a vertex of \textbf{srs}. The helices are positioned in a manner that ensures that the joints do not pass through the edges of the network. (a) Joints connecting three double helices. (b,c) Joints derived directly from those shown in (a), connecting mixtures of double and single helices. (d,e) More complex joints, not reported in \cite{evans2026entanglementdesignsymmetryguidedperiodic}, in which the double helices have been rotated by $\frac{0.5}{2} \times 2\pi$ compared with their positions in (a).}
    \label{fig:joints}
\end{figure}

The helices are then joined around the vertices of \textbf{srs}, by connecting the open ends of the three helices that meet at each vertex. The joints must not pass through the edges of the network. In Fig.~\ref{fig:joint_222}, we present the joints that connect the open ends of three double helices positioned in a highly symmetric configuration. From this set of joints, one obtains the joint connecting two single helices, shown in Fig.~\ref{fig:joint_011}, as well as the joints connecting a double helix to two single helices, shown in Fig.~\ref{fig:joint_211}. The joints that connect a double helix to another is shown in Fig.~\ref{fig:joint_022}. These double helices have been rotated relative to their positions in Fig.~\ref{fig:joint_222}, to ensure that the joints do not go through the edges of the network. The rotation is by $\frac{0.5}{2} \times 2\pi$, from which the degree of twisting $\frac{0.1+k}{2} \times 2\pi$ explained in the main manuscript, originates in certain sets of helices. The same rotation occurs in the example in Fig.~\ref{fig:joint_213}, in which a triple helix is connected to a double helix and a single helix.

\begin{figure}[hbtp]
    \centering
        \begin{subfigure}[b]{0.4\textwidth}
            \centering
            \includegraphics[width=0.8\textwidth]{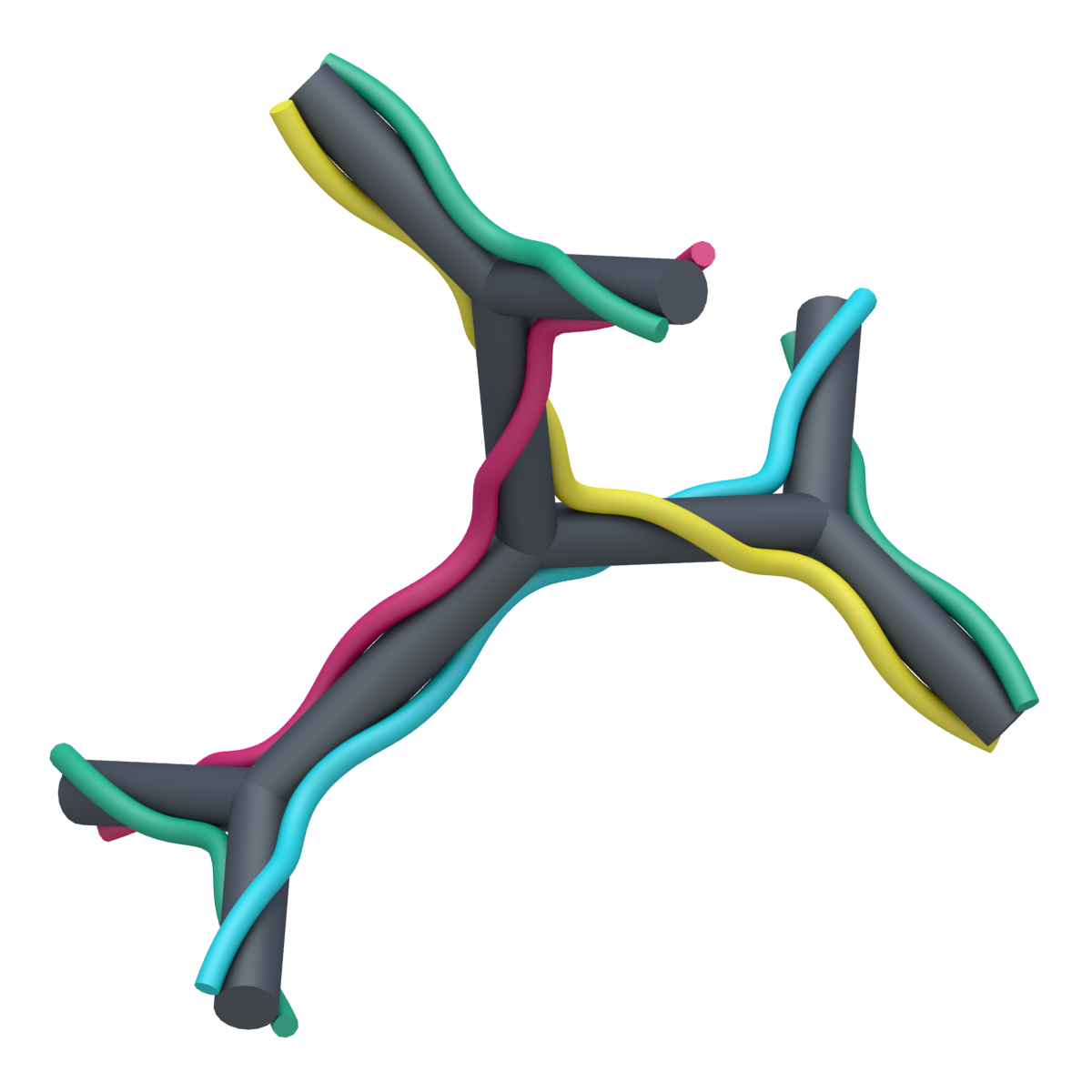}
            \caption{$\frac{0.6}{2}\frac{0.6}{2}\frac{0.6}{2}\frac{0.6}{2}\frac{0.6}{2}\frac{0.6}{2}$}
            \label{fig:0p6on2_0p6on2_0p6on2_0p6on2_0p6on2_0p6on2_tu_first_time}
        \end{subfigure}
        \begin{subfigure}[b]{0.4\textwidth}
            \centering
            \includegraphics[width=0.8\textwidth]{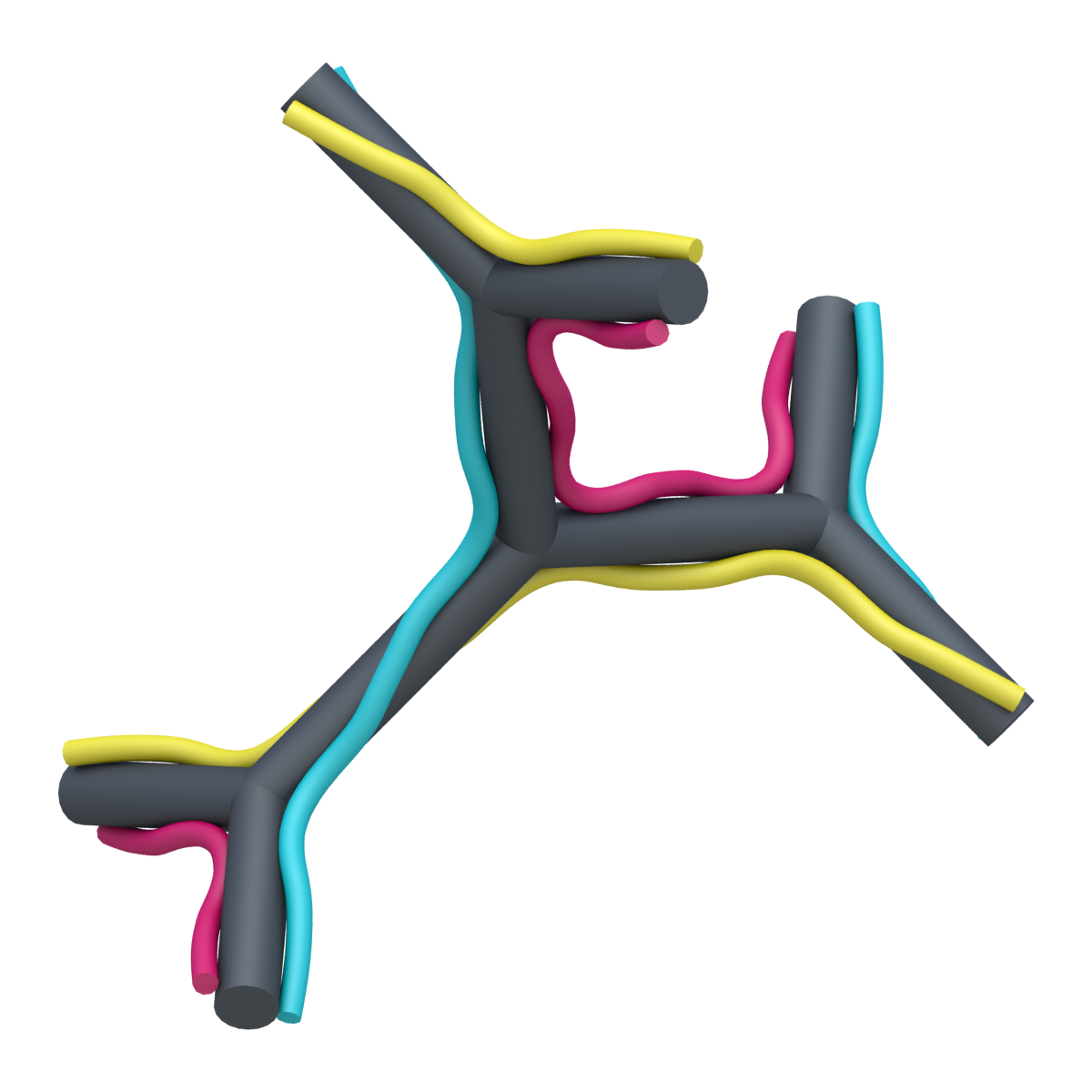}
            \caption{$\frac{\overline{0.4}}{2}\frac{\overline{0.4}}{2}\frac{\overline{0.4}}{2}\frac{\overline{0.4}}{2}\frac{\overline{0.4}}{2}\frac{\overline{0.4}}{2}$}
            \label{fig:n0p4on2_n0p4on2_n0p4on2_n0p4on2_n0p4on2_n0p4on2_tu}
        \end{subfigure}

        \vskip\baselineskip

        \begin{subfigure}[b]{0.4\textwidth}
            \centering
            \includegraphics[width=0.8\textwidth]{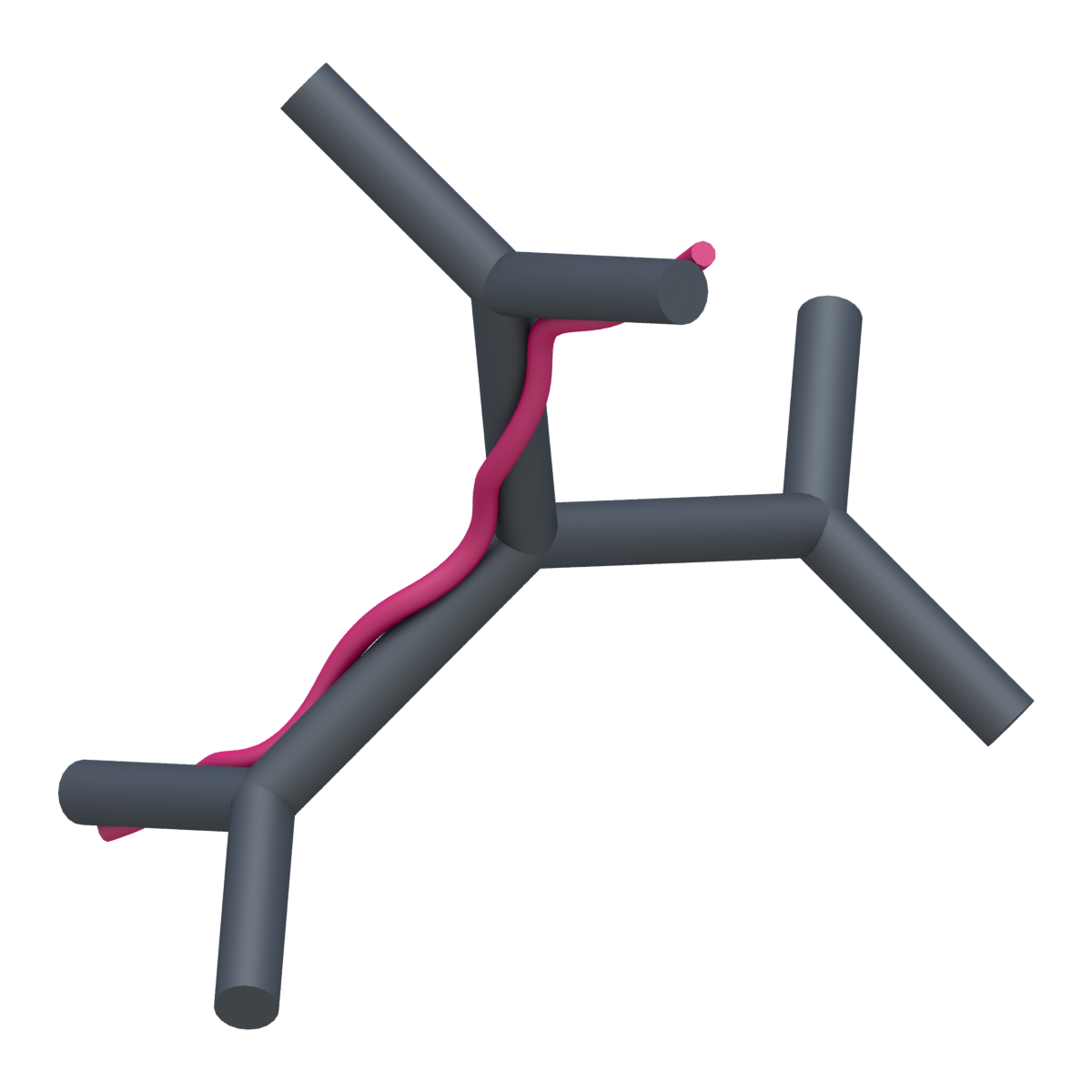}
            \caption{$\frac{0.3}{1}\frac{0}{0}\frac{0}{0}\frac{0.3}{1}\frac{0.3}{1}\frac{0}{0}$}
            \label{fig:0p3on1_0on0_0on0_0p3on1_0p3on1_0on0_tu}
        \end{subfigure}
        \begin{subfigure}[b]{0.4\textwidth}
            \centering
            \includegraphics[width=0.8\textwidth]{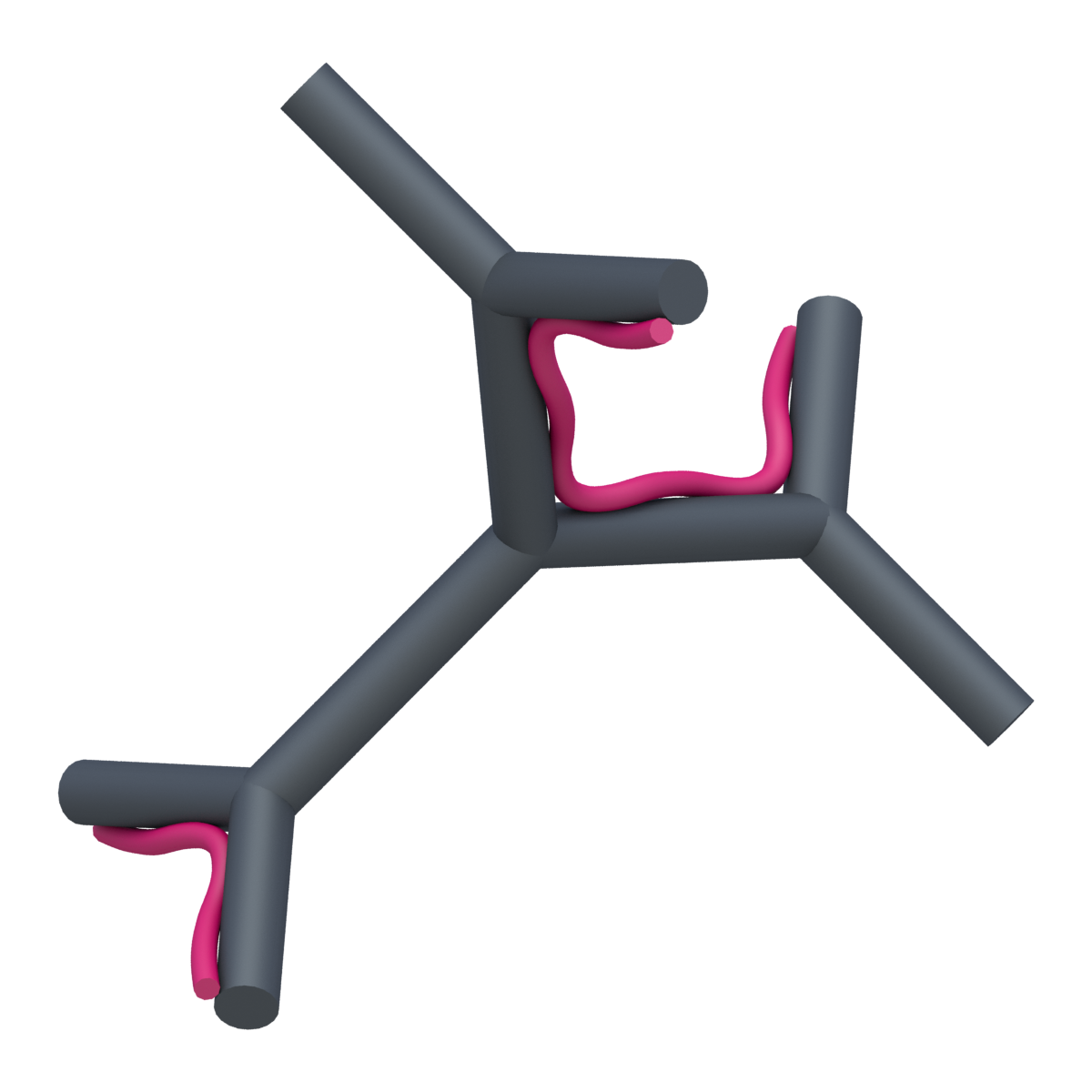}
            \caption{$\frac{\overline{0.2}}{1}\frac{\overline{0.2}}{1}\frac{\overline{0.2}}{1}\frac{\overline{0.2}}{1}\frac{0}{0}\frac{0}{0}$}
            \label{fig:n0p2on1_n0p2on1_n0p2on1_n0p2on1_0on0_0on0_tu}
        \end{subfigure}        
    \caption{Various decorations of the translational unit of \textbf{srs\textsuperscript{-}}. (a,b) The two simplest most symmetrical decorations of the translation unit of \textbf{srs\textsuperscript{-}}. Both correspond to the decoration of $K_4$ that is shown in Fig.~\ref{fig:complete_graph_K4_222222}. The joints are all of the type shown in Fig.~\ref{fig:joint_222}, and the helices twist by $\frac{0.6}{2} \times 2\pi$ and $\frac{\overline{0.4}}{2} \times 2\pi$, respectively. (c,d) Subsets of the former decorations. They correspond to decorations of $K_4$ shown in Figs.~\ref{fig:complete_graph_K4_100110} and \ref{fig:complete_graph_K4_111100}, respectively. Although the joints are all of the type shown in Fig.~\ref{fig:joint_011}, their arrangement constrains the helices to twist by different amounts, namely $\frac{0.3}{1} \times 2\pi$ and $\frac{\overline{0.2}}{1} \times 2\pi$, respectively.}
    \label{fig:possible_twists_1}
\end{figure}

\begin{figure}[hbtp]
    \centering
    \begin{subfigure}[b]{0.4\textwidth}
        \centering
        \includegraphics[width=0.8\textwidth]{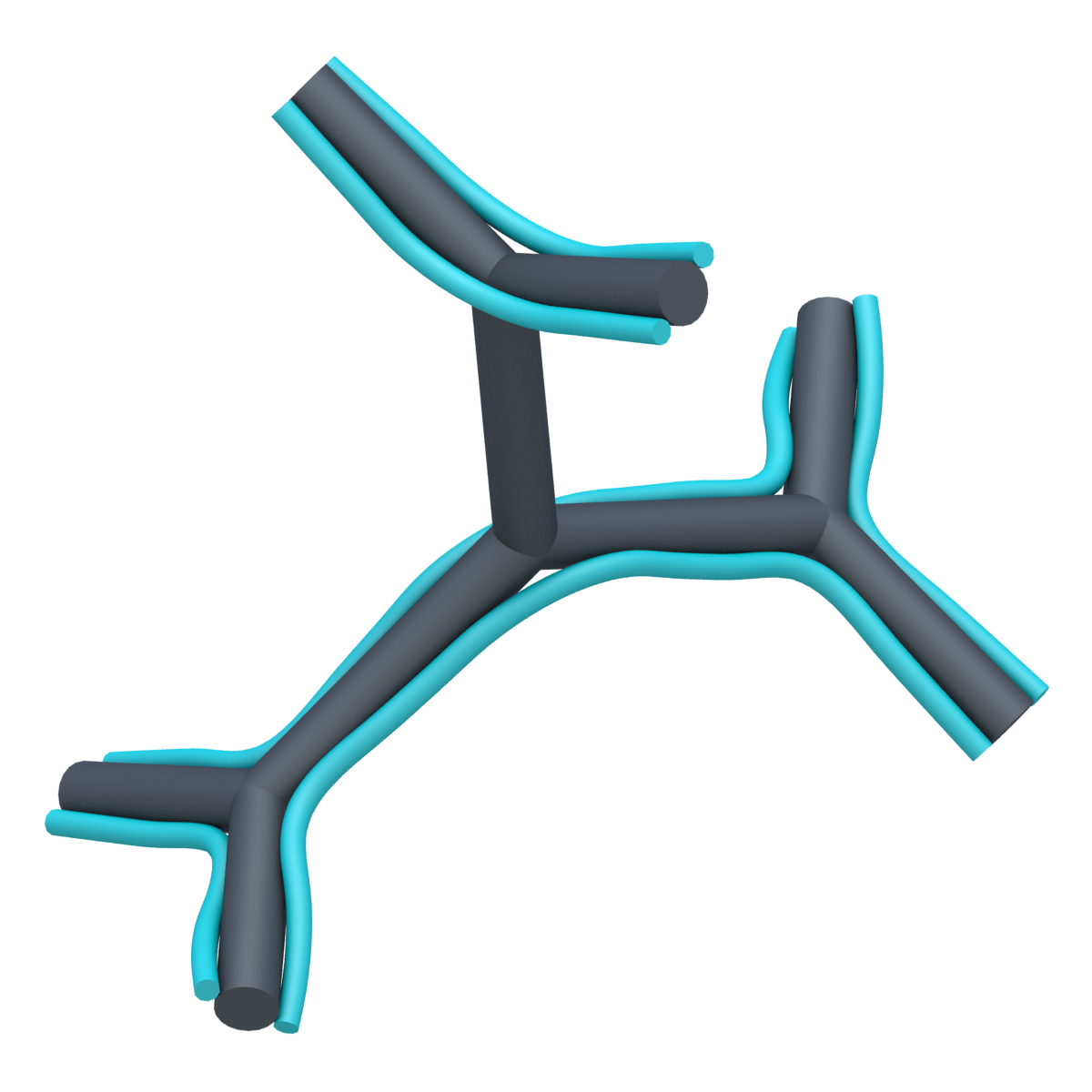}
        \caption{$\frac{0}{0}\frac{\overline{0.4}}{2}\frac{0.1}{2}\frac{0.1}{2}\frac{0.1}{2}\frac{0.1}{2}$}
        \label{fig:0on0_n0p4on2_0p1on2_0p1on2_0p1on2_0p1on2_tu}
    \end{subfigure}
    \begin{subfigure}[b]{0.4\textwidth}
        \centering
        \includegraphics[width=0.8\textwidth]{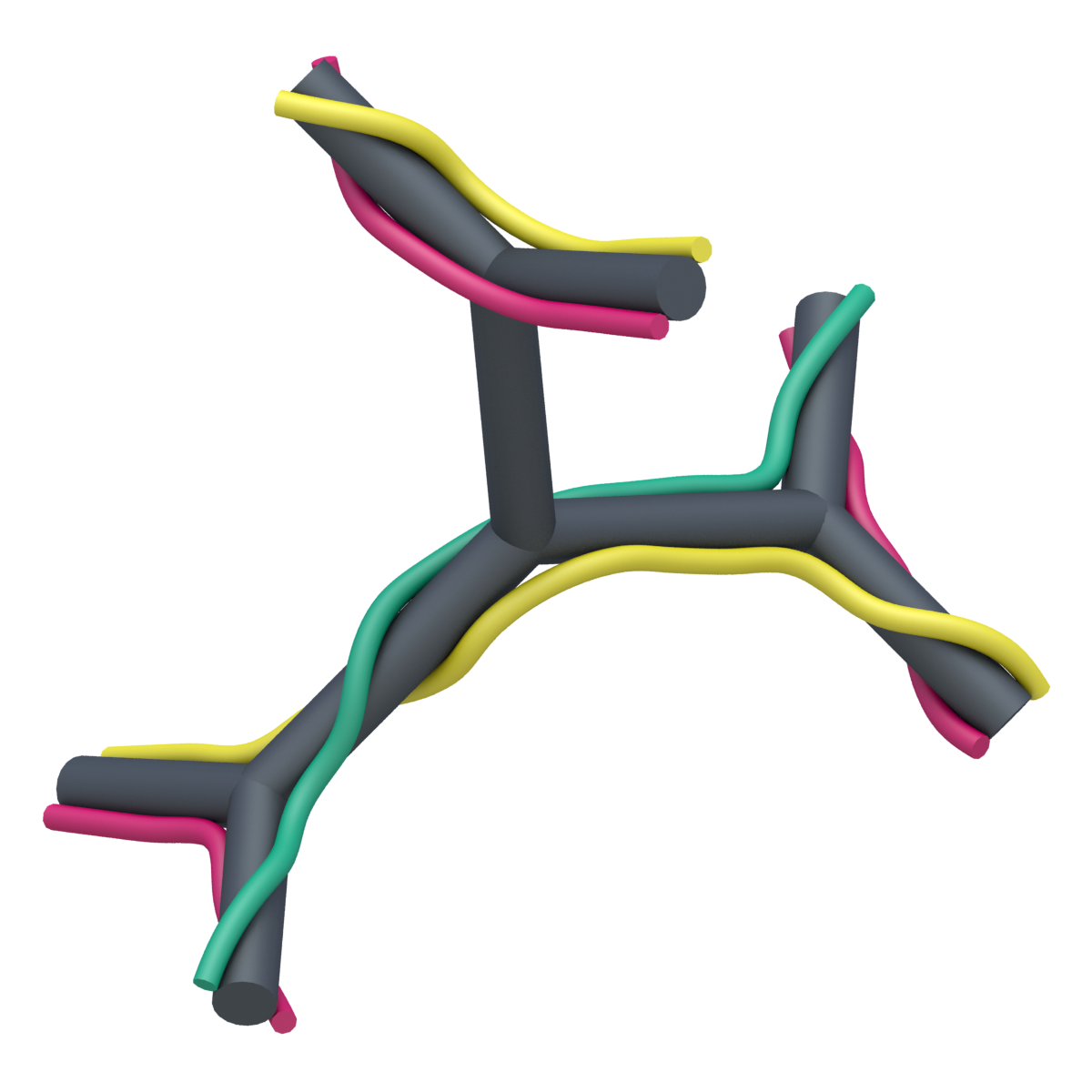}
        \caption{$\frac{0}{0}\frac{0.6}{2}\frac{0.1}{2}\frac{0.1}{2}\frac{\overline{0.9}}{2}\frac{\overline{0.9}}{2}$}
        \label{fig:0on0_0p6on2_0p1on2_0p1on2_n0p9on2_n0p9on2_tu}
    \end{subfigure}
    \caption{Two decorations of the translational unit of \textbf{srs\textsuperscript{-}} in which some joints are of the type given in Fig.~\ref{fig:joint_022}. They correspond to the decoration of $K_4$ displayed in Fig.~\ref{fig:complete_graph_K4_022222}. The joints constrain some helices to twist by $\frac{0.1}{2} \times 2\pi$ and by $\frac{\overline{0.9}}{1} \times 2\pi$, twists that are not possible with highly symmetric decorations \cite{evans2026entanglementdesignsymmetryguidedperiodic}.}
    \label{fig:possible_twists_2}
\end{figure}

The arrangement of the joints placed at the four vertices of the translational unit of \textbf{srs} constrains the helices to admit only certain degrees of twisting. For example, as explained in \cite{evans2026entanglementdesignsymmetryguidedperiodic}, the helices of the two simplest and most symmetrical 3-periodic tangles obtained on \textbf{srs\textsuperscript{-}} twist by $\frac{0.6}{2} \times 2\pi$ and $\frac{\overline{0.4}}{2} \times 2\pi$, respectively. The corresponding decorations are shown in Figs.~\ref{fig:0p6on2_0p6on2_0p6on2_0p6on2_0p6on2_0p6on2_tu_first_time} and \ref{fig:n0p4on2_n0p4on2_n0p4on2_n0p4on2_n0p4on2_n0p4on2_tu}, respectively.
The degrees of twisting of single helices can be readily determined from these examples. Indeed, the decorations shown in Figs.~\ref{fig:0p3on1_0on0_0on0_0p3on1_0p3on1_0on0_tu} and \ref{fig:n0p2on1_n0p2on1_n0p2on1_n0p2on1_0on0_0on0_tu} are but subsets of the former. Therefore, the corresponding degrees of twisting are $\frac{0.3}{1} \times 2\pi$ and $\frac{\overline{0.2}}{1} \times 2\pi$, respectively, giving rise to the $\frac{0.3+k}{1} \times 2\pi$ and $\frac{-0.2+k}{1} \times 2\pi$ degrees of twisting described in the main manuscript. The joints placed at the four vertices of the translational unit in both decorations are all of the type displayed in Fig.~\ref{fig:joint_011}, however it is their arrangement that constrains the single helices to admit different degrees of twisting. Similarly, due to the numbers of strands of the decorations shown in Figs.~\ref{fig:0on0_0p6on2_0p1on2_0p1on2_n0p9on2_n0p9on2_tu} and Figs.~\ref{fig:0on0_n0p4on2_0p1on2_0p1on2_0p1on2_0p1on2_tu}, two sets of joints are of the type shown in Fig.~\ref{fig:joint_222}, and the other two sets are of the type shown in Fig.~\ref{fig:joint_022}. Because of this, some helices twist by $\frac{0.1}{2} \times 2\pi$ and $\frac{\overline{0.9}}{2} \times 2 \pi$, twists that are not possible with highly symmetric decorations \cite{evans2026entanglementdesignsymmetryguidedperiodic}. These values correspond to the $\frac{0.3 \times 2 - 0.5 +k}{2} \times 2\pi$ degrees of twisting described in the main manuscript.

\newpage

\subsection{Constructing tangles with higher-genus translational units}
\begin{figure}[hbtp]
    \centering
    \begin{subfigure}[b]{0.4\textwidth}
        \centering
        \includegraphics[width=0.925\textwidth]{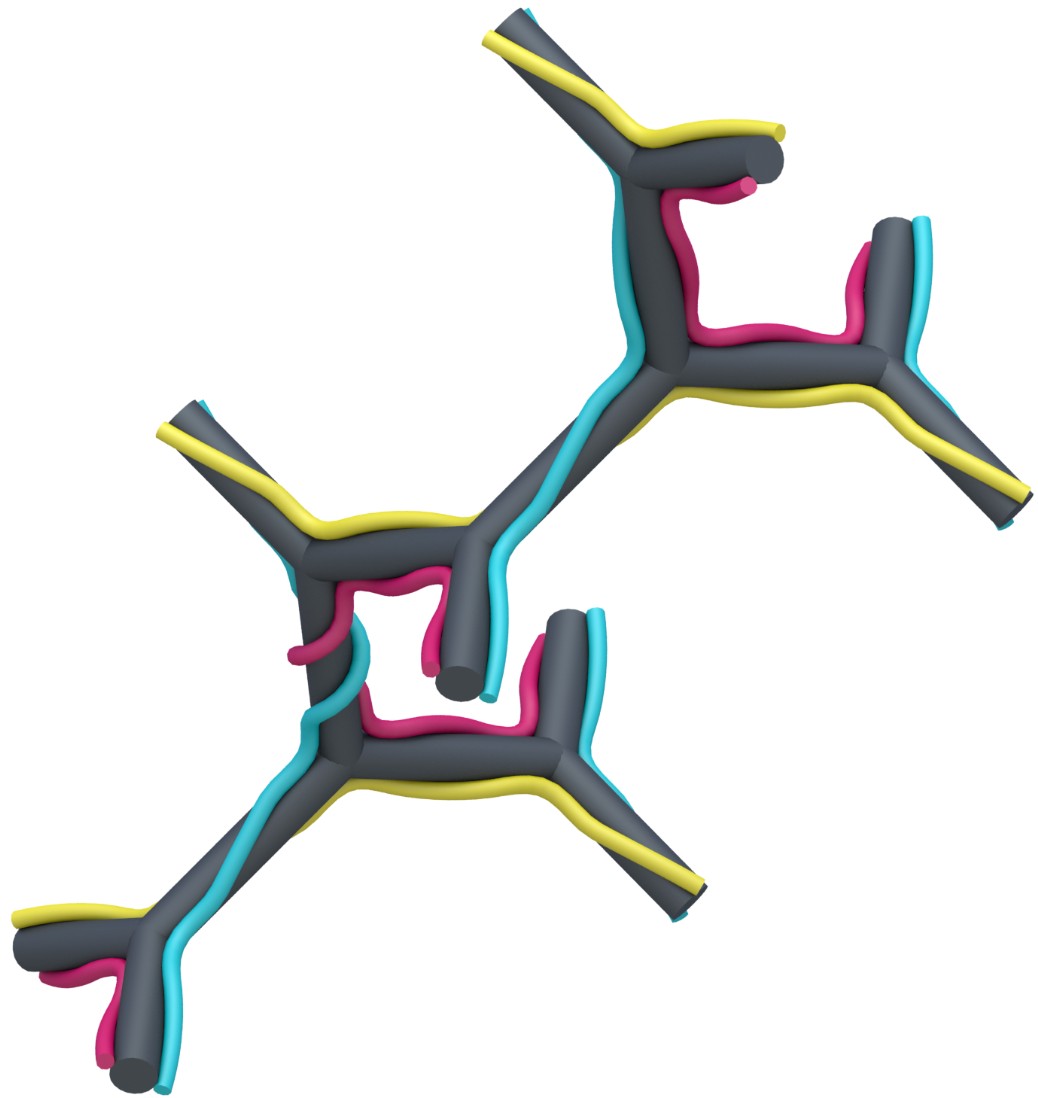}
        \caption{}
        \label{fig:1p6on2_n0p4on2_n0p4on2_n0p4on2_n0p4on2_n0p4on2_n0p4on2_n0p4on2_n0p4on2_n0p4on2_n0p4on2_n0p4on2_tu}
    \end{subfigure}
    \begin{subfigure}[b]{0.5\textwidth}
        \centering
        \includegraphics[width=0.9\textwidth]{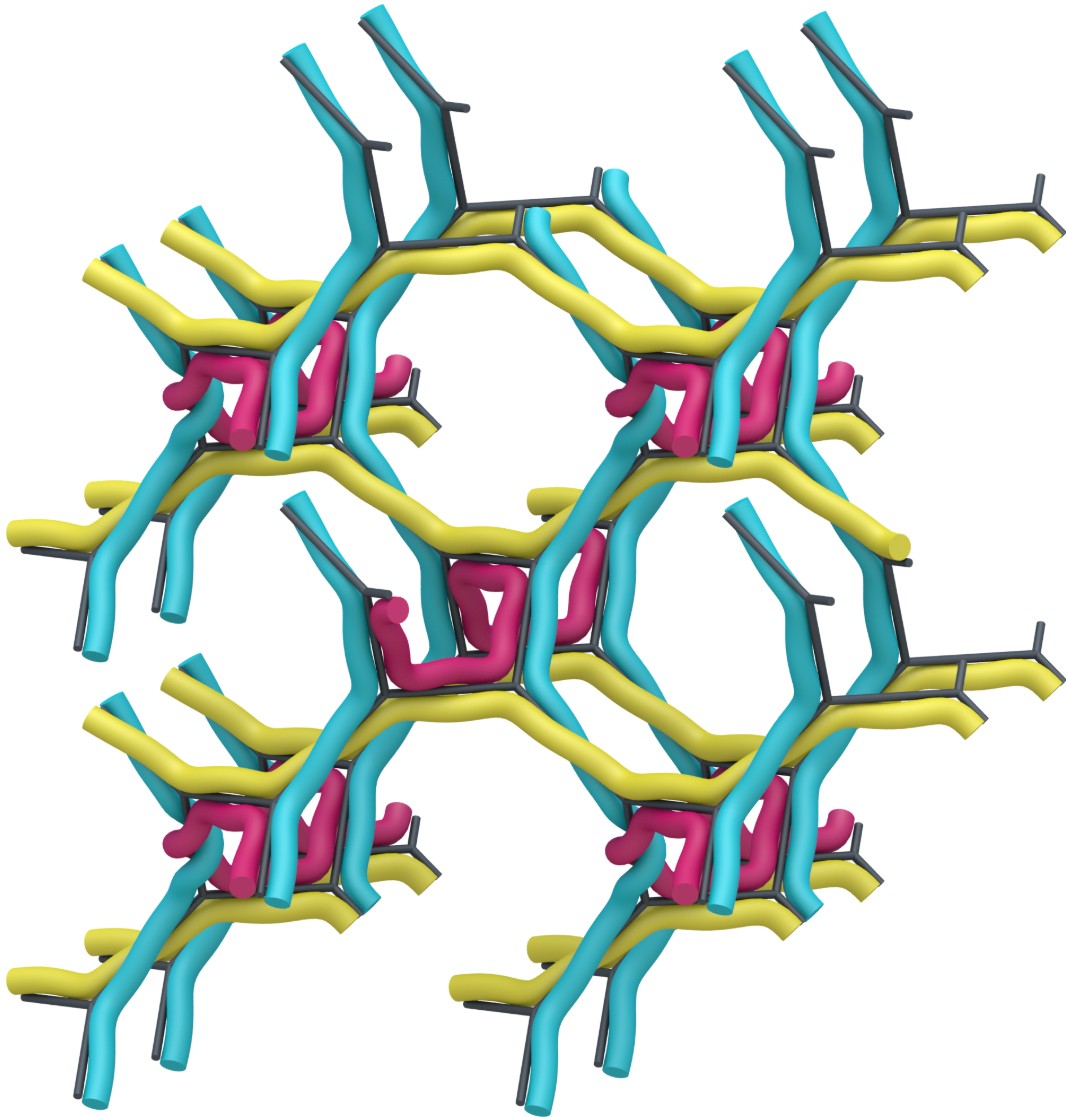}
        \caption{}
        \label{fig:1p6on2_n0p4on2_n0p4on2_n0p4on2_n0p4on2_n0p4on2_n0p4on2_n0p4on2_n0p4on2_n0p4on2_n0p4on2_n0p4on2_extended}
    \end{subfigure}
    \caption{A 3-periodic tangle that can be constructed along the edges of \textbf{srs} only with its genus-5 translational unit. The decoration of the translational unit is shown in (a), and the extended tangle is shown in (b). The corresponding algebraic representation is $\frac{1.6}{2}\frac{\overline{0.4}}{2}\frac{\overline{0.4}}{2}\frac{\overline{0.4}}{2}\frac{\overline{0.4}}{2}\frac{\overline{0.4}}{2}\frac{\overline{0.4}}{2}\frac{\overline{0.4}}{2}\frac{\overline{0.4}}{2}\frac{\overline{0.4}}{2}\frac{\overline{0.4}}{2}\frac{\overline{0.4}}{2}$.}
    \label{fig:1p6on2_n0p4on2_n0p4on2_n0p4on2_n0p4on2_n0p4on2_n0p4on2_n0p4on2_n0p4on2_n0p4on2_n0p4on2_n0p4on2_tu_and_extended}
\end{figure}

The principles underlying the design technique described previously are readily applicable to higher-genus translational units of \textbf{srs} without any additional considerations. An example of a 3-periodic tangle that can only be obtained using the genus-5 translational unit of \textbf{srs\textsuperscript{-}} is shown in Fig.~\ref{fig:1p6on2_n0p4on2_n0p4on2_n0p4on2_n0p4on2_n0p4on2_n0p4on2_n0p4on2_n0p4on2_n0p4on2_n0p4on2_n0p4on2_tu_and_extended}. The corresponding algebraic representation is $\frac{1.6}{2}\frac{\overline{0.4}}{2}\frac{\overline{0.4}}{2}\frac{\overline{0.4}}{2}\frac{\overline{0.4}}{2}\frac{\overline{0.4}}{2}\frac{\overline{0.4}}{2}\frac{\overline{0.4}}{2}\frac{\overline{0.4}}{2}\frac{\overline{0.4}}{2}\frac{\overline{0.4}}{2}\frac{\overline{0.4}}{2}$.

\subsection{Equivalent tangle representations}
Due to the high symmetry of \textbf{srs}, several tangle representations of the form $\frac{t_1}{n_1}\frac{t_2}{n_2}\frac{t_3}{n_3}\frac{t_4}{n_4}\frac{t_5}{n_5}\frac{t_6}{n_6}$ yield the same 3-periodic tangle up to rotational symmetries of the network. We present below the list of all representations grouped into one tangle index that we denote by $\left[ \frac{t_1}{n_1}\frac{t_2}{n_2}\frac{t_3}{n_3}\frac{t_4}{n_4}\frac{t_5}{n_5}\frac{t_6}{n_6}\right]$.

\renewcommand{\arraystretch}{1.5}

\begin{equation}\label{eq:equivalence_tangle_indices}
\left[ \frac{t_1}{n_1}\frac{t_2}{n_2}\frac{t_3}{n_3}\frac{t_4}{n_4}\frac{t_5}{n_5}\frac{t_6}{n_6}\right] := 
\left\lbrace
\begin{array}{cccc}
\frac{t_1}{n_1}\frac{t_2}{n_2}\frac{t_3}{n_3}\frac{t_4}{n_4}\frac{t_5}{n_5}\frac{t_6}{n_6} & \sim & \frac{t_1}{n_1}\frac{t_2}{n_2}\frac{t_5}{n_5}\frac{t_6}{n_6}\frac{t_3}{n_3}\frac{t_4}{n_4} & \sim \\

\frac{t_3}{n_3}\frac{t_4}{n_4}\frac{t_5}{n_5}\frac{t_6}{n_6}\frac{t_1}{n_1}\frac{t_2}{n_2} & \sim & \frac{t_3}{n_3}\frac{t_4}{n_4}\frac{t_1}{n_1}\frac{t_2}{n_2}\frac{t_5}{n_5}\frac{t_6}{n_6} & \sim \\

\frac{t_5}{n_5}\frac{t_6}{n_6}\frac{t_1}{n_1}\frac{t_2}{n_2}\frac{t_3}{n_3}\frac{t_4}{n_4} & \sim & \frac{t_5}{n_5}\frac{t_6}{n_6}\frac{t_3}{n_3}\frac{t_4}{n_4}\frac{t_1}{2}\frac{t_2}{n_2} & \sim \\

\frac{t_2}{n_2}\frac{t_1}{n_1}\frac{t_4}{n_4}\frac{t_3}{n_3}\frac{t_5}{n_5}\frac{t_6}{n_6} & \sim & \frac{t_2}{n_2}\frac{t_1}{n_1}\frac{t_5}{n_5}\frac{t_6}{n_6}\frac{t_4}{n_4}\frac{t_3}{n_3} & \sim \\

\frac{t_4}{n_4}\frac{t_3}{n_3}\frac{t_5}{n_5}\frac{t_6}{n_6}\frac{t_2}{n_2}\frac{t_1}{n_1} & \sim & \frac{t_4}{n_4}\frac{t_3}{n_3}\frac{t_2}{n_2}\frac{t_1}{n_1}\frac{t_5}{n_5}\frac{t_6}{n_6} & \sim \\

\frac{t_5}{n_5}\frac{t_6}{n_6}\frac{t_2}{n_2}\frac{t_1}{n_1}\frac{t_4}{n_4}\frac{t_3}{n_3} & \sim & \frac{t_5}{n_5}\frac{t_6}{n_6}\frac{t_4}{n_4}\frac{t_3}{n_3}\frac{t_2}{n_2}\frac{t_1}{n_1} & \sim \\

\frac{t_2}{n_2}\frac{t_1}{n_1}\frac{t_3}{n_3}\frac{t_4}{n_4}\frac{t_6}{n_6}\frac{t_5}{n_5} & \sim & \frac{t_2}{n_2}\frac{t_1}{n_1}\frac{t_6}{n_6}\frac{t_5}{n_5}\frac{t_3}{n_3}\frac{t_4}{n_4} & \sim \\

\frac{t_3}{n_3}\frac{t_4}{n_4}\frac{t_6}{n_6}\frac{t_5}{n_5}\frac{t_2}{n_2}\frac{t_1}{n_1} & \sim & \frac{t_3}{n_3}\frac{t_4}{n_4}\frac{t_2}{n_2}\frac{t_1}{n_1}\frac{t_6}{n_6}\frac{t_5}{n_5} & \sim \\

\frac{t_6}{n_6}\frac{t_5}{n_5}\frac{t_2}{n_2}\frac{t_1}{n_1}\frac{t_3}{n_3}\frac{t_4}{n_4} & \sim & \frac{t_6}{n_6}\frac{t_5}{n_5}\frac{t_3}{n_3}\frac{t_4}{n_4}\frac{t_2}{n_2}\frac{t_1}{n_1} & \sim \\

\frac{t_1}{n_1}\frac{t_2}{n_2}\frac{t_4}{n_4}\frac{t_3}{n_3}\frac{t_6}{n_6}\frac{t_5}{n_5} & \sim & \frac{t_1}{n_1}\frac{t_2}{n_2}\frac{t_6}{n_6}\frac{t_5}{n_5}\frac{t_4}{n_4}\frac{t_3}{n_3} & \sim \\

\frac{t_4}{n_4}\frac{t_3}{n_3}\frac{t_6}{n_6}\frac{t_5}{n_5}\frac{t_1}{n_1}\frac{t_2}{n_2} & \sim & \frac{t_4}{n_4}\frac{t_3}{n_3}\frac{t_1}{n_1}\frac{t_2}{n_2}\frac{t_6}{n_6}\frac{t_5}{n_5} & \sim \\

\frac{t_6}{n_6}\frac{t_5}{n_5}\frac{t_1}{n_1}\frac{t_2}{n_2}\frac{t_4}{n_4}\frac{t_3}{n_3} & \sim & \frac{t_6}{n_6}\frac{t_5}{n_5}\frac{t_4}{n_4}\frac{t_3}{n_3}\frac{t_1}{n_1}\frac{t_2}{n_2} &
\end{array}
\right\rbrace.
\end{equation}

\renewcommand{\arraystretch}{1}

\subsection{Equivalent tangle indices associated with each enantiomer of \textbf{srs}}

\begin{figure}[tbhp]
\centering
\includegraphics[width=0.5\textwidth]{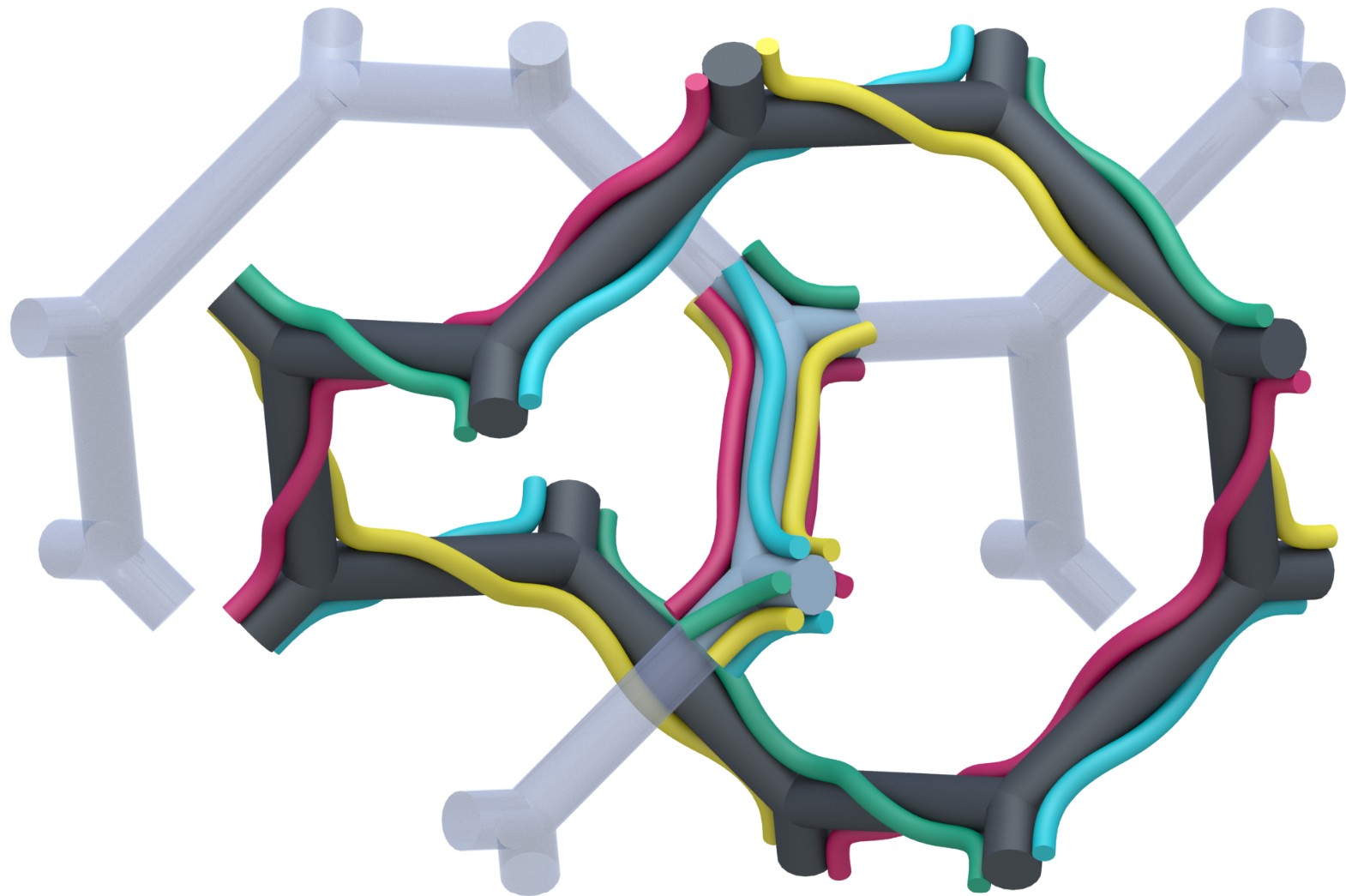}
\caption{The tangle index $\left[\frac{0.6}{2}\frac{0.6}{2}\frac{0.6}{2}\frac{0.6}{2}\frac{0.6}{2}\frac{0.6}{2}\right]$ associated with \textbf{srs\textsuperscript{-}} and the tangle index $\left[\frac{0.2}{6}\frac{0.2}{6}\frac{0.2}{6}\frac{0.2}{6}\frac{0.2}{6}\frac{0.2}{6}\right]$ associated with \textbf{srs\textsuperscript{+}} correspond to the same 3-periodic tangle. The components of the helix that lies on one edge of \textbf{srs\textsuperscript{+}}, here in light grey, correspond to the curves that wrap around the cycle of ten edges of \textbf{srs\textsuperscript{-}}, here in dark grey.}
\label{fig:LH_RH_srs_correspondence}
\end{figure}

Two tangle indices, one for each enantiomer of \textbf{srs}, are equivalent. This follows directly from the fact that the two enantiomers of \textbf{srs} interpenetrate within the channels of the gyroid surface. Each edge of one enantiomer of \textbf{srs} is encircled by a cycle of ten edges of its mirror image, as illustrated in Fig.~\ref{fig:LH_RH_srs_correspondence}. The curves that lie along the edges of the encircling 10-cycle correspond to those that lie along the encircled edge. A careful examination shows that a highly symmetric tangle index of the form $\left[\left(\frac{t}{n}\right)^6\right]$ for one enantiomer is equivalent to $\left[\left(\frac{n/10}{t\times 10}\right)^6\right]$ for the other enantiomer. For example, Fig.~\ref{fig:LH_RH_srs_correspondence} illustrates the correspondence between $\left[\frac{0.6}{2}\frac{0.6}{2}\frac{0.6}{2}\frac{0.6}{2}\frac{0.6}{2}\frac{0.6}{2}\right]$ and $\left[\frac{0.2}{6}\frac{0.2}{6}\frac{0.2}{6}\frac{0.2}{6}\frac{0.2}{6}\frac{0.2}{6}\right]$. Both correspond to the 3-periodic tangle referred to as $G^{+}_{129RL}(\cosh^{-1}(3/2))$ in \cite{Evans:eo5020}, where it was constructed on the gyroid surface.
This conversion formula was already given in \cite{evans2026entanglementdesignsymmetryguidedperiodic} and may serve as a guide when considering other less symmetric tangle indices.

For less symmetric 3-periodic tangles, one first needs to identify the edges that constitute the 10-cycle. Observation shows that, when considering Edge~$1$ of one enantiomer of \textbf{srs}, all but Edge~$2$ of the other enantiomer appear in the 10-cycle, and each of these edges appears twice. The converse is also true, that is, when considering Edge~$2$ of one enantiomer, it is Edge~$1$ of the other enantiomer that does not appear in the 10-cycle. This is true for the other pairs Edge~$3$ and Edge~$4$, as well as Edge~$5$ and Edge~$6$. Let us therefore denote by Edge~$i^\star$ the partner of Edge~$i$, that is, for example, if $i$ is 1, then $i^\star$ is 2, and vice versa. As can be inferred from the formula for highly symmetric tangle indices, the degrees of twisting of one index become the numbers of strands of the other. This relationship is approximated by the formula

\begin{equation*}
    n_{i}^{+/-} = 2\left(\sum_{j=1, j \neq i^\star}^6 t_{j}^{-/+}\right),
\end{equation*}

\noindent where $n_{i}^{+/-}$ is the number of strands of the helix placed along Edge~$i$ of \textbf{srs\textsuperscript{+}}/\textbf{srs\textsuperscript{-}}, and the $t_{j}^{-/+}$'s encode the degrees of twisting of the helices that decorate \textbf{srs\textsuperscript{-}}/\textbf{srs\textsuperscript{+}}. By inverting this formula, one obtains

\begin{equation*}
    t_{i}^{+/-} = \frac{1}{10}\left(\sum_{j=1, j \neq i^\star}^6 n_{j}^{-/+}\right) - \frac{2}{5}n_{i^\star}^{-/+}.
\end{equation*}

\noindent Immediately, the previous formulae can be reduced to $n^{+/-} = 10t^{-/+}$ and $t^{+/-} = n^{-/+}/10$ for tangle indices of type $\left[\left(\frac{t}{n}\right)^6\right]$. However, these formulae are not exact for less symmetric tangle indices, and additional `small' corrections $a_i$ and $b_i$ need to be added, thus giving the formulae

\begin{equation} \label{eq:n_i_RH_LH}
    n_i^{+/-} = 2\left( \sum_{j=1, j \neq i^\star}^6 t_j^{-/+} \right) + b_i,
\end{equation}
and
\begin{equation} \label{eq:t_i_RH_LH}
    t_i^{+/-} = \frac{1}{10}\left(\sum_{j=1, j \neq i^\star}^6 n_j^{-/+}\right) - \frac{2}{5}n_{i^\star}^{-/+} + a_i.
\end{equation}

We present below a few examples of pairs of tangle indices, each of which corresponds to the same 3-periodic tangle. The tangle indices on the left-hand side are associated with \textbf{srs\textsuperscript{-}}, those on the right-hand side are associated with \textbf{srs\textsuperscript{+}}.
\begin{equation*}
    \begin{split}
    & \left[ \frac{0}{0} \frac{\overline{0.4}}{2}\frac{0.3}{1}\frac{0.3}{1}\frac{0.3}{1}\frac{0.3}{1} \right] = \left[\frac{\overline{0.6}}{2}\frac{0.4}{2}\frac{0.2}{1}\frac{0.2}{1}\frac{0.2}{1}\frac{0.2}{1}\right]\\
        & \left[ \frac{0.3}{1}\frac{0.6}{2}\frac{0.3}{1}\frac{0.6}{2}\frac{0.6}{2}\frac{0.3}{1} \right] = \left[\frac{\overline{0.2}}{4}\frac{0.5}{5}\frac{\overline{0.2}}{4}\frac{0.5}{5}\frac{\overline{0.2}}{4}\frac{0.5}{5} \right]\\
        & \left[ \frac{0.3}{1}\frac{\overline{0.4}}{2}\frac{0.3}{1}\frac{\overline{0.4}}{2}\frac{\overline{0.4}}{2}\frac{0.3}{1} \right] = \left[ \frac{0}{0} \frac{\overline{0.3}}{1} \frac{0}{0} \frac{\overline{0.3}}{1} \frac{0}{0} \frac{\overline{0.3}}{1}\right].
    \end{split}
\end{equation*}

From these examples, one infers that tangle indices of the type $\left[ \frac{t_1}{n_1}\frac{t_2}{n_2}\frac{t_1}{n_1}\frac{t_2}{n_2}\frac{t_1}{n_1}\frac{t_2}{n_2}\right]$ and $\left[ \frac{t_1}{n_1}\frac{t_2}{n_2}\frac{t_1}{n_1}\frac{t_2}{n_2}\frac{t_2}{n_2}\frac{t_1}{n_1}\right]$ are essentially the same. Indeed, formulae \ref{eq:n_i_RH_LH} and \ref{eq:t_i_RH_LH} suggest that a tangle index of the type $\left[ \frac{t_1}{n_1}\frac{t_2}{n_2}\frac{t_1}{n_1}\frac{t_2}{n_2}\frac{t_1}{n_1}\frac{t_2}{n_2}\right]$ should correspond to a tangle index of the same type, however, $\frac{t_5}{n_5}$ and $\frac{t_6}{n_6}$ are inverted.\\

Equivalent indices are stable by multiplication of the numerator and denominator of $\frac{t_i}{n_i}$ by the same number. Therefore, using formulae \ref{eq:n_i_RH_LH} and \ref{eq:t_i_RH_LH} on tangle indices $\left[\frac{t_1}{n_1}\frac{t_2}{n_2}\frac{t_3}{n_3}\frac{t_4}{n_4}\frac{t_5}{n_5}\frac{t_6}{n_6} \right]$ with small $n_i$'s is sufficient for all tangle indices of the type $\left[\frac{n \times t_1}{n \times n_1}\frac{n \times t_2}{n \times n_2}\frac{n \times t_3}{n \times n_3}\frac{n \times t_4}{n \times n_4}\frac{n \times t_5}{n \times n_5}\frac{n \times t_6}{n \times n_6} \right]$.\\

The less symmetric the tangle index, the less accurate formulae \ref{eq:n_i_RH_LH} and \ref{eq:t_i_RH_LH} become. In fact, there are some examples where the idea of adding small corrections fails. Indeed, the tangle index $\left[ \frac{0.3}{1} \frac{1.2}{4} \frac{0.6}{2} \frac{0.9}{3}\frac{0.9}{3} \frac{0.6}{2}\right]$ of \textbf{srs\textsuperscript{-}} is equivalent to the tangle index $\left[ \frac{\overline{0.8}}{6} \frac{1.3}{9} \frac{\overline{0.1}}{7} \frac{0.6}{8}\frac{\overline{0.1}}{7} \frac{0.6}{8} \right]$. Yet, using formula \ref{eq:n_i_RH_LH}, we have
\[{n_1}^{+} = 2\times0.3 +  2\times 0.6 \times 2 + 2 \times 0.9 \times 2 = 6.6,\]
\noindent and 
\[{n_2}^{+} = 2\times1.2 +  2\times 0.6 \times 2 + 2 \times 0.9 \times 2 = 8.4.\]

\noindent For ${n_1}^+$, the closest integer is 7, yet the actual corresponding number of strands is 6. For ${n_2}^{+}$, the closest integer is 8, yet the actual number of strands is 9. Similarly, the indices $\left[ \frac{0.2}{1} \frac{0.2}{1} \frac{0.8}{4} \frac{0.8}{4} \frac{0.6}{3} \frac{0.6}{3} \right]$ of \textbf{srs\textsuperscript{+}} and $\left[ \frac{1.6}{7}\frac{1.6}{7} \frac{\overline{0.8}}{4}  \frac{\overline{0.8}}{4} \frac{0}{5}\frac{0}{5} \right]$ of \textbf{srs\textsuperscript{-}} correspond to the same 3-periodic tangle, but computing ${n_1}^{-}$ with formula \ref{eq:n_i_RH_LH} gives
\[{n_1}^{-} = 2\times0.2 +  2\times 0.8 \times 2 + 2 \times 0.6 \times 2 = 6.\]
\noindent The number is round, yet the actual corresponding number of strands is 7. Because of this, the formulae can only be used as a guide for determining equivalent indices. Nevertheless, they remain useful for indices with small $n_i$'s, which are the main focus of the paper and the TangleBase\textsuperscript{3P} database \cite{tanglebase3p}.

\subsection{List of all tangle indices with $n_i \leq 2$}
Below, we present the list of all tangle indices, associated with \textbf{srs\textsuperscript{-}}, where the $n_i$'s are at most $2$. In each tangle index $k_1,\dots,k_6$ are integers.

\[
\begin{split}
    &\left[\frac{0.3+k_1}{1}\frac{0}{0}\frac{0}{0}\frac{0.3+k_4}{1}\frac{0.3+k_5}{1}\frac{0}{0}\right], \left[\frac{0}{0}\frac{0}{0}\frac{-0.2+k_3}{1}\frac{-0.2+k_4}{1}\frac{-0.2+k_5}{1}\frac{-0.2+k_6}{1}\right],\\
    &\left[\frac{0}{0}\frac{0.6+k_2}{2}\frac{0.3+k_3}{1}\frac{0.3+k_4}{1}\frac{0.3+k_5}{1}\frac{0.3+k_6}{1}\right], \left[\frac{0.3+k_1}{1}\frac{0}{0}\frac{-0.2 +k_3}{1}\frac{0.1+k_4}{2}\frac{0.1+k_5}{2}\frac{-0.2+k_6}{1}\right], \\
    &\left[\frac{-0.2+k_1}{1}\frac{-0.2+k_2}{1}\frac{-0.2+k_3}{1}\frac{-0.2+k_4}{1}\frac{0.6 +k_5}{2}\frac{0.6+k_6}{2}\right], \\
    &\left[\frac{0.3+k_1}{1}\frac{0.6+k_2}{2}\frac{0.6+k_3}{2}\frac{0.3+k_4}{1}\frac{0.3+k_5}{1}\frac{0.6+k_6}{2}\right], \left[\frac{0}{0}\frac{0.6+k_2}{2}\frac{0.1+k_3}{2}\frac{0.1+k_4}{2}\frac{0.1+k_5}{2}\frac{0.1+k_6}{2}\right],\\
    &\left[\frac{0.6+k_1}{2}\frac{0.6+k_2}{2}\frac{0.6+k_3}{2}\frac{0.6+k_4}{2}\frac{0.6+k_5}{2}\frac{0.6+k_6}{2}\right].
\end{split}
\]

\subsection{Space groups}
The pattern of the tangle index $\left[\frac{t_1}{n_1}\frac{t_2}{n_2}\frac{t_3}{n_3}\frac{t_4}{n_4}\frac{t_5}{n_5}\frac{t_6}{n_6}\right]$ entirely determines the space group of the corresponding 3-periodic tangle in its configuration inherited from \textbf{srs}. An index of the type $[llllll]$, where $l$ is some $\frac{t}{n}$, is of maximum symmetry, and therefore, its space group is the same as that of the \textbf{srs}, namely $I4_132$. For an achiral network such as \textbf{pcu} or \textbf{dia}, this generally does not hold because mirror symmetries are lost since helices are chiral. For a less symmetric index, the space group is a subgroup of $I4_132$. We present below a table, Table~\ref{tab:space_groups}, that lists the space groups of 3-periodic tangles according to the pattern of their tangle indices.

\renewcommand{\arraystretch}{1.25}

\begin{table}[hbtp]
    \centering
    \begin{tabular}{|c|c|}
    \hline
       Index pattern & Space group \\
       \hline
        $[llllll]$ & $I4_132$ \\
        $[llmmmm]$ & $I4_122$ \\
        $[lmlmlm]$ & $R32$ \\
        $[lpmmmm]$ & $F222$  \\
        $[llmmpp]$ & $I2_12_12_1$ \\
        $[lqmpmp]$ & $C2$ \\
        $[lqmmpp]$ & $C2$ \\
    \hline
    \end{tabular}
    \vspace{0.25cm}
    \caption{Space group per index pattern. Here $l$, $m$, $p$ and $q$ each represents some $\frac{t}{n}$. Indices that do not match any of the listed patterns have space group $P1$.}
    \label{tab:space_groups}
\end{table}

\renewcommand{\arraystretch}{1}

\subsection{Total twist}
\begin{figure}[hbtp]
    \centering
        \begin{subfigure}[b]{0.3\textwidth}
            \centering
            \includegraphics[width=0.9\textwidth]{0p6on2_0p6on2_0p6on2_0p6on2_0p6on2_0p6on2_bb.png}
            \caption{$\left[\frac{0.6}{2}\frac{0.6}{2}\frac{0.6}{2}\frac{0.6}{2}\frac{0.6}{2}\frac{0.6}{2}\right]$; $\Sigma^{+}$}
            \label{fig:0p6on2_0p6on2_0p6on2_0p6on2_0p6on2_0p6on2_bb}
        \end{subfigure}
        \begin{subfigure}[b]{0.3\textwidth}
            \centering
            \includegraphics[width=0.9\textwidth]{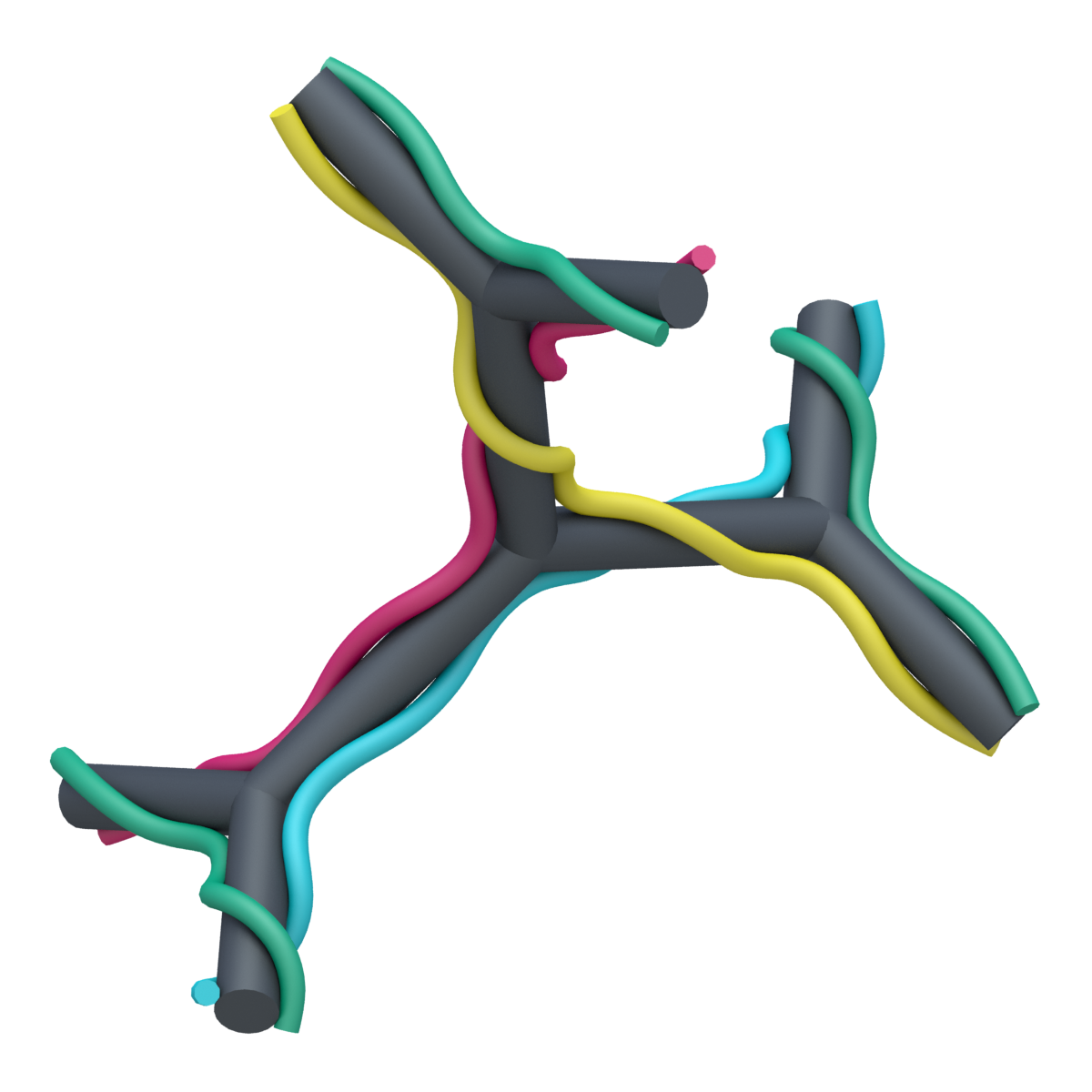}
            \caption{$\left[\frac{\overline{1.4}}{2}\frac{\overline{1.4}}{2}\frac{0.6}{2}\frac{0.6}{2}\frac{0.6}{2}\frac{0.6}{2}\right]$; $\Gamma$}
            \label{fig:n1p4on2_n1p4on2_0p6on2_0p6on2_0p6on2_0p6on2_tu}
        \end{subfigure}
        \begin{subfigure}[b]{0.3\textwidth}
            \centering
            \includegraphics[width=0.9\textwidth]{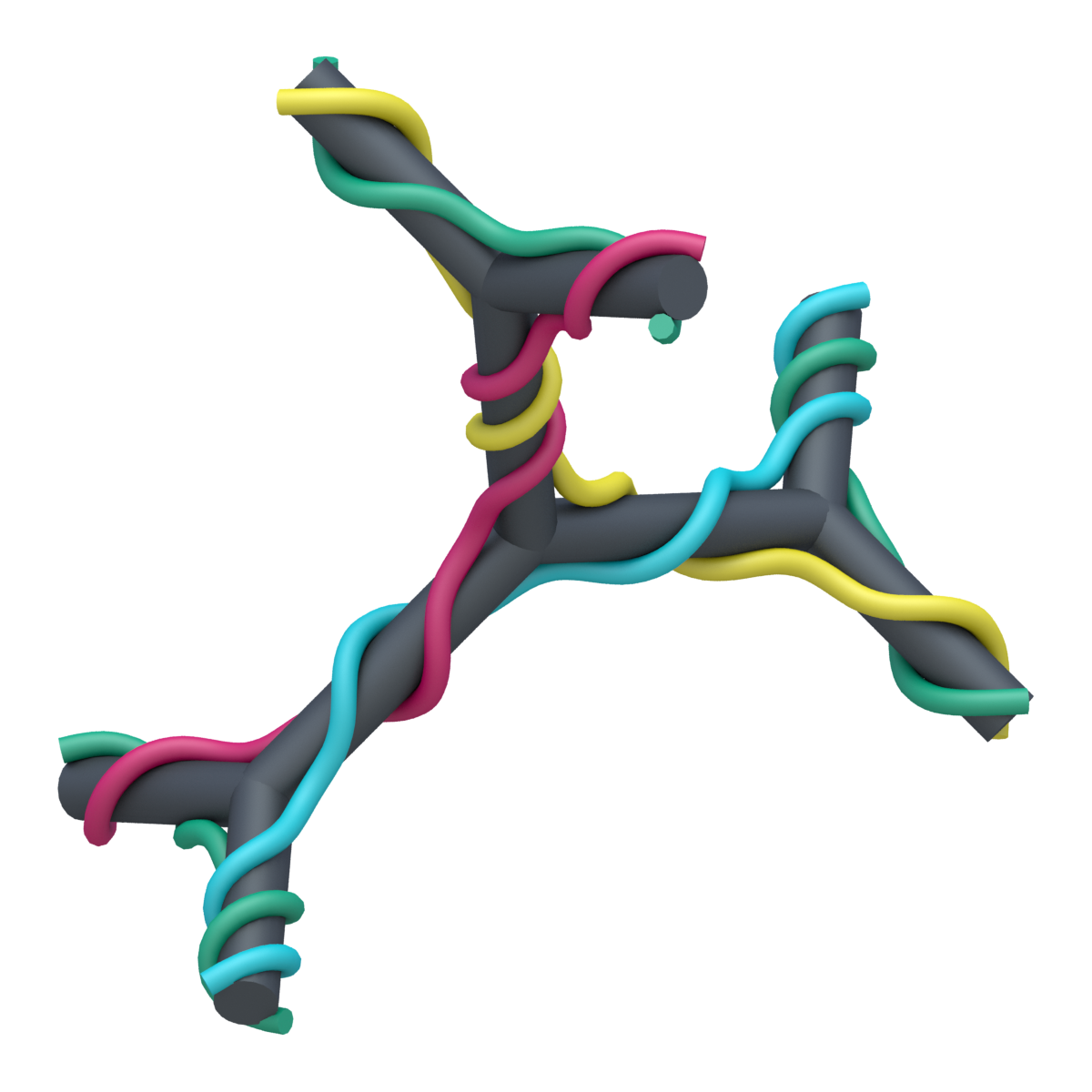}
            \caption{$\left[\frac{2.6}{2}\frac{2.6}{2}\frac{\overline{1.4}}{2}\frac{\overline{1.4}}{2}\frac{\overline{1.4}}{2}\frac{\overline{1.4}}{2}\right]$}
            \label{fig:2p6on2_2p6on2_n1p4on2_n1p4on2_n1p4on2_n1p4on2_bb}
        \end{subfigure}
    \caption{Decorations of the translational unit of \textbf{srs} where the helices have the same number of strands but different degrees of twisting. The total twists are (a) $3.6$, (b) $5.2$, and (c) $10.8$, reflecting the increasing complexity of the decorations. This contrasts with the hierarchy established by the \emph{ropelength energy}, with respect to which $\Gamma$ in (b) is simpler than $\Sigma^{+}$ in (a). This highlights the importance of regarding the total twist as a measure of entanglement complexity for 3-periodic tangles in the geometric realisations that they inherit from the underlying scaffold.}
    \label{fig:twisting_complexity}
\end{figure}

The \emph{total twist} is defined as $\Sigma_{i=0}^{6} |t_i|$, where the sum is taken over the tangle index with smaller $n_i$’s among the two equivalent indices associated
with the enantiomers of \textbf{srs}. It constitutes a measure of entanglement complexity, because the greater the absolute values of the degrees of twisting, the more tangled the
structure. For example, the decoration of the translational unit of \textbf{srs} shown in Fig.~\ref{fig:0p6on2_0p6on2_0p6on2_0p6on2_0p6on2_0p6on2_bb}, associated with the tangle index $\left[\frac{0.6}{2}\frac{0.6}{2}\frac{0.6}{2}\frac{0.6}{2}\frac{0.6}{2}\frac{0.6}{2}\right]$, is less tangled than that shown in Fig.~\ref{fig:2p6on2_2p6on2_n1p4on2_n1p4on2_n1p4on2_n1p4on2_bb}, associated with the tangle index $\left[\frac{2.6}{2}\frac{2.6}{2}\frac{\overline{1.4}}{2}\frac{\overline{1.4}}{2}\frac{\overline{1.4}}{2}\frac{\overline{1.4}}{2}\right]$. This is reflected in the sum of the absolute values of $t_i$'s, but not in the sum of the signed values, $2 \times 2.6 + 4 \times \overline{1.4} = \overline{0.4}$, which is far smaller (in absolute value) than $6 \times 0.6$.

Although the two equivalent indices associated with the enantiomers of \textbf{srs} give two possible values for the total twist, the sum of the absolute values 
of the tangle index with smaller $n_i$'s is the more meaningful measure of entanglement complexity because smaller $n_i$'s force the helices to twist more. By contrast, the tangle index with larger $n_i$'s distributes the same entanglement over the helices without increasing its complexity.

The total twist must be regarded as a measure of entanglement complexity for 3-periodic tangles in the geometric realisations that they inherit from the underlying scaffold. Indeed, the decorations of the translational unit of \textbf{srs} shown in Figs.~\ref{fig:0p6on2_0p6on2_0p6on2_0p6on2_0p6on2_0p6on2_bb} and \ref{fig:n1p4on2_n1p4on2_0p6on2_0p6on2_0p6on2_0p6on2_tu} are associated with 3-periodic tangles isotopic to the $\Sigma^{+}$ and $\Gamma$ rod packings, respectively. The total twists are $3.6$ and $5.2$, respectively, which suggests that the former is less complex than the latter. However, with respect to the \emph{ropelength energy}, another measure of entanglement complexity, $\Gamma$ is the simpler one \cite{ideal_periodic}.

\section{Further details on relaxed tangles and axis packings}

\subsection{Initial cube unit cell}
\begin{figure}[hbtp]
    \centering
    \begin{subfigure}[b]{0.4\textwidth}
        \centering
        \includegraphics[width=\textwidth]{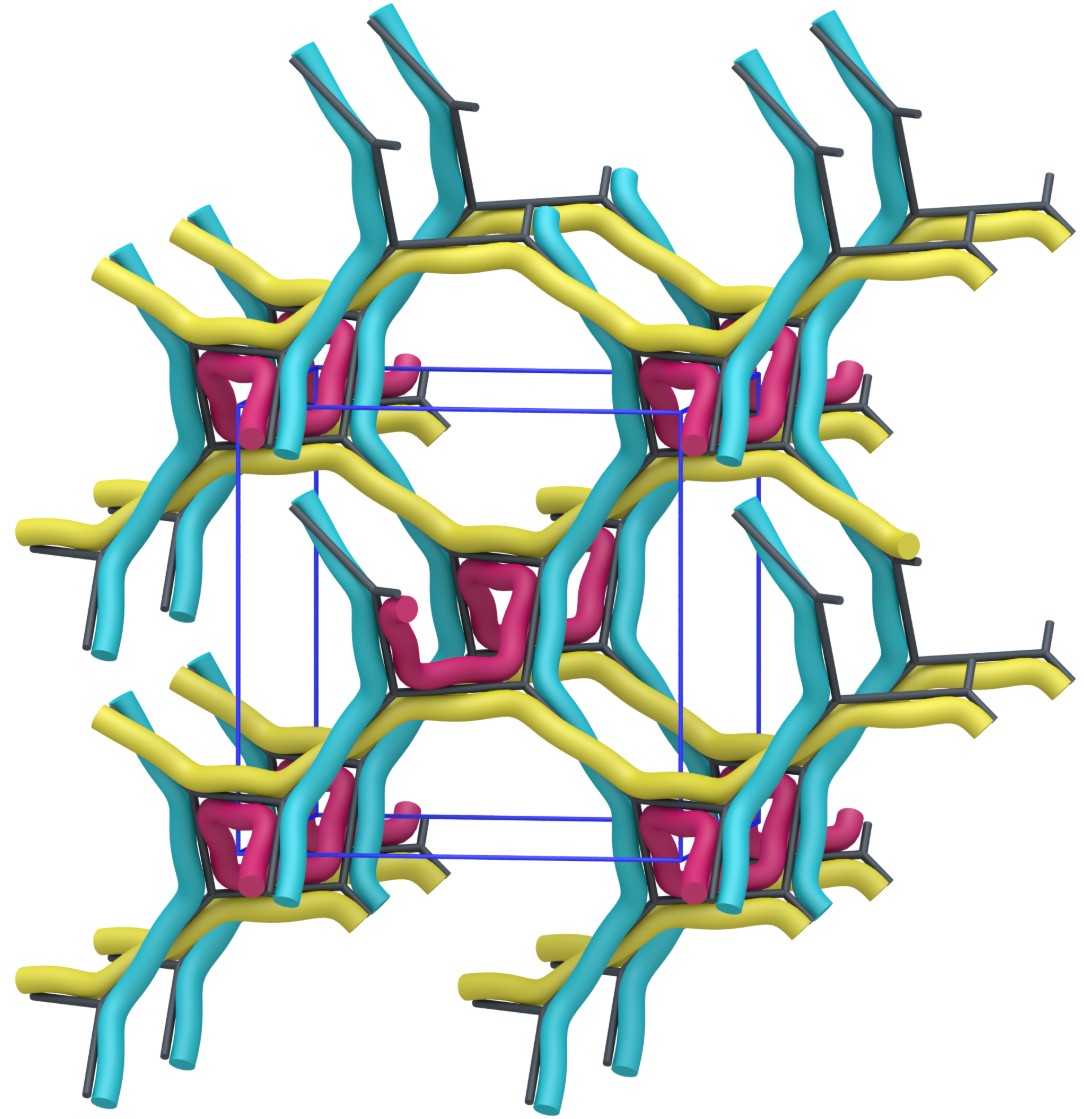}
        \caption{}
        \label{fig:initial_cube_uc_extended_1}
    \end{subfigure}
    \begin{subfigure}[b]{0.4\textwidth}
        \centering
        \includegraphics[width=\textwidth]{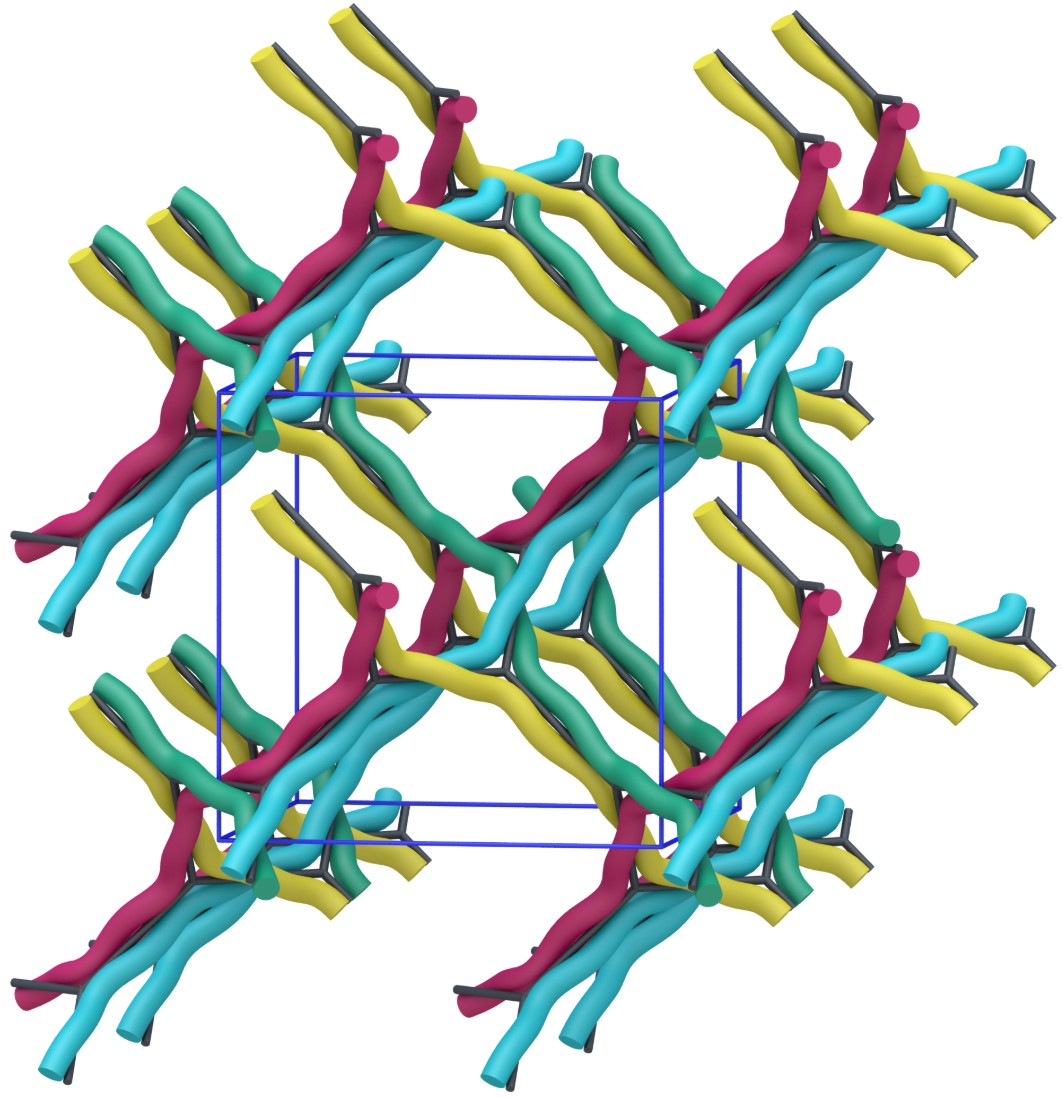}
        \caption{}
        \label{fig:initial_cube_uc_extended_2}
    \end{subfigure}

    \vskip\baselineskip

    \begin{subfigure}[b]{0.4\textwidth}
        \centering
        \includegraphics[width=\textwidth]{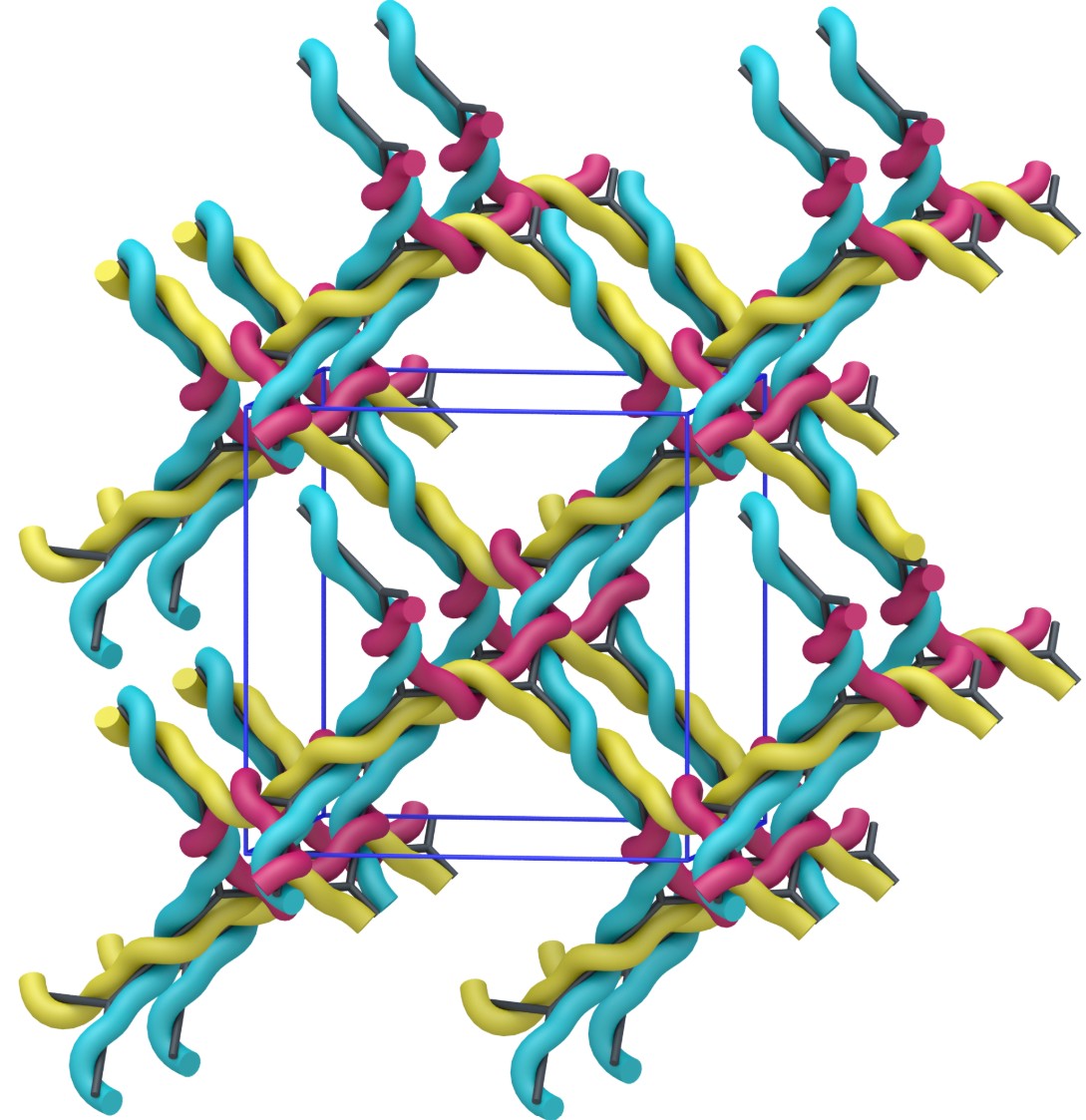}
        \caption{}
        \label{fig:initial_cube_uc_extended_3}
    \end{subfigure}
    \begin{subfigure}[b]{0.4\textwidth}
        \centering
        \includegraphics[width=\textwidth]{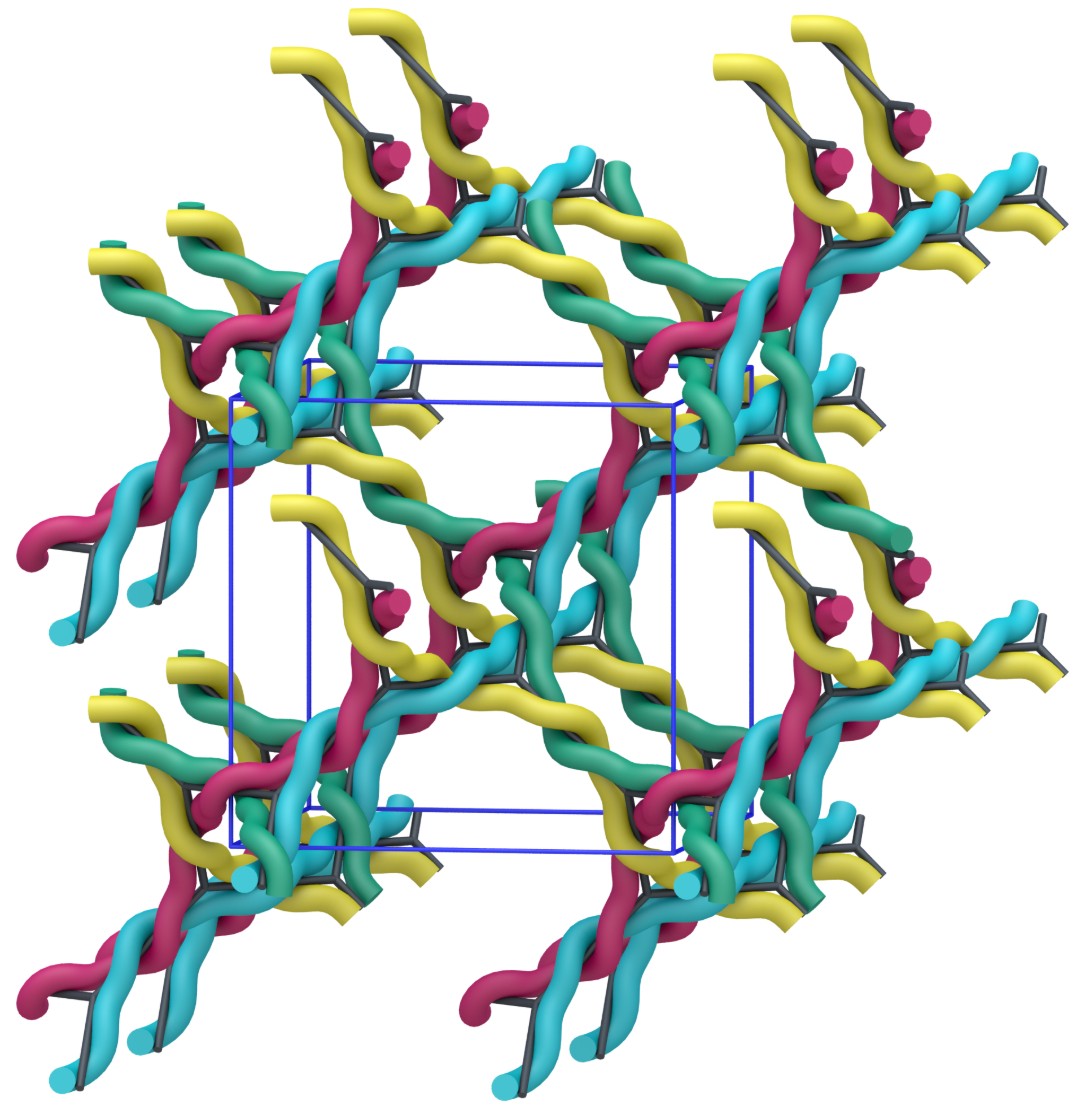}
        \caption{}
        \label{fig:initial_cube_uc_extended_4}
    \end{subfigure}
    \caption{The \textbf{srs} network provides 3-periodic tangles that lie along its edges with unit cells obtained from its unit cell associated with its symmetry group $I4_132$. We call this unit cell the \emph{initial cube unit cell} of \textbf{srs}. The initial cube unit cell is unique up to translation, which is permitted in the context of ambient isotopy. It permits comparisons between all 3-periodic tangles by providing them with unit cells of the same volume.}
    \label{fig:initial_cube_uc}
\end{figure}

The unit cell associated with the symmetry group $I4_132$ of \textbf{srs} immediately provides all 3-periodic tangles constructed along the edges of the network with a unit cell. We call this unit cell of \textbf{srs} the \emph{initial cube unit cell}. In Fig.~\ref{fig:initial_cube_uc}, we present examples of 3-periodic tangles together with \textbf{srs} and its initial cube unit cell that we delimit with a blue cube. The initial cube unit cell is unique up to translation, which is permitted in the context of ambient isotopy. It allows comparisons between all 3-periodic tangles by providing them with unit cells of the same volume.

\subsection{Naming conventions for relaxed tangles and axis packings in TangleBase\textsuperscript{3P}}
The name of a given relaxed tangle/axis packing in TangleBase\textsuperscript{3P} has the form $\left[A;(a,b,c)_n\right]^{+/-};v_k$, where

\begin{itemize}
\setlength{\itemsep}{-5pt}
    \item $A$ indicates the isotopy class of a nearest ground state,
    \item $a,b,c$ is a triplet of crossings that realises the crossing number of the 3-periodic tangle, arranged in ascending order,
    \item $n$ orders the non-isotopic 3-periodic tangles that share the same nearest ground state and minimum crossing number triplet,
    \item $+/-$ indicates the handedness of the structure, chosen arbitrarily,
    \item $v_k$ differentiates representatives of the isotopy class.
\end{itemize}
    
These naming conventions are reminiscent of the Alexander-Briggs notation for classical knots and links \cite{alexander_briggs}. There are exceptions to these naming conventions, for example, known rod packings such as $\Sigma^{+}$ are named according to their established names in the literature. Another exception occurs when the nearest ground state, such as $\Sigma^{+}$, is itself chiral. In this case, no additional $+/-$ sign is added to indicate the handedness, as it is already conveyed by the name of the ground state.

\section{Transforming \textbf{srs} into \textbf{dia} and \textbf{pcu}}
\begin{figure*}[hbtp]
\centering
    \begin{subfigure}[b]{0.32\textwidth}
        \centering
        \includegraphics[width=\textwidth]{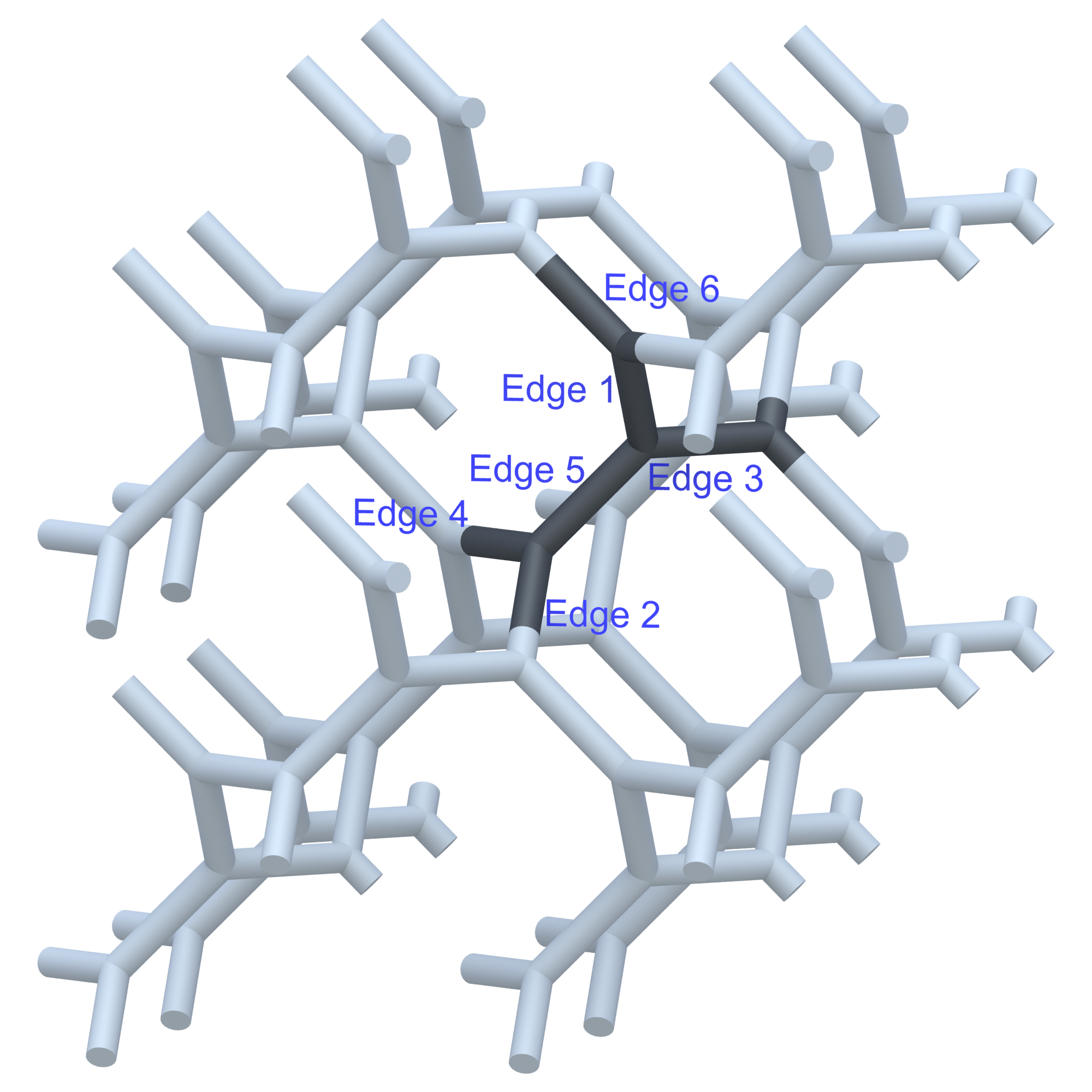}
        \caption{}
        \label{fig:srs_extended_with_edge_labels}
    \end{subfigure}
    \begin{subfigure}[b]{0.32\textwidth}
        \centering
        \includegraphics[width=\textwidth]{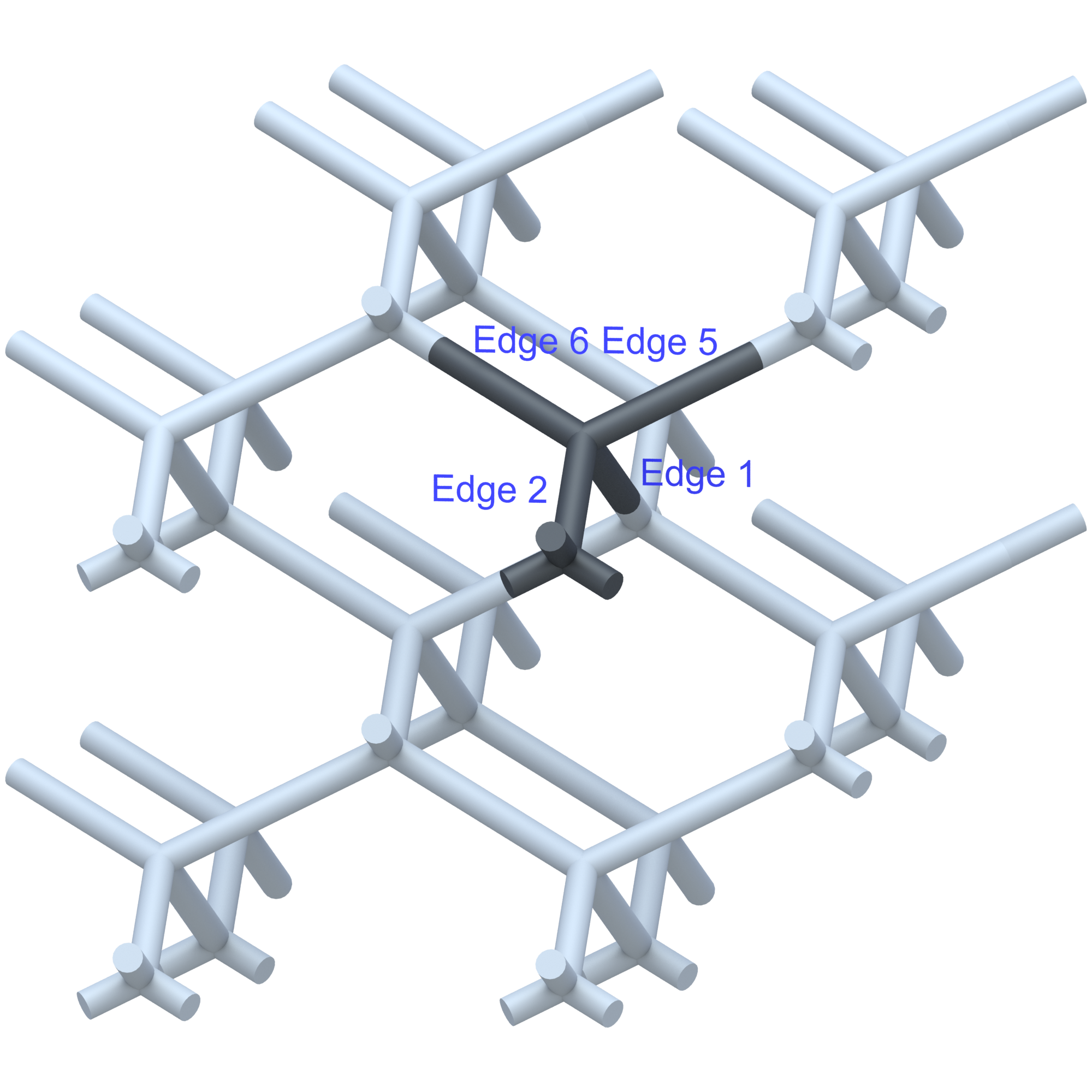}
        \caption{}
        \label{fig:dia_extended_with_edge_labels}
    \end{subfigure}
    \begin{subfigure}[b]{0.32\textwidth}
        \centering
        \includegraphics[width=\textwidth]{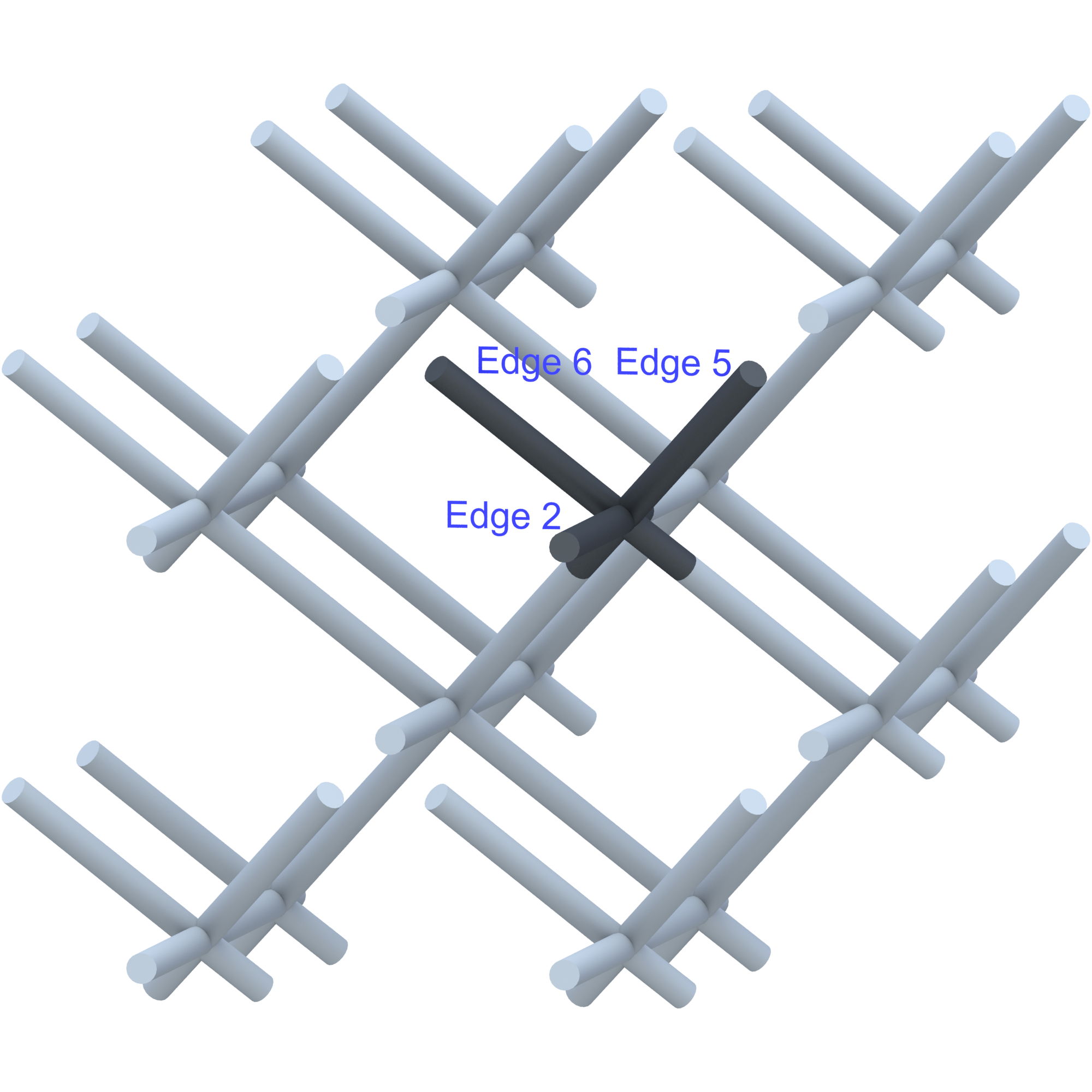}
        \caption{}
        \label{fig:pcu_extended_with_edge_labels}
    \end{subfigure}
    \caption{Transforming the \textbf{srs} network into the \textbf{dia} and \textbf{pcu} networks by collapsing some edges of its genus-3 translational unit. The edges of the translational units of \textbf{srs}, \textbf{dia}, and \textbf{pcu} are labelled in manner that shows that a sheared version of \textbf{dia} can be obtained from \textbf{srs} by collapsing Edges~$3$ and $4$, as well as their translational equivalents, and a sheared version of \textbf{pcu} is obtained from \textbf{dia} by collapsing Edge~$1$ and its translational equivalents. Consequently, any 3-periodic tangle obtained by aligning and connecting helices using the genus-3 translational unit of either \textbf{dia} or \textbf{pcu}, can be obtained with the genus-3 translational unit of \textbf{srs}.}
    \label{fig:from_srs_to_dia_to_pcu}
\end{figure*}

The \textbf{dia} and \textbf{pcu} networks can be obtained from \textbf{srs} by collapsing certain edges, as illustrated in Fig.~\ref{fig:from_srs_to_dia_to_pcu}. The respective translational units of the networks are highlighted in dark grey. In Fig.~\ref{fig:srs_extended_with_edge_labels}, we label the edges of the translational unit of \textbf{srs} according to the labels given in Fig.~\ref{fig:tu_LH_srs_wo_dec}. One can infer from Fig.~\ref{fig:dia_extended_with_edge_labels} that it is Edges~$3$ and $4$ as well as their translational equivalents that are collapsed to obtain a sheared \textbf{dia} network. From the latter, Edge~$1$ and its translational equivalents can further be collapsed to obtain a sheared \textbf{pcu} network, as shown in Fig.~\ref{fig:pcu_extended_with_edge_labels}. The immediate consequence of this is that any 3-periodic tangle obtained by aligning and connecting helices using the genus-3 translational units of \textbf{dia} and \textbf{pcu}, can be obtained with carefully chosen helices placed on the genus-3 translational unit of \textbf{srs}.

\section{A proof of the completeness of the design technique}

\emph{Any 3-periodic tangle can be constructed by aligning helices along the edges of a suitable 3-periodic network, and connecting them around its vertices.}\\

This statement is proved in two steps. First, we show that for any given 3-periodic tangle, there exists a 3-periodic surface on which it can lie without intersections. This surface can be chosen to have a quotient that is compact. Second, we show that the 3-periodic tangle is isotopic to a structure formed by helices aligned along the edges the network that fills the `inner' channel of this surface, and connected around its vertices.

The second step is quite straightforward to prove. Indeed, assuming the existence of a 3-periodic surface on which a given 3-periodic tangle can lie, one can quotient both the tangle and the surface, resulting in a collection of closed curves that lie on a compact surface without intersections. Any such collection of closed curves is isotopic to a collection of closures of helices \cite{NORWOOD1989241}. The channel of this compact surface can be filled with a graph, which immediately acts as the scaffold for the construction of the closed curves with helices \cite{knotted_folds_all_parallel}. This finite graph is immediately a quotient graph of the 3-periodic network that fills the `inner' channel of the 3-periodic surface, which concludes the proof of the second step.

\begin{figure*}[hbtp]
\centering
    \begin{subfigure}[b]{0.2\textwidth}
        \centering
        \includegraphics[width=0.5\textwidth]{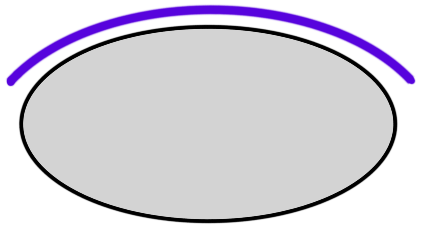}
        \caption{}
        \label{fig:completeness_tangle_on_surface_1}
    \end{subfigure}
    \begin{subfigure}[b]{0.2\textwidth}
        \centering
        \includegraphics[width=0.5\textwidth]{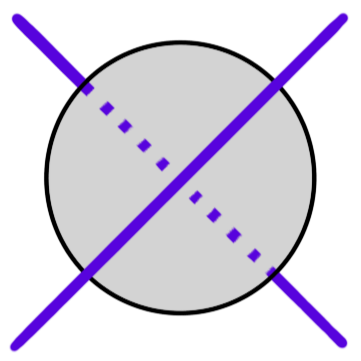}
        \caption{}
        \label{fig:completeness_tangle_on_surface_2}
    \end{subfigure}
    \begin{subfigure}[b]{0.2\textwidth}
        \centering
        \includegraphics[width=0.9\textwidth]{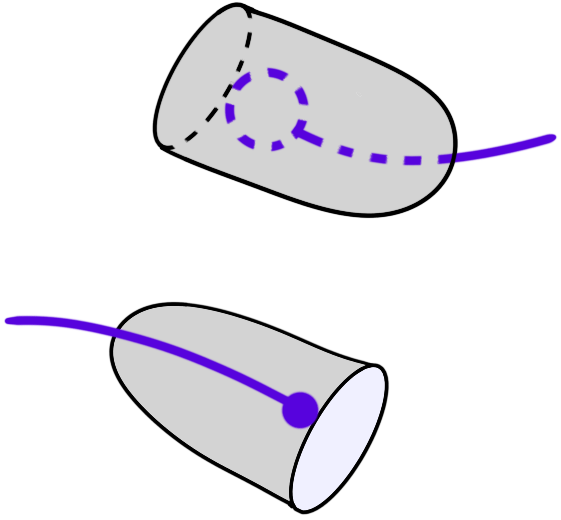}
        \caption{}
        \label{fig:completeness_tangle_on_surface_3}
    \end{subfigure}
    \begin{subfigure}[b]{0.2\textwidth}
        \centering
        \includegraphics[width=0.5\textwidth]{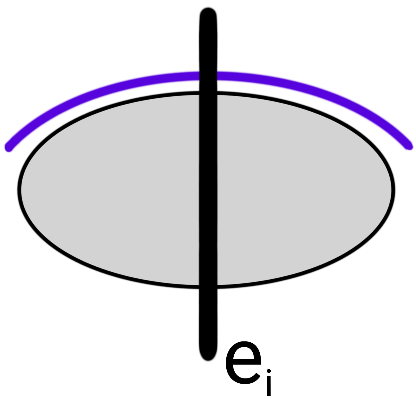}
        \caption{}
        \label{fig:completeness_tangle_on_surface_4}
    \end{subfigure}
    \caption{Objects assigned to the elements of a diagram. (a) An object that represents a sphere is placed at an ordinary strand of the diagram. (b) In the neighbourhood of a crossing, an object that represents a sphere is placed between the over- and under-strands. (c,d) Objects that represent half-spheres are assigned to the components of the diagram that represent intersections with the identified opposite faces of the periodic box delimiting a unit cell. In (d), $e_i$ designates an edge of the square delimiting the diagram.}
    \label{fig:spheres_to_diagram_elements}
\end{figure*}

The proof of the first step, or rather, the construction of the 3-periodic surface, is inspired by the construction of a similar surface for a given classical knot, via the use of a knot diagram and the assignment of objects that represent spheres in space to the elements of the diagram \cite{Adams.book}. A given 3-periodic tangle, due to its periodic nature, always possesses a unit cell, from which one can always obtain a diagram \cite{ANDRIAMANALINA2025109346}. The required 3-periodic surface, or rather, its \emph{translational unit}, can be created by assigning objects or symbols that represent compact surfaces in space to the elements of the diagram, and by joining these compact surfaces with handles. In Fig.~\ref{fig:spheres_to_diagram_elements}, we present these objects that we assign to the elements of a diagram. Those shown in Figs.~\ref{fig:completeness_tangle_on_surface_1} and \ref{fig:completeness_tangle_on_surface_2} represent compact surfaces homeomorphic to spheres. Those shown in Figs.~\ref{fig:completeness_tangle_on_surface_3} and \ref{fig:completeness_tangle_on_surface_4} represent surfaces homeomorphic to half-spheres, or more precisely, closed discs. The object assigned to a crossing, displayed in Fig.~\ref{fig:completeness_tangle_on_surface_2}, separates the over- and under-strands of the crossing, which corresponds in space to a sphere that separates the over- and under- strands in the unit cell. The objects assigned to the dot and circle symbols, which represent an intersection with the identified front and back faces of the unit cell, displayed in Fig.~\ref{fig:completeness_tangle_on_surface_3}, represent half-spheres in space that are connected to each other through the identification of the faces of the unit cell.

\begin{figure*}[hbtp]
\centering
    \includegraphics[width=0.375\textwidth]{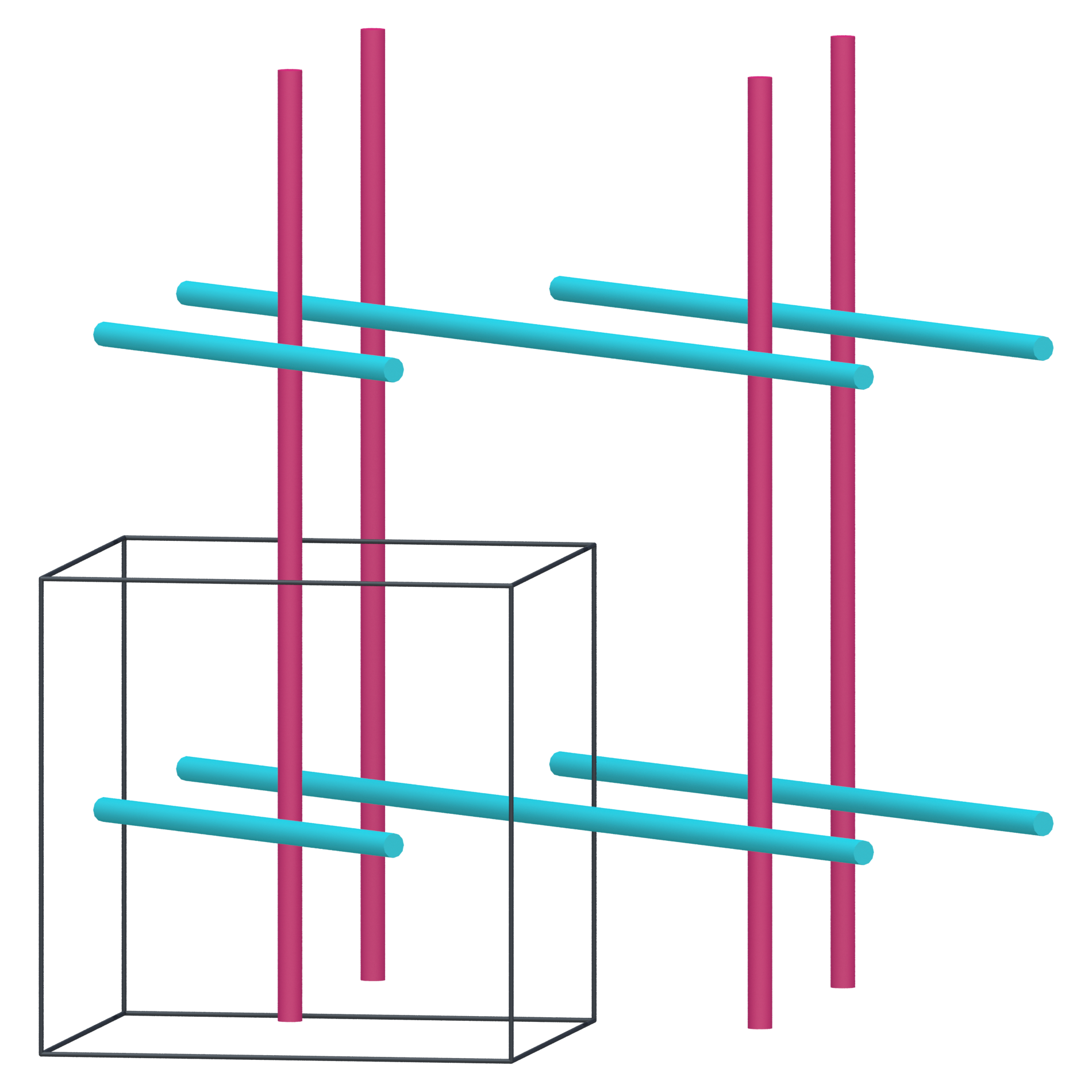}
    \caption{A 3-periodic packing of bidirectional curves, and a unit cell in which the curve components intersect all the faces of the unit cell.}
    \label{fig:completeness_tangle_on_surface_2_periodic_extended}
\end{figure*}

\begin{figure*}[hbtp]
\centering
    \begin{subfigure}[b]{0.3\textwidth}
        \centering
        \includegraphics[width=0.6\textwidth]{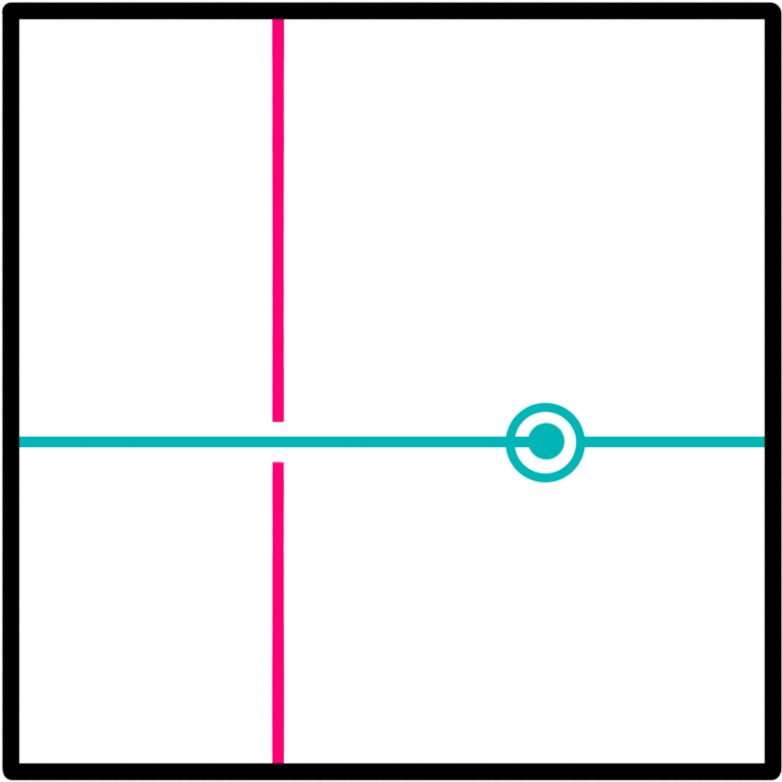}
        \caption{}
        \label{fig:completeness_tangle_on_surface_5}
    \end{subfigure}
    \begin{subfigure}[b]{0.3\textwidth}
        \centering
        \includegraphics[width=0.6\textwidth]{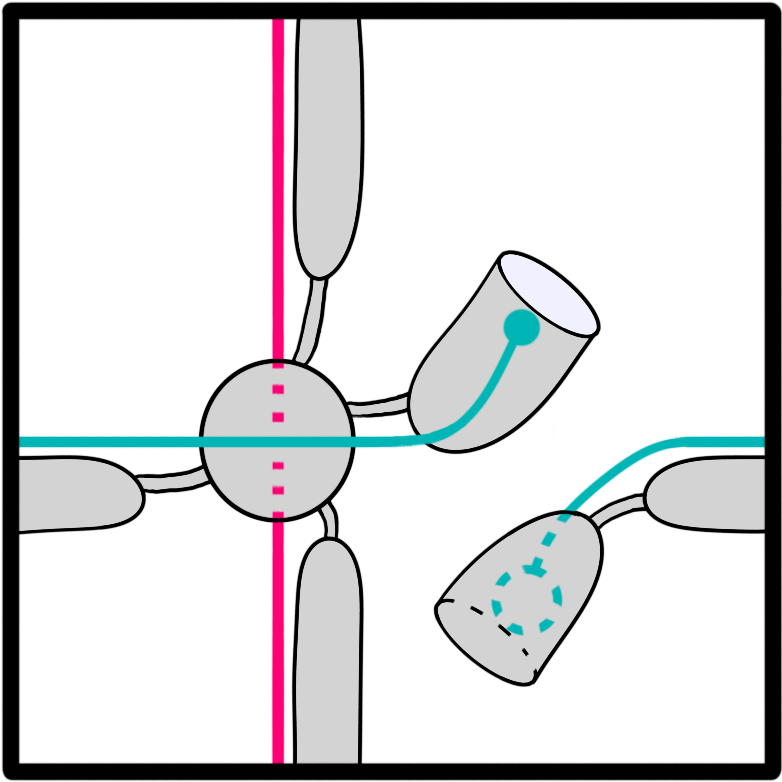}
        \caption{}
        \label{fig:completeness_tangle_on_surface_6}
    \end{subfigure}
    \begin{subfigure}[b]{0.3\textwidth}
        \centering
        \includegraphics[width=0.6\textwidth]{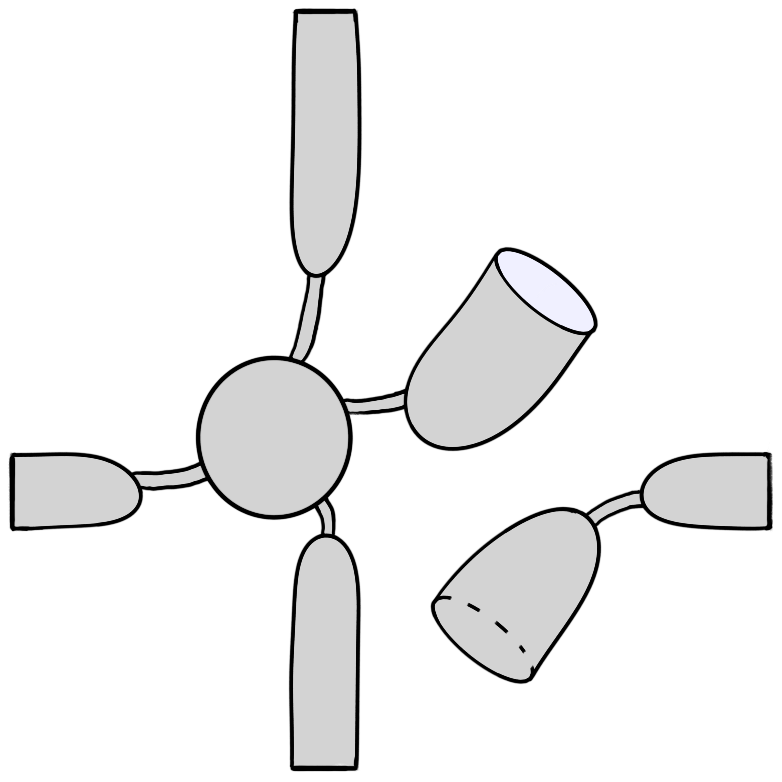}
        \caption{}
        \label{fig:completeness_tangle_on_surface_7}
    \end{subfigure}

    \vskip\baselineskip

    \begin{subfigure}[b]{0.3\textwidth}
        \centering
        \includegraphics[width=0.8\textwidth]{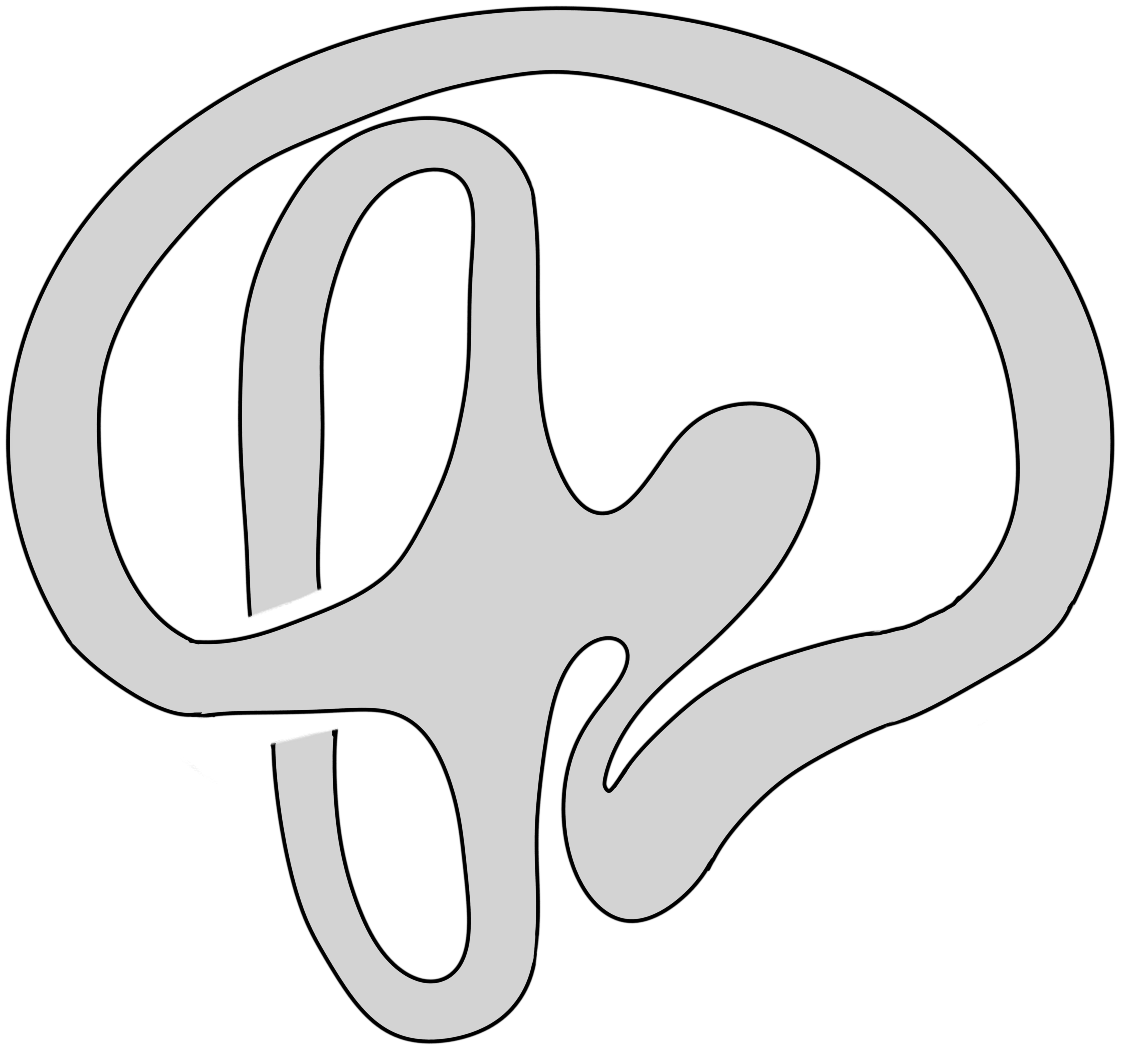}
        \caption{}
        \label{fig:completeness_tangle_on_surface_8}
    \end{subfigure}
    \begin{subfigure}[b]{0.3\textwidth}
        \centering
        \includegraphics[width=0.6\textwidth]{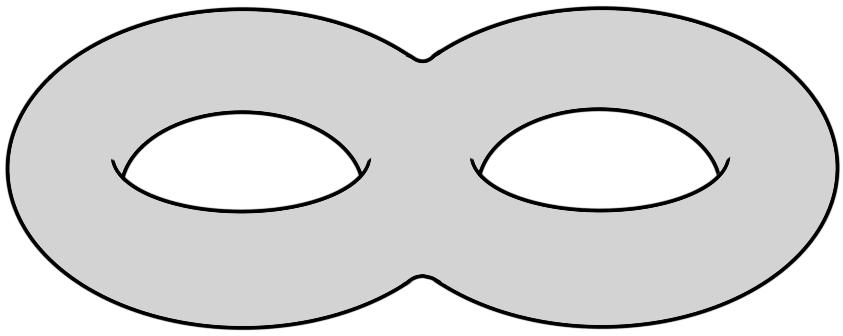}
        \caption{}
        \label{fig:completeness_tangle_on_surface_9}
    \end{subfigure}
    
    \caption{Constructing a 3-periodic surface on which the 3-periodic tangle in Fig.~\ref{fig:completeness_tangle_on_surface_2_periodic_extended} can lie without intersections. (a) A diagram obtained from a projection from the front face of the unit cell displayed in Fig.~\ref{fig:completeness_tangle_on_surface_2_periodic_extended}. (b) Objects representing surfaces are assigned to elements of the diagram following the description in Fig.~\ref{fig:spheres_to_diagram_elements}. Other objects representing handles are also added, which connect the spheres and half-spheres. This results in the `diagrammatic representation' of a surface displayed in (c), which represents the translational unit of the required surface. (d) The open ends of the translational unit can be joined according to the periodicity inherent in the unit cell, to obtain a compact surface of genus 2. A `diagrammatic representation' of the standard configuration of this compact surface is shown in (e).}
    \label{fig:from_diagram_to_surface_of_genus_g}
\end{figure*}

We present in Fig.~\ref{fig:from_diagram_to_surface_of_genus_g} an example of the construction of a 3-periodic surface on which the 3-periodic tangle shown in Fig.~\ref{fig:completeness_tangle_on_surface_2_periodic_extended} lies. The unit cell that we consider is one in which the curve components intersect all the faces of the unit cell, allowing us to illustrate all the assignments of objects shown in Fig.~\ref{fig:spheres_to_diagram_elements} to the components of a diagram. We do this in Fig.~\ref{fig:completeness_tangle_on_surface_6}, and we add joints that represent handles that join the surfaces in space on which the same curve components lie. This results in the object displayed in Fig.~\ref{fig:completeness_tangle_on_surface_7}, which is immediately a `diagrammatic representation' of a translational unit of the required 3-periodic surface. The compact surface discussed in the second step of the proof is obtained from this translational unit by gluing the half-spheres according to the periodicity inherent in the unit cell. A `diagrammatic representation' of this compact surface is displayed in Fig.~\ref{fig:completeness_tangle_on_surface_8}, which can be deformed into a more standard configuration such as that shown in Fig.~\ref{fig:completeness_tangle_on_surface_9}. From this, the genus of the translational unit can be determined via the number of holes: genus 2 in this instance. This construction can be realised for any 3-periodic tangle without any additional considerations, concluding the proof of the first step, and consequently, the proof of our statement.

The fact that the 3-periodic tangle shown in Fig.~\ref{fig:completeness_tangle_on_surface_2_periodic_extended} can lie on a surface of genus 2 does not contradict the idea that the smallest genus required to generate three periodic directions is 3. This is merely a consequence of the fact that the 3-periodic tangle in question can be separated by planes into a stack of 2-periodic curves. The surface constructed in Fig.~\ref{fig:from_diagram_to_surface_of_genus_g} is itself a stack of 2-periodic surfaces. The surface constructed using the above technique depends on the diagram that is chosen. In general, the obtained surface is not optimal and only gives an upper bound for the genus of the network skeleton.

\bigbreak

The above construction is readily applicable to lower-periodic tangles without further considerations, using the diagrams defined in \cite{diamantis2023equivalencedoublyperiodictangles}. This immediately implies that the construction technique described in \cite{sym14091805} can be used to construct any 2-periodic tangle.

\bibliographystyle{unsrtnat}
\bibliography{biblio}

\end{document}